\documentclass[pdflatex,sn-mathphys-num]{sn-jnl}

\usepackage{graphicx}%
\usepackage{multirow}%
\usepackage{amsmath,amssymb,amsfonts}%
\usepackage{amsthm}%
\usepackage{mathrsfs}%
\usepackage[title]{appendix}%
\usepackage{xcolor}%
\usepackage{textcomp}%
\usepackage{manyfoot}%
\usepackage{booktabs}%
\usepackage{algorithm}%
\usepackage{algorithmicx}%
\usepackage{algpseudocode}%
\usepackage{listings}%
\usepackage{enumerate}
\usepackage[english]{babel}

\theoremstyle{thmstyleone}%
\newtheorem{theorem}{Theorem}
\newtheorem{proposition}[theorem]{Proposition}%
\newtheorem{corollary}[theorem]{Corollary}
\theoremstyle{thmstyletwo}%
\newtheorem{remark}{Remark}%

\theoremstyle{thmstylethree}%
\newtheorem{definition}{Definition}%
\newtheorem{lemma}{Lemma}%
\newtheorem*{theorem*}{Theorem}

\begin{document}

\title[Article Title]{Rosette Minimal Surfaces - Preprint }


\author[1]
{\fnm{Sohair} \sur{Abdullah}
}

\author[2]{\fnm{Jane} \sur{McDougall}}

\affil[1]{\orgdiv{Department of Physics}, \orgname{University of Wisconsin}, \orgaddress{\street{Street}, \city{Madison}, \postcode{100190}, \state{WI}, \country{USA}}}


\affil[2]{\orgdiv{Department of Mathematics and Computer Science}, \orgname{Colorado College}, \orgaddress{\street{14 E. Cache La Poudre}, \city{Colorado Springs}, \postcode{80904}, \state{CO}, \country{USA}}}


\abstract{
We define a family of minimal surfaces that we call rosette minimal surfaces. These surfaces are obtained as lifts of the rosette harmonic mappings via a Weierstrass-Enneper equation. 
The rosette harmonic mappings are known to be univalent harmonic functions, indexed by the natural numbers $n\ge3$ and a real parameter $\beta$ and which are distinct up to rotations and reparametrizations for $\beta$ belonging to a half-open interval of length $\pi$. We describe here how rosette harmonic mappings for $n=6$ were discovered as harmonic shears of a conformal mapping onto a symmetric four-pointed cross. The rosette minimal surfaces are also indexed by two parameters, and are distinct up to proper rigid motions for even natural numbers $n\ge4$ and the parameter $\beta$ restricted to a half-open interval of length $\pi/2$ that includes a multiple of $\pi/2$. As graphs defined on the closed unit disk, the rosette minimal surfaces are each self-conjugate for a given $n$. When $\beta$ is an odd multiple of $\pi/2$, the completion of the rosette minimal surface includes a saddle tower. When $n=4$, the completed saddle tower is embedded, and is the triply periodic minimal surface known as the CLP surface, first explored by H.A. Schwarz. We describe the bi-infinite circular cylinders of maximal radius that remain disjoint from the CLP surface with axes in three mutually orthogonal directions. Due to the presence of glide plane symmetry, we classify the space group for the CLP surface as ``Pbam" in the Hermann-Mauguin system.}




\maketitle

\section{Introduction }

\begin{figure}[h]
\centering
\includegraphics[scale=.75]{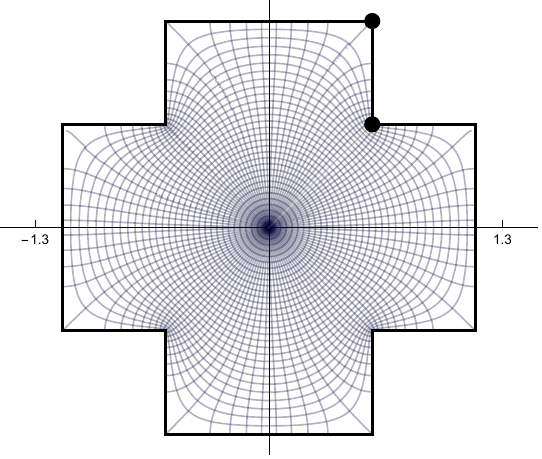}
\caption{Image of a regular polar grid in $\mathbb{D}$ under the conformal mapping $\phi(z)$ onto a regular 12-sided cross-shaped polygonal region. The vertices $\phi(1)$ and $\phi(e^{i \pi/6})$ are each indicated by a dot.}
\label{crossO}
\end{figure}

 We study minimal surfaces in $\mathbb{R}^{3}$ that lift, via the Weierstrass-Enneper equations for harmonic mappings, as graphs over the (planar) rosette harmonic mappings. The rosette harmonic mappings, as described in 
 \cite{RosetteMappings}, exist for any natural number $n \ge 3$, but the first such mapping was obtained for $n=6$ using the shear construction of Clunie and Sheil-Small \cite{ClunieSheilSmall}. This shear is obtained from a conformal mapping onto a symmetric cross shaped region, with right angled vertices (see Figure \ref{crossO}). The conformal mapping is obtained using a Schwarz Christoffel transformation on the unit disk, with twelfth roots of unity as prevertices. 
    The resulting harmonic mapping has unexpected reflectional and rotational symmetry, which is atypical for a shear. 
    It is natural to consider the shear of the conformal mapping onto the `unrotated' cross region, with sides not aligned with the coordinate axes, even though this conformal mapping does not meet the convexity assumption of the shear construction (Figure \ref{crossX}). The resulting shear is nevertheless a distinct harmonic mapping with the same surprising reflectional and rotational symmetries.
    The harmonic mappings in Figure \ref{cross} and in Figure \ref{crossX} are, respectively the rosette harmonic mappings $f_{\pi/2}$, and $f_0$  (both for $n = 6$). The harmonic mappings appeared in \cite{RosetteMappings}, and are defined here again in Section \ref{HM}.  

\noindent We can also consider rotations of the conformal mapping onto the cross shaped region in Figure \ref{crossO} by an angle $\beta/2$ (in view of the definition of the rosette harmonic mappings in \cite{RosetteMappings}). This is accomplished by pre-multiplying the conformal map with the constant $c = e^{i\beta/2}$. The resulting shears (still for $n=6$) lead to a larger set of harmonic mappings $f_\beta$ which are distinct for $\beta \in (-\pi/2,\pi/2]$. The graphs of $f_0$ and $f_{\pi/2}$ become smooth deformations of one another as the real parameter $\beta$ varies - see Figures \ref{cross}, \ref{crossX}, and \ref{crossOff}. We note that all planar graphs illustrated in this article are images of a regular polar grid in $\mathbb{D}$.


\noindent The rosette harmonic mappings described thus far for $n=6$ can be obtained not only through the shears described above, but by modifying the analytic and co-analytic parts of the standard harmonic mapping onto a n-cusped hypocycloid: $f(z) = z + \overline{z}^{(n-1)}/(n-1)$. The modification is accomplished by multiplying the analytic part $z$ and co-analytic part ${z}^{(n-1)}/(n-1)$ by certain $_2F_1$ hypergeometric functions. A similar modification to the n-cusped hypocyloid for any $n\ge 3$ leads to harmonic mappings with similar properties as for $n=6$. These mappings $f_\beta$ are described in detail in \cite{RosetteMappings} where importantly, their univalence for any real $\beta$ and any natural number $n\ge 3$ is established. 
We describe conditions for which minimal surfaces can be `lifted' from the harmonic mappings $f_\beta$ using Weierstrass-Enneper equations. We also describe the properties of the resulting surfaces, one of which extends to a triply periodic minimal surface first described by H. A. Schwarz in \cite{SchwarzBook}. What is perhaps the first example of this surface in physical form appeared in an expository article in \cite{AMSNewsMay2022}. In Section \ref{HM} we begin with basic theory of harmonic mappings, and describe the conformal mapping of Figure \ref{crossO} and its shear. In Section \ref{MinimalGraphs} we obtain explicit parametrizations of the rosette minimal surfaces that extend to the closed unit disk. 
    We also show that in fixing an even integer $n$, and allowing $\beta$ to vary, we obtain an associate family of minimal surfaces, and for $\beta$ in any half-open interval of length $\pi$ (rather than $2\pi$) we obtain all possible rosette minimal surfaces for a fixed $n$, up to proper rigid motions. Moreover each rosette minimal surface is self-conjugate. 
    In Section \ref{MSProps} we also show that whenever $n$ is even and $\beta=\pi/2$, we generate a saddle tower. For these surfaces, vertical line segments correspond to the boundary values of $f_\beta$ having arcs of constancy, and on the remaining arcs of the unit circle, the surface has constant height. In Section 5 we describe the completion of the saddle tower for $n=4$. We show that it is a triply periodic minimal surface and identify the surface.    

\section{Harmonic Mappings and Shears} 
\label{HM}

We begin with definitions and some basics from the theory of planar harmonic mappings. A \textbf{harmonic mapping} $f$ is a complex valued univalent harmonic function defined on a region in the complex plane $\mathbb{C}$. Throughout this article we use $\mathbb{D}$ to describe the open unit disk $\{z\in\mathbb{C}:|z| < 1\}$.
For any harmonic mapping $f,$ we write $f=h+\bar{g}$ where $h$ and $g$ are analytic, and call $h$ and $g$ the \textbf{analytic} and \textbf{co-analytic} parts, respectively, of $f$. The decomposition is unique up to the constant terms of $h$ and $g,$ and $h+\bar{g}$ called the \textbf{canonical decomposition }of $f$\textbf{. \ }
The Jacobian $J_{f}$ of $f$ is given by 
$J_{f}\left( z\right) =\left\vert
f_{z}\left( z\right) \right\vert ^{2}-\left\vert f_{\bar{z}}\left( z\right)
\right\vert ^{2}=\left\vert h^{\prime }\left( z\right) \right\vert
^{2}-\left\vert g^{\prime }\left( z\right) \right\vert ^{2}$. 
We say that $f$ is \textbf{sense-preserving} if $J_{f}\left( z\right) >0$ in $\mathbb{D}.$ For a harmonic function, a theorem of L\v{e}wy \cite{Lewy} states that the mapping $f$ is locally one-to-one if $J_{f}$ is non-vanishing in $\mathbb{D}$. We restrict our attention to sense-preserving mappings, without loss of generality since we can instead consider the conjugate function. Thus $f$ is locally one-to-one and sense-preserving if and only if $\left\vert
g\right\vert <\left\vert h\right\vert $ and thus, there exists a meromorphic
function called the \textbf{analytic dilatation} of $f$ given by $\omega
_{f}\left( z\right) =g^{\prime }/h^{\prime }.$ We refer here to the analytic dilatation of $f$ simply as the \textbf{dilatation} of $f$. For more information on harmonic mappings see \cite{PeterHMBook} and \cite{ECA}.

\noindent We call a domain \textbf{convex in the horizontal direction} (CHD) if any line parallel to the real axis intersects the set in a segment, or is the empty set. For example, the cross shaped domain in Figure \ref{crossO} is CHD, whereas the cross shaped domain in Figure \ref{crossX} is not CHD. We now state the theorem of Clunie and Sheil-Small that appears in \cite{ClunieSheilSmall} (see also \cite{ECA} Section 4.5). Throughout this article we take region to mean an open connected subset of $\mathbb{C}$.

\medskip
\noindent\textbf{Theorem A Shear construction} \emph{Let}
$\phi $ \emph{be a conformal map from} $\mathbb{D}$ \emph{onto a domain that is CHD and let} $\omega_f$ \emph{be a given dilatation with }$|\omega_f| < 1$ \emph{on} $\mathbb{D}$. \emph{Then if} $h$ \emph{and} $g$ \emph{satisfy }
\begin{equation*}
\phi ^{\prime }=h^{\prime }-g^{\prime }\text{ and }\omega_f =g^{\prime
}/h^{\prime }
\end{equation*}%
\emph{the function }$f=h+\bar{g}$ \emph{is a harmonic mapping (univalent), with dilatation }$\omega_f $. \emph{The function }$f$ \emph{is called the }\textbf{shear} \emph{of }$\phi $ \emph{with dilatation }$\omega_f$.
\medskip

\noindent We now apply this theorem to a conformal mapping onto the symmetric cross shaped region shown in Figure \ref{crossO}. We derive a formula for that conformal mapping. Recall the Schwarz-Christoffel mapping $\phi$ from the unit disk $\mathbb{D}$ onto a region bounded by a polygon with $m$ vertices (see for example Section 5.1 of \cite{ECA}). We denote the exterior angles at the kth vertex by $b_{k}\pi$ radians, and use pre-vertices $\zeta_{k} \in \partial \mathbb{D}$ for $1 \le k \le m$ for which $\zeta_k$ maps to the kth vertex of the polygon. A formula for $\phi$ that maps $\mathbb{D}$ onto a $m$-gon with the specified exterior angles is given by 
\begin{equation}
\label{SC}
\phi\left(  z\right)  =c\int_{0}^{z}\frac{1}{\left(  w-\zeta_{1}\right)
^{b_{1}}\left(  w-\zeta_{2}\right)  ^{b_{2}}\cdots\left(  w-\zeta_{m}\right)
^{b_{m}}}dz+d,
\end{equation}
where $c$ and $d$ are constants that scale, translate and rotate the image of $\phi(z)$.
We apply this Schwarz-Christoffel formula to obtain a conformal mapping onto the region with polygonal boundary in Figure \ref{crossO}. The exterior angles there are $-\pi/2$ at the four non-convex corners, and $\pi/2$ at the eight convex corners. We take the first vertex to be the non-convex vertex in the first quadrant, with exterior angle $b_1 = -\pi/2$, and the subsequent vertices are ordered by increasing argument. Thus in equation (\ref{SC}), we let $m=12,$ $b_{3k-2}=-1/2,$ and $b_{3k-1}=b_{3k}=1/2,$ for $k=1,2,3,4,$ and $d=0.$ We define $\zeta = e^{i \pi/6},$ and use the twelfth roots of unity $\{\zeta^k: 0 \le k < m\}$ as our pre-vertices, where $\zeta_1=1$, $\zeta_2=\zeta$, $\zeta_3=\zeta^2$, and so on. Equation (\ref{SC}) becomes
\begin{align*}
\phi\left(  z\right)   & =c\int_{0}^{z}\frac{\left(  w-\zeta%
^{0}\right)  ^{1/2}\left(  w-\zeta^{3}\right)  ^{1/2}\left(  w-\zeta
^{6}\right)  ^{1/2}\left(  w-\zeta^{9}\right)  ^{1/2}}{
{\displaystyle\prod}
\left\{  \left(  w-\zeta^{j}\right)  ^{1/2}:j\in\{1,2,4,5,7,8,11\}\right\}
}dw\\
& =c\int_{0}^{z}\frac{\left(  w-1\right)  \left(  w-i\right)  \left(
w+1\right)  \left(  w+i\right)  }{\sqrt{w^{12}-1}}dw
\end{align*}
Modifying $c$ to account for multiplications by $(-1)$ under the root, and assuming $|c|=1$ we obtain
\begin{equation}
 \phi_\tau\left(  z\right) =  
 e^{i\tau} \int_{0}^{z}\frac
{1 - w^4}{\sqrt{1-w^{12}}}dw,
\label{phi}
\end{equation}
where $\tau\in\mathbb{R}$. This integral can be computed in terms of hypergeometric $\,_2F_1$ functions. The required integration formulae are in Proposition \ref{hypint}. We first define the hypergeometric infinite series. 

\begin{definition}
\label{ABC}
Let $A$, $B$, and $C$ be complex numbers. Then for all $z\in \mathbb{D}$ we define the hypergeometric series by
\[
\,_{2}F_{1}\left( A,B;C;z\right) = \sum_{k=0}^\infty \frac{(A)_k (B)_k}{(C)_k \, k!}z^k
\]
where  $(x)_k$ is the \textbf{rising factorial}
\[
 (x)_k = x\cdot (x+1) \cdots (x+k-1).
\]
If $C$ is non-zero and not a negative integer then this represents a series, and when infinite the radius of convergence is $1$. Convergence extends to hold on $\overline{\mathbb{D}}$ when, for instance, $\operatorname{Re}(C-B-A)>0$ (see for example Section 29 of \cite{Rainville}). 
\end{definition}

\begin{proposition}
\label{hypint} Let $k$ and $m$ be integers with $m \neq 0$. The
following integration formulae hold for $z\in \mathbb{D}:$%
\begin{equation}
\int_{0}^{z}\frac{w^{k}}{\left(  1-w^{m}\right)  ^{1/2}}dw
=\frac{z^{k+1}}{k+1}\text{ }_{2}F_{1}\left(  \frac12,\frac{k+1}{m},1+\frac{k+1}{m}
,z^{m}\right) \label{hypg1}
\end{equation}

\end{proposition}

\begin{proof}
We apply the Euler representation Theorem 16 of \cite{Rainville} to the
$_{2}F_{1}$ hypergeometric series,
\[
\int_{0}^{1}\frac{t^{B-1}\left(  1-t\right)  ^{C-B-1}}{\left(  1-tz\right)^{A}}dt=\frac{\Gamma\left(  B\right)  \Gamma\left(  C-B\right)  }%
{\Gamma\left(  C\right)  }\text{ }_{2}F_{1}\left(  A,B;C,z\right).
\]
Here we have $A=1/2$, 
$B= \left(  k+1 \right)  /m,$ and 
$C=1+ \left(  k+1\right)  /m$ in Definition \ref{ABC},
and $z^{m}$ replaces $z$. Since $C$ is not an integer and $\operatorname{Re(C)}> \operatorname{Re(B)} > 0$, the Euler representation holds for $z\in \mathbb{D}$. Noting that $\operatorname{Re}(C-B-1)=0$ the Euler
representation becomes
\begin{equation}
\int_{0}^{1}\frac{t^{\left(  k+1\right)  /m-1}}{\left(  1-tz^{m}\right)
^{1/2}}dt=\frac{\Gamma\left(  \left(  k+1\right)  /m\right)  \Gamma\left(
1\right)  }{\Gamma\left(  \left(  k+1\right)  /m+1\right)  }\text{ }_{2}%
F_{1}\left(  \frac{1}{2},\frac{k+1}{m};1+\frac{k+1}{m};z^{m}\right)
.\label{hint}%
\end{equation} 
Using the well known property $z\,\Gamma\left(  z\right)  =\Gamma\left(
z+1\right)  $ of the gamma function, the constant on the right reduces to
$m/\left(  k+1\right)  $ .$\ $\ Setting $w^{m}=tz^{m}$ so that $t=\left(
w/z\right)  ^{m}$ and $dt=\left(  1/z\right)  m\left(  w/z\right)  ^{m-1}dw,$
we have%
\[
t^{\left(  k+1\right)  /m-1}=\left(  w/z\right)  ^{k+1-m}\text{ so }t^{\left(
k+1\right)  /m-1}dt=m\left(  1/z\right)  \left(  w/z\right)  ^{k}dw,
\]
and the integral $\left(  \ref{hint}\right)  $ becomes
\[
\int_{0}^{z}\frac{m\left(  1/z\right)  \left(  w/z\right)  ^{k}}{\left(
1-w^{m}\right)  ^{1/2}}dw
=\frac{m}{k+1}\text{ }_{2}F_{1}\left(  \frac{1}%
{2},\frac{k+1}{m};1+\frac{k+1}{m};z^{m}\right).
\]

Multiplying this through by $z^{k+1}/m$ we obtain (  \ref{hypg1}).
\end{proof}

\noindent We now compute the conformal mapping $\phi_\tau(z)$ from its integral form in equation (\ref{phi}) by applying Proposition \ref{hypint}. Using $m = 12$, $k=0$ and $k=4$ we obtain 
\begin{equation}
\phi_\tau(z) =e^{i\tau}
z\,_{2}F_{1}\left(  \frac12,\frac{1}{12};\frac{13}{12};z^{12}\right)- e^{i\tau}\frac15 z^5\,_{2}F_{1}\left(  \frac12,\frac{5}{12};\frac{17}{12};z^{12}\right).
\label{conf}
\end{equation}
We note that 
\begin{equation}
\label{phiprime}
    \phi_\tau'(z) = e^{i\tau}\left(
    \frac1{\sqrt{1-z^{12}}}-\frac{z^{4}}{\sqrt{1-z^{12}}}
    \right).  
\end{equation}
We now apply the shear construction of Theorem A to $\phi_\tau$.
\begin{proposition}
\label{firstshear}
The shear of the conformal mapping (\ref{conf}) with 
$\tau=(2k+1)\pi/4$ for integers $k$ is the (univalent and CHD) harmonic mapping with dilatation $z^4$ given by
\begin{align}
f(z) =e^{i\tau}z\,_{2}F_{1}\left(  \frac{1}{2},\frac{1}{12};\frac{13}{12};z^{12}\right) + e^{-i\tau}\frac{1}{5}\overline{z^{5}\,_{2}F_{1}\left(  \frac{1}{2},\frac{5}{12};\frac{17}{12};z^{12}\right)}.
\end{align}
\end{proposition}
\begin{proof}
Applying Theorem A to the conformal mapping $\phi_\tau$, we solve the equations 
\[
    \phi_\tau ^{\prime }=h_\tau^{\prime }-g_\tau^{\prime }\text{ and }\omega_f =g_\tau^{\prime}/h_\tau^{\prime }
\]
where $\tau$ is real. Because of the simple form of $\phi'_\tau$ in (\ref{phiprime}) we solve by inspection and obtain
\[
    h_\tau(z) =
e^{i\tau}z\,_{2}F_{1}\left(  \frac12,\frac{1}{12};\frac{13}{12};z^{12}\right)
\text{ and }   g_\tau(z) = e^{i\tau}\frac15 z^5\,_{2}F_{1}\left(  \frac12,\frac{5}{12};\frac{17}{12};z^{12}\right).
\] 
We note that 
$h_\tau(z)=e^{i\tau}h_6(z)$ and
$g_\tau(z)=e^{i\tau}g_6(z)$ where $h_6(z)$ and  $g_6(z)$ are defined Definition 3.1 of \cite{RosetteMappings}. We obtain $h_\tau(z)$ and $g_\tau(z)$ in this way for any $\tau\in\mathbb{R}$, but to conclude univalence from Theorem A, the assumption of the conformal map $\phi_\tau(z)$ being CHD must be met.  It is visually obvious that $\phi_\tau$ is CHD when $\tau=(2k+1)\pi/4$ for integers $k$. To see this more formally, we apply Proposition 4.5 of \cite{RosetteMappings}.  The magnitudes of $h_\tau'$ and $-g_\tau'$ are equal on the disk boundary, and their arguments at $e^{it}$ for $t\in(0,\pi/6)$ are respectively 
$\tau+3pi/4-2t$ and $\tau-\pi/4+2t$. Therefore the resulting tangent vector to $\phi_\tau(e^{it})$, for $t\in(0,\pi/6)$, has constant argument $\tau+\pi/4$. If we let $\tau=\pi/4$ and add any multiple of $\pi/2$ to this, then the boundary of $\phi(e^{it})$ for $t\in(0,\pi/6)$ is parallel to the coordinate axes, and only for these values of $\tau$. By construction of this conformal mapping, with corners of $\pm\pi/2$, the tangent vectors on the boundary of $\mathbb{D}$ are also parallel to the coordinate axes, where defined, so that $\phi$ does map onto a CHD domain for these values of $\tau$.  
\end{proof}

\begin{figure}[!h]
\centering
\includegraphics[scale=.8]{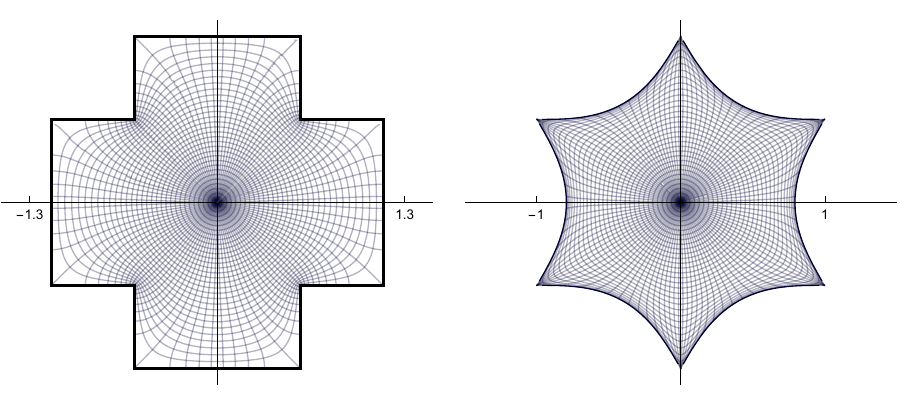}
\caption{The harmonic mapping $f_{\pi/2}$ (right) is the shear with dilatation $z^4$ of the conformal mapping $\phi_{\pi/4}$ of Proposition \ref{firstshear} onto the cross-shaped polygonal region that was illustrated in Figure \ref{crossO} (left).}
\label{cross}
\end{figure}


\begin{remark}
When $\tau= \pi/4$ we can apply the shear construction with dilatation $z^4$ to the conformal mapping $\phi(z)$ in (\ref{conf}) to obtain a univalent shear. We can compute the shear for other choices of $\tau\in\mathbb{R}$, but if $\tau\neq\pi/4$ then $\phi_\tau$ may no longer be CHD, so the resulting shear may not be univalent. Yet we proved in \cite{RosetteMappings} that the shears described in Proposition \ref{firstshear} for any $\tau$ are in fact univalent. See for example Figure \ref{crossX} where  $\tau = 0$ and Figure \ref{crossOff} where  $\tau = \pi/4$. 
\end{remark}

\begin{figure}[ptb]
\includegraphics[scale=.8]{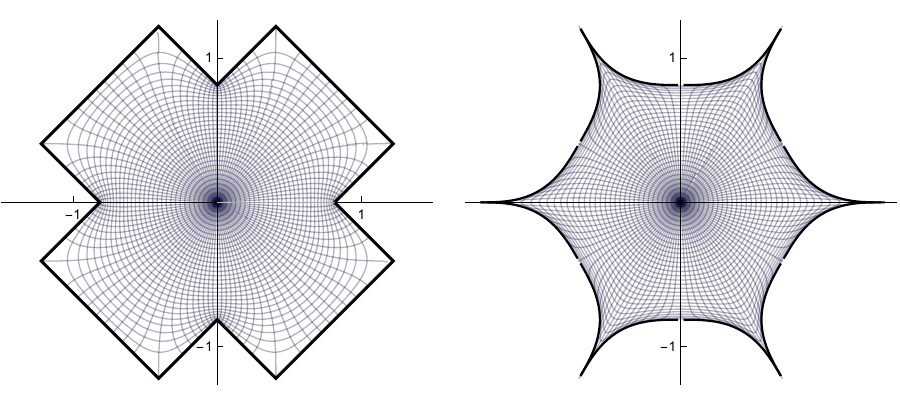} 
\caption{The harmonic mapping $f_{0}$ of Definition \ref{rosetteDef} 
(right) is the shear with dilatation $z^4$ of the conformal mapping $\phi_0$ of (\ref{conf}). }
\label{crossX}
\end{figure}

\begin{figure}[ptb]
\centering
\includegraphics[scale=.8]{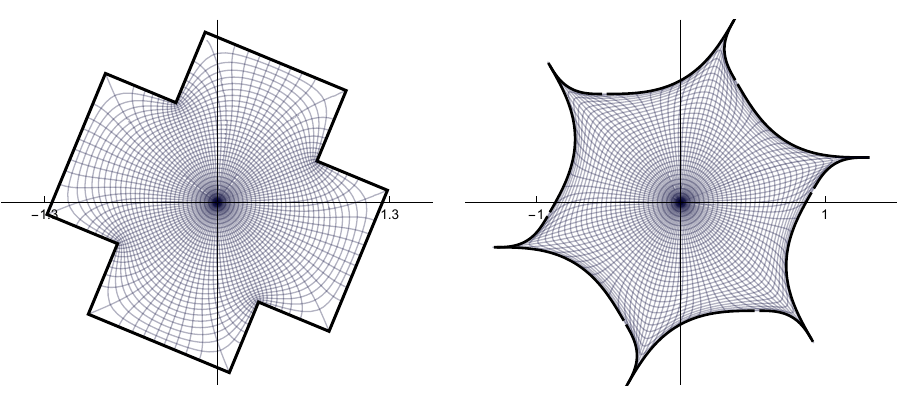} 
\caption{
The harmonic mapping $f_{\pi/4}$ with $n=6$
(right) is the shear with dilatation $z^4$ of the conformal mapping $\phi_{\pi/8}$ of (\ref{conf}).}
\label{crossOff}
\end{figure}

\noindent Figure \ref{crossX} and Figure \ref{crossOff} contrast with Figure \ref{cross} in
that neither the shear nor the conformal map is CHD, and so we cannot draw the conclusion that the shear is univalent. We can however view the shears as distortions of the hypocycloid harmonic mapping defined on $\mathbb{D}$ by 
\[
f(z) = z + \overline{z}^{n-1}/(n-1)
\]
for $n=6$, and in fact for any $n\ge 3$ if we use appropriately modified hypergeometric factors. We define the set of rosette harmonic mappings, for each $n\in\mathbb{N}$ with $n\geq3$, and for each $\beta \in \mathbb{R}$. This duplicates Definition 3.5 of \cite{RosetteMappings}, except we allow $n=2$ to define $h_2$ and $g_2$.

\begin{definition}
\label{rosetteDef}Let $\mathbb{D}$ denote the unit disk. Let $n$ be an integer,
$n\geq2$. For $z\in\overline{\mathbb{D}},$ we define the hypergeometric functions $H_{n}\left(
z\right)  =\,_{2}F_{1}\left(  \frac{1}{2},\frac{1}{2n},1+\frac{1}%
{2n},z\right)  $ and $G_{n}\left(  z\right)  =\,_{2}F_{1}\left(  \frac{1}%
{2},\frac{1}{2}-\frac{1}{2n},\frac{3}{2}-\frac{1}{2n},z\right)  .$ We
define
\[
h_{n}\left(  z\right)  =z\,H_{n}\left(  z^{2n}\right)  ,\text{ \ }g_{n}\left(
z\right)  =\frac{z^{n-1}}{n-1}G_{n}\left(  z^{2n}\right)  ,\text{ }z\in\overline
{\mathbb{D}}.
\]
The \textbf{rosette harmonic mapping} for a given $n\ge 3$ and $\beta\in
\mathbb{R}$ is defined by
\begin{equation}
\label{fbet}
f_{\beta}\left(  z\right)  =e^{i\beta/2}h_{n}\left(  z\right)  +e^{-i\beta
/2}\overline{g_{n}\left(  z\right)  },\text{ }z\in\overline{\mathbb{D}}.
\end{equation}

\end{definition}

\noindent The subscript $\beta$ in (\ref{fbet}) describes a relative rotation of $\beta$ radians of the analytic and anti-analytic parts of the rosette harmonic mapping $f_0$, each being rotated by $\beta/2$ radians. In Theorem 5.2 of \cite{RosetteMappings} we gave a direct proof of the univalence of the rosette harmonic mappings. For integers $n\geq2$ and $\beta\in\mathbb{R},$ we also have the derivatives
\begin{equation}
\label{deriv}
h_{n}^{\prime}\left(  z\right)  =\frac{1}{\sqrt{1-z^{2n}}},\text{ and \ }%
g_{n}^{\prime}\left(  z\right)  =\frac{z^{n-2}}{\sqrt{1-z^{2n}}},\text{ }z\in
\mathbb{D}.
\end{equation}
Clearly the dilatation of $f_\beta$ is $\omega_{f_\beta}(z)=z^{n-2}$. For $n>2,$ $h_{n}$ and $g_{n}$ of Definition \ref{rosetteDef} are distinct
from one another, but for $n=2$ we have $h_2$ and $g_2$ equal, and $h_{2}$ is ia Schwarz-Christoffel mapping from the unit disk onto a square. The function $h_2$ plays a particular role in describing the height function of the rosette minimal surfaces, to be described in Section \ref{MinimalGraphs}.


\section{Minimal Graphs from Rosette Harmonic Mappings}
\label{MinimalGraphs}

We now find minimal surfaces from the rosette harmonic mappings through a Weierstrass-Enneper formula. The height function is expressed in terms of a hypergeometric function which is also a well-known conformal Schwarz-Christoffel mapping onto a square. We extend the surface to be defined on the closed unit disk, and then describe the surface parametrization on the boundary, with observations about extreme height values attained there. We also describe symmetries, the associate family, and the self-conjugacy of the surfaces. 

\subsection{Minimal Graphs on the Closed Unit Disk}
The harmonic mapping provides the first two coordinates through the real and imaginary parts of $f_\beta$, and the height function is the third coordinate of our parametrization of a minimal graph through Theorem B, the Weierstrass-Enneper Theorem. This can be found for example in Section 2.6 of \cite{ECA}.

\medskip
\noindent\textbf{Theorem B Weierstrass-Enneper} \emph{Let}
$f=h+\bar{g}$ \emph{be a sense preserving harmonic univalent mapping of the unit disk} $\mathbb{D}$\emph{ onto a domain} $\Omega\subseteq\mathbb{C}$
\emph{with dilatation }$\omega_{f}=g^{\prime}/h^{\prime}.$
\emph{If the dilatation has an analytic square root, then the
isothermal parametrization}

\begin{equation*}
X\left(  u,v\right)  =\left(  \operatorname{Re}f\left(  u+iv\right)
,\operatorname{Im}f\left(  u+iv\right)  ,2\operatorname{Im}\int_{0}%
^{u+iv}\sqrt{g^{\prime}\left(  \zeta\right)  h^{\prime}\left(  \zeta\right)
}d\zeta\right), 
\label{WE}%
\end{equation*}

\noindent \emph{where }$u+iv\in \mathbb{D},$ 
\emph{defines a minimal graph. The Gauss map $G(u,v)$, considered as the complex conjugate of the stereographic projection of the normal vector to the complex plane, is described by } $G(z) = -i/\sqrt{\omega_f(z)}.$

\medskip
\noindent We refer to the minimal graph in the Weierstrass-Enneper Theorem as the \textbf{lift} of the harmonic mapping $f,$ and say that $f$ \textbf{lifts} to a minimal surface. The third coordinate of the parametrization $X(u,v)$ in Theorem B is called the
\textbf{height function} of the minimal graph. We apply Theorem B to the rosette harmonic mappings $f_{\beta}$ of Definition \ref{rosetteDef}.


\begin{proposition}
\label{height} Let $n\in
\mathbb{N},$ where $n$ is evenm $n\geq4$ and $\beta$ is real. We obtain the height function for $f_\beta$ as
\begin{equation*}
\frac{4}{n}\operatorname{Im} 
    e^{i\beta/2}h_{2}\left(  z^{n/2}\right)
    =
    \frac{4}{n}\operatorname{Im}e^{i\beta/2} z^{n/2}\,_{2}F_{1}\left(  \frac12,\frac14;\frac54;z^{2n}\right), \qquad z\in \mathbb{D}.
\end{equation*} 
\end{proposition}

\begin{proof}
By Theorem 5.2 of \cite{RosetteMappings},  $f_{\beta}$ is a harmonic mapping, and by Theorem 3.10 (i), the dilatation of $f_\beta$ is $\sqrt{\omega_f(z)}=z^{n/2-1}$ is analytic for the stated values of $n$. By Theorem B we compute  
\[
2\operatorname{Im}\int_{0}^{z}e^{i\beta/2}\sqrt{g_{n}^{\prime}\left(
\zeta\right)  h_{n}^{\prime}\left(  \zeta\right)  }d\zeta=2\operatorname{Im}e^{i\beta/2}\int_{0}^{z}\frac{\xi^{n/2-1}}{\sqrt{1-\xi^{2n}}}d\xi
.\]
Applying Proposition \ref{hypint} with $k=n/2-1$ and $m=2n,$ the
integral evaluates to%
\begin{equation*}
\frac2n {z^{n/2}}\,_{2}F_{1}\left(  \frac{1}{2},\frac{1}{4};\frac{5}{4};z^{2n}\right)
=\frac{2}{n}h_{2}\left(  z^{n/2}\right)
\end{equation*}
and we obtain the stated height function.
\end{proof}

\noindent The rosette harmonic mappings $f_\beta$ of Definition \ref{rosetteDef} extend to the boundary of the disk. This is also true for $h_2(z)$ that defines the height function. The analytic functions $h_n$ and $g_n$ are continuous on $\overline{\mathbb{D}}$ and differentiable everywhere on $\overline{\mathbb{D}}$ except at the $2nth$ roots of unity (see Proposition 3.3 of \cite{RosetteMappings}). We therefore define the lifts of the rosette harmonic mappings in Proposition \ref{height} on the closed unit disk.  
 
\begin{definition}
\label{MSparam}
Let $n\in
\mathbb{N},$ where $n$ is even and $n\geq4$. Let the harmonic mapping $f_{\beta}$ be
defined as in Definition $\ref{rosetteDef}$ where $\beta \in \mathbb{R}$. Let $X_\beta$ be the surface on the closed unit disk parametrized by%
\begin{equation*}
X_{\beta}\left(  z\right)  =\left(  \operatorname{Re}f_{\beta}\left(
z\right)  ,\operatorname{Im}f_{\beta}\left(  z\right)  ,\operatorname{Im}\left(\frac{4}{n}  e^{i\beta/2}h_{2}\left(  z^{n/2}\right) \right)
\right), \qquad z\in \overline{\mathbb{D}}.
\end{equation*}
We refer to this surface as the \textbf{rosette minimal surface} for the given $n$ and $\beta$.
\end{definition}

\begin{remark}
\label{SCheight}
    The mapping $h_2(z)= z\,_{2}F_{1}\left(  \frac12,\frac14;\frac54;z^{4}\right)$ is a standard Schwarz-Christoffel mapping from the unit disk onto a square - see Exercise 5.19 of \cite{ECA}. The fourth roots of unity are pre-vertices, and map to the vertices $h_2(e^{ik\pi/2})$ which map to $h_2(1)e^{ik\pi/2}$ on the coordinate axes for integers $k$. 
\end{remark}

\noindent The next proposition describes how the symmetries that exist when $z=re^{ ik\pi/(2n)}$ in the hypergeometric functions $H_n$ and $G_n$ give rise to symmetries in $h_n$ and $g_n$. This carries over to corresponding symmetries in $f_\beta$ and $X_\beta$, addressed later in this section. 

\begin{proposition}
\label{line2line}
   Let $n\in\mathbb{N}$ and $n\ge2$, and suppose $h_n$ and $g_n$ are defined as in Definition \ref{rosetteDef}. Then for integers $k$ we have 
    \begin{equation}
    \label{spokeshg}
        h_n(e^{ik\pi/n}z)= e^{ik\pi/n}h_n(z) \text{  and  }
        g_n(e^{ik\pi/n}z)= (-1)^ke^{-ik\pi/n}g_n(z).
    \end{equation}
    
    We also have
    \begin{equation}
    \label{spokeshghalf}
        h_n\left(e^{\pm i\pi/(2n)}z\right)= 
        e^{\pm i\pi/(2n)}zH_n(-z^{2n})
     \text{  and  }
        g_n\left(e^{\pm i\pi/(2n)}z\right)= \pm ie^{\mp i\pi/(2n)}\frac{z^{n-1}}{n-1}G_n(-z^{2n}),
    \end{equation}
   and in particular for $n=2$ for integers $j$
    \begin{equation}
        \label{spokesh2}
        h_2(e^{ ij\pi/4}z)=   e^{ij\pi/4} zH_2((-1)^jz^{4}).
    \end{equation} 
   
\end{proposition}

\begin{proof}
Equations (\ref{spokeshg}) hold by Proposition 3.3 of \cite{RosetteMappings} for $n\ge3$, and the proof extends to the case $n=2.$
The formula for $h_n\left(e^{\pm i\pi/(2n)}z\right)$ follows easily, as does the corresponding one for $g_n$ since
\[
 g_n\left(e^{\pm i\pi/(2n)}z\right)= e^{\pm i\pi\frac{n-1}{2n}}\frac{z^{n-1}}{n-1}G_n(-z^{2n})= \pm i e^{\mp i\pi/(2n)}\frac{z^{n-1}}{n-1}G_n(-z^{2n}).
\]
If $j$ is even then (\ref{spokesh2}) follows from (\ref{spokeshg}). If $j$ is odd then $e^{ ij\pi/4}$ is either $e^{\pm i\pi/4}$ or $-e^{\pm i\pi/4}$ and in each case (\ref{spokesh2}) follows from (\ref{spokeshghalf}).
\end{proof}

\noindent For a fixed even $n\in\mathbb{N}$, $n\ge4$, various values of the parameter $\beta$ lead to the same surface, up to a proper rigid motion. The next proposition shows that after allowing for reparametrizations and rigid motions, we need only consider $X_\beta$ for $\beta\in[0,\pi/2].$

\begin{proposition}
\label{DiffBet} 
 Let $n\in \mathbb{N},$ where $n$ is even, $n\geq4$.
\begin{enumerate}[(i)]
    \item For any $\beta \in \mathbb{R}$ the minimal graphs $X_{\beta}$ and $X_{-\beta}$ are rotations of one another about the real axis by angle $\pi$.
    
    \item For any $\beta \in \mathbb{R}$ the surface $X_{\beta+\pi}$ is a reparametrization and rotation of $X_\beta$. Thus $X_{\beta}(\overline{\mathbb{D}})$ and $X_{\beta+\pi}(\overline{\mathbb{D}})$ are proper rigid motions of one another.

    \item Let $I$ be a closed interval of length $\pi/2$ with endpoints that are multiples of $\pi/2$. Then $\{X_{\beta}:\beta\in I\}$ includes all rosette minimal surfaces, in that if $\beta'\in\mathbb{R}$ then either $X_{\beta'}$ or a rotation and reparametrization of $X_{\beta'}$ is in the set $\{X_{\beta}:\beta\in I\}$. Moreover if $\beta$ and $\beta'$ are distinct values in $I$, then the surfaces $X_{\beta}(\overline{\mathbb{D}})$ and $X_{\beta'}(\overline{\mathbb{D}})$ are distinct in that they are not proper rigid motions of one another. Any set $\{X_{\beta}:\beta\in I_1\}$ where $I_1$ is a closed interval of length less than $\pi/2$, or that has length $\pi/2$ but with endpoints that are not multiples of $\pi/2$ fails to contain all rosette minimal surfaces.  
\end{enumerate}
\end{proposition}

\begin{proof}
   We consider the revolution by an angle of $\pi$ radians of the parametrization $X_\beta(z)$ around the real axis. The projection into the plane $f_\beta(z)$ becomes a reflection in the real axis, and the height function becomes negative after the rotation. Therefore a parametrization of the revolved surface is given by 
\[
   X(z)
    =\left(
    \operatorname{Re}(\overline{f_{\beta}(z))},
    \operatorname{Im}(\overline{f_{\beta}(z))},-\operatorname{Im}\left(\frac4n e^{i\beta/2}h_2(z^{n/2})\right)
    \right).
\]
We showed in Proposition 3.8 (ii) of \cite{RosetteMappings} that $f_\beta$ and $f_{-\beta}$ are reflections of one another in the real axis, and we can replace $\overline{f_{\beta}(z))}$ by
$f_{-\beta}(\bar{z}).$
Since $h_2(z)$ also has reflectional symmetry in the real axis, we see that $e^{-i\beta/2}h_2(\bar{z}^{n/2})$ and $e^{i\beta/2}h_2(z^{n/2})$ have opposite imaginary parts, so we can rewrite the height function 
$-\operatorname{Im}\frac4n(e^{i\beta/2}h_2(z^{n/2})$ as $-\operatorname{Im}\frac4n(e^{-i\beta/2}h_2(\bar{z}^{n/2})$, and our parametrization for the revolved surface $X_\beta$ becomes
\[
 X(z)
    =\left(
    \operatorname{Re}(f_{-\beta}(\bar{z})),
    \operatorname{Im}(f_{-\beta}(\bar{z})),\operatorname{Im}\frac4n(e^{-i\beta/2}h_2(\bar{z})^{n/2}
    \right).
\]
Thus $X(z)=X_{-\beta}(\bar{z})$, which is a (sense-reversing) reparametrization of $X_{-\beta}(z)$, so they are the same surface, occupying the same points in space.

For part (ii), $f_\beta$ and $f_{\beta+\pi}$ are related by Theorem 3.8 of \cite{RosetteMappings} by
$f_{\beta+\pi}\left(  z\right)
=e^{i\gamma}f_{\beta}(e^{-i\pi/n}z),$ where $\gamma = \pi/2+\pi/n$.
We rewrite $X_{\beta+\pi}(z)$ in the form
$(\operatorname{Re}(e^{i\gamma}f_{\beta}(e^{-i\pi/n}z)),\operatorname{Im}(e^{i\gamma}f_{\beta}(e^{-i\pi/n}z)),\operatorname{Im}\frac4n(e^{i(\beta+\pi)/2}h_2(z^{n/2}))
$.
Reparametrizing we obtain
\[
X_{\beta+\pi}(e^{i\pi/n}z) = \left(\operatorname{Re}(e^{i\gamma}f_{\beta}(z)),
\operatorname{Im}(e^{i\gamma}f_{\beta}(z)),\operatorname{Im}\left(\frac4n(e^{i(\beta+\pi)/2}
h_2((e^{i\pi/n}z)^{n/2}))\right)
\right).
\]
However by Proposition \ref{line2line},
\[
h_2((e^{i\pi/n}z)^{n/2})=h_2(iz^{n/2})=ih_2(z^{n/2})
\]
so the height function for $X_{\beta+\pi}(e^{i\pi/n}z)$ becomes 
\[
\operatorname{Im}\left( \frac{4}{n}e^{i(\beta+\pi)/2}(i)h_2(z^{n/2})\right)=-\operatorname{Im}\left(\frac{4}{n}e^{i\beta/2}h_{2}(z^{n/2})\right)
\]
which is the opposite of the height function for $X_{\beta}(z)$.  
Rotating by $2\pi/n$ around the axis orthogonal to the complex plane passing through zero, as in the proof of Proposition \ref{symm0}, the height function becomes positive. After this rotation, the reparametrization $X_{\beta+\pi}(e^{i\pi/n}z)$ becomes a rotation by $\gamma + 2\pi/n$ around the axis orthogonal to the complex plane passing through the origin of $X_{\beta}(z)$ (any odd multiple of $2\pi/n$ can be used). While the two surfaces do not occupy the same points of space, they are rotations of one another about the axis described. 
To prove part (iii) we now let $J=[0,\pi/2]$ and let $\beta\in\mathbb{R}$. Then there is an integer $m$ for which $\beta = \beta'+m\pi$, where $\beta'\in (-\pi/2,\pi/2]$. By part (ii) of the theorem repeated $|m|$ times, we see that the surface $X_\beta$ is a reparametrization and rotation of $X_{\beta'}$.  Moreover if $\beta'<0$ then by part (i) of this theorem, $X_{\beta'}$ is a rotation of $X_{-\beta'}$ where $-\beta'>0$. Thus any rosette minimal surfaces is, up to rotation, $X_{\beta}$ for some $\beta\in J.$ 
To see that each surface $X_\beta$ for $\beta\in (0,\pi/2)$ is distinct from any other, refer to the proof of Corollary 4.14 of \cite{RosetteMappings}, in which the angle in the plane between the axis of the cusp through $f_{\beta}(1)$ (which is parallel to the real axis), and the line from zero to $f_{\beta}(1)$, is given by $C\tan(\beta/2)$ for some $C>0$. Since this angle is positive and distinct for each $\beta\in(0,\pi/2)$, the surfaces $X_{\beta}$ are also distinct. Since $f_{0}$ and $f_{\pi/2}$ have reflectional symmetry, which is absent for $f_{\beta}$ when $\beta\in(0,\pi/2)$, the surfaces $X_{0}$ and $X_{\pi/2}$ are both distinct from any $X_{\beta}$ for $\beta\in(0,\pi/2)$. The surfaces $X_{0}$ and $X_{\pi/2}$ are also distinct from one another, since $f_{0}$ has cusps while and $f_{\pi/2}$ does not. We conclude that for any $\beta$ and $\beta'$ in $J$ that the surfaces $X_{\beta}$ and $X_{\beta'}$ are distinct. 
We have now shown that the interval $J$ has the properties described in part (iii), and by applying part (i) to the surfaces for each $\beta\in J$, we see that the same is true of $-J$. Now let $I=[k\pi/2,(k+1)\pi/2]$ where $k\in\mathbb{N}$. Then either $I=J+\frac k2\pi$ when $k$ is even, or $I= -J+ \frac{k+1}{2}\pi$ when $k$ is odd. In either case, if $\beta \in I$ we apply part (ii) of the theorem repeatedly, $k/2$ times if $k$ is even and $(k+1)/2$ times if $k$ is odd. 
Finally, if $I$ is an interval of length $\pi/2$ for which the endpoints are not an integer multiple of $\pi/2$, then $I$ contains an even multiple of $\pi/2$, or an odd multiple of $\pi/2$, but not both. Therefore the set of surfaces $X_\beta$ for which $\beta\in I$ contains a surface that is a revolution of $X_0$ or $X_{\pi/2}$, but not both. Therefore not all rosette harmonic mappings are represented in such an interval, and the only such intervals are $[k\pi/2,(k+1)\pi/2]$, where $k\in\mathbb{Z}$. 
\end{proof}

\noindent In subsections \ref{cnrS} and \ref{symmS} we describe the boundary curves and symmetries of the rosette minimal surfaces. We will restrict our attention to $\beta \in [0,\pi/2]$, since any rosette minimal surface is a proper rigid motion and reparametrization of some $X_\beta$ with $\beta$ in that range. 

\subsection{Corners on the Boundary of the Minimal Graphs}
\label{cnrS}

\begin{figure}[h]

\centering\parbox{5cm}{
\includegraphics[width=5.5cm]{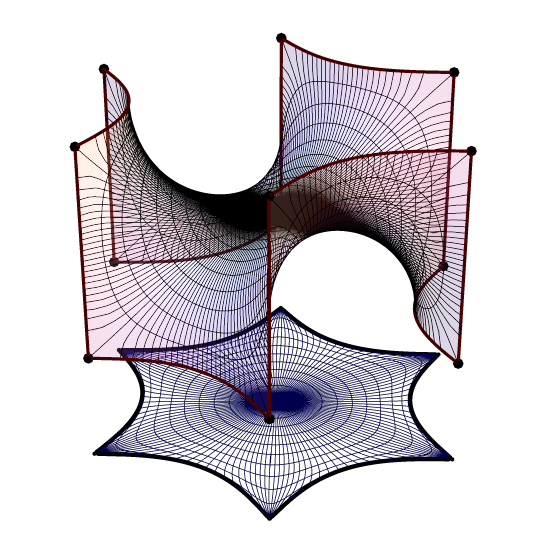}
} \qquad\begin{minipage}{5cm}
\includegraphics[width=6cm]{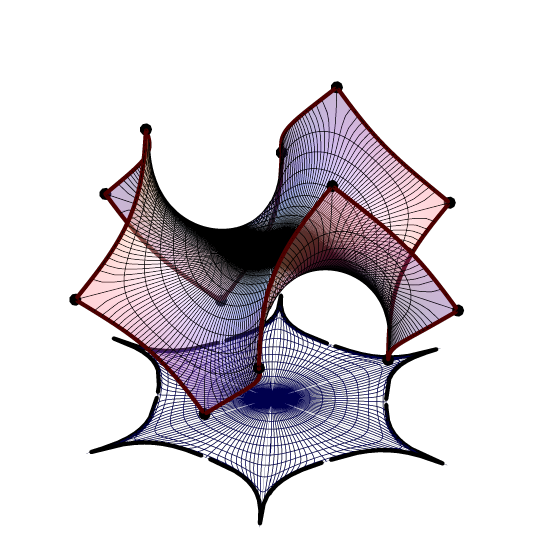}
\end{minipage}\begin{minipage}{5cm}
\includegraphics[width=6cm]{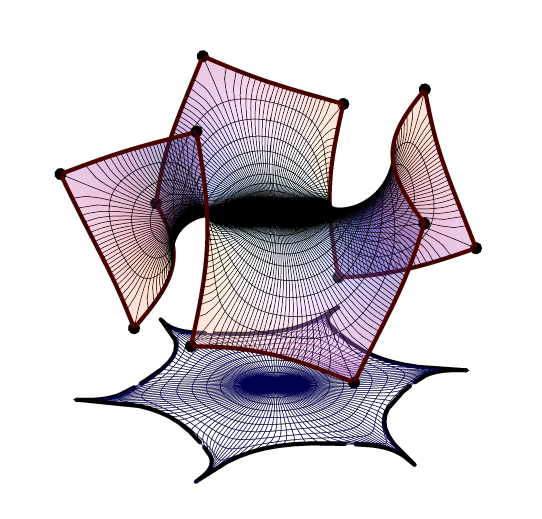}
\end{minipage}
\caption{Minimal graphs $X_{\beta}$ for $n=6$, with $\beta=\pi/2$ (top), $\beta=0$ (lower left), and $\beta=\pi/4$ (lower right), which are the lifts of 
the rosette harmonic mappings in Figures 2, 3, and 4 respectively. Each minimal graph is shown with its projection $f_\beta(\overline{\mathbb{D}})$ onto $\mathbb{C}$, rendered below the complex plane for ease of viewing. Dots on the boundary curves $X_{\beta}(e^{it})$ indicate corners. The $n$ cusps and $n$ removable nodes can be seen in the projections $f_\beta(\overline{\mathbb{D}})$ in the bottom two graphics, and the $n$ nodes and $n$ mid-nodal points can be seen in the projection $f_{\pi/2}(\overline{\mathbb{D}})$ in the top graphic.}%
\label{surf6}%
\end{figure}

We now consider the space curves that are the images of $\partial\mathbb{D}$ under $X_\beta$, where $0\le\beta\le\pi/2$ and $n\ge 4$. Figure \ref{surf6} shows typical graphs $X_\beta$ for $n=6$. 
The boundary curves of the surfaces shown in Figure \ref{surf6} appear to oscillate between local maxima and minima in distance from $\mathbb{C}$. The abrupt changes of direction of the boundary curve are {\bf corners}. We show in Proposition \ref{corners} and Theorem \ref{cornersPi2} that there are $2n$ distinct corners for the boundary curve $X_\beta(e^{it})$. Since the boundary curve is in part determined by the plane curve $f_\beta(e^{it})$, we will also recall the cusps, nodes and removable nodes of $f_\beta$ described in \cite{RosetteMappings}. First we define the corner of a continuous space curve. Let $\eta \left( t\right) $ be a space curve. An \textbf{isolated singular point} of $\eta$ is a point 
$\eta \left(t_{0}\right) $ at which the derivative of $\eta ^{\prime }\left( t_0\right) $ is zero, or not defined, but for which $\eta ^{\prime }\left( t\right) $ 
is defined and non-zero in a neighborhood of $t_{0}$ ($t_{0}$ is an interior point of the domain of $\eta$). Consider the limits
\begin{equation}
\lim_{t\rightarrow t_{0}^{-}}\frac{\eta^{\prime }(t)}{|\eta^{\prime }(t)|}  \text{ and } \lim_{t\rightarrow t_{0}^{+}}\frac{\eta^{\prime }(t)}{|\eta^{\prime }(t)|} 
\label{dir}
\end{equation}
which are semi-tangent directions on either side of $\eta(t_0)$. When these limits exist we obtain vectors on the unit sphere.  An isolated singular point $\eta \left(t_{0}\right)$ at which both semi-tangent limits in (\ref{dir}) exist, but are not equal, is a \textbf{corner.}

\noindent Similar definitions apply to plane curves, and the term cusp used in \cite{RosetteMappings} for the planar boundary curves $f_\beta(e^{it})$ described isolated singular points where the semi-tangent arguments changed by $\pi$. The curves $f_\beta(e^{it})$ that have cusps also have isolated singular points, where the semi-tangents have the same argument. In \cite{RosetteMappings} we referred to these points where the semi-tangents do not change sign as removable nodes. In contrast, the curve $f_{\pi/2}(e^{it})$ has no cusps or removable nodes, and in fact is not regular due to its arcs of constancy. However it can be reparametrized to be regular except at the isolated singular points where $t=2k\pi/n$, $k\in\mathbb{Z}$. The isolated singular points of the reparametrized curve have semi-tangents differing by an angle not equal to $\pi$. These corners were defined in \cite{RosetteMappings} as nodes. Thus the curves  $f_{\beta}(e^{it})$ have cusps and removable nodes when $\beta$ not an odd multiple of $\pi/2$, and $f_{\pi/2}(e^{it})$ has nodes, as defined in \cite{RosetteMappings}.

\noindent In Figure \ref{surf6} the surfaces $X_{\beta}(\overline{\mathbb{D}})$ are shown along with their projections $f_{\beta}(\overline{\mathbb{D}})$ onto $\mathbb{C}$ (the projections are displayed somewhat below the complex plane, for ease of viewing). 
Cusps of the projections of $f_\beta$ are seen in the lower two graphics of Figure \ref{surf6},  recognized by the pointed parts of the boundary curves. The removable nodes in those same graphics are more difficult to discern (but are clearly illustrated in Figure 5 of \cite{RosetteMappings}, for instance). For $f_{\pi/2}$ the boundary curve has neither cusps nor removable nodes, but the nodes are clearly visible in the top graphic of Figure \ref{surf6}, again recognized as the pointed parts of the boundary curve.
The boundary curve $X_{\beta}\left( e^{it}\right)$ has as its first two coordinates the real and imaginary parts
of $f_{\beta}\left( e^{it}\right)$. To identify corners, we therefore examine the height function on the boundary of the unit disk, which brings us to Lemma \ref{hasymp}.
\begin{lemma}
\label{hasymp}
Let $n\in\mathbb{N}$ where $n$ is even and $n\geq 4$ and let 
$\beta\in[0,\pi/2]$. The function 
$h_{2}\left( e^{int/2}\right)$
is continuous and piecewise differentiable. For $j\in\mathbb{Z}$ and $t\in (( j-1)\pi/n, j\pi /n)$,
\begin{equation*}
\label{derivt}
\frac{d}{dt}\left( h_{2}\left( e^{int/2}\right) \right) =\frac{i e^{i( j \pi/2-\pi/4)}}
{\sqrt{8}\sqrt{\left\vert \sin nt\right\vert }}, 
\end{equation*}
and the derivative of the height function in Proposition \ref{height} is
\begin{equation*}
\frac{d}{dt}\operatorname{Im}\left(\frac{4}{n} e^{i\beta /2}h_{2}( e^{int/2})\right) =
\sqrt{2}\frac{\sin \left(\beta /2+\pi /4+j\pi /2\right) }{\sqrt{\left\vert \sin nt\right\vert }}.
\end{equation*}
\begin{enumerate}[(i)]
    \item When $\beta\in[0,\pi/2)$ the derivative has constant sign for 
    $t\in (( j-1)\pi/n,j\pi /n)$, which is positive when 
    $j\equiv 0\, \bmod \, 4$ or 
    $j\equiv 1\, \bmod\,4 $, and negative when 
    $j\equiv 2\, \bmod\,4$ or $j\equiv 3\, \bmod\,4$. 
    \item When $\beta=\pi/2$ the height function achieves its maximum and minimum values $\pm\frac{2\sqrt2}{n} h_2(1)$. The derivative of the height function for $t\in (( j-1)\pi/n,j\pi /n)$ is zero for odd values of $j$, but has the sign described in (i) when $j$ is even. 
\end{enumerate}
\end{lemma}
\begin{proof} From the derivative of $h_n$ in (\ref{deriv}), we compute $\frac{d}{dz}\left( h_{2}\left( z^{n/2}\right) \right) =\frac{nz^{n/2-1}}{2\sqrt{1-z^{2n}}}$ for $z\in \overline{\mathbb{D}}$. Writing $\frac1{\sqrt{1-e^{i2nt}}}$ in polar form we further calculate  
\begin{equation*}
\frac{d}{dt}\left( h_{2}\left( e^{int/2}\right) \right) =\frac{i\frac{n}{2}e^{int/2}e^{i\theta }}{\sqrt{%
2}\sqrt{\left\vert \sin nt\right\vert }},
\end{equation*}
where $\theta = \arg(1/\sqrt{1-e^{i2nt}})
=\frac12\arctan \left( \frac{\sin \left( 2nt\right) }{\cos \left(2nt\right) -1}\right)$. The half-angle formula for cotangent gives \[
\theta =\frac12\arctan(\cot(nt)) =j\pi/2 - \pi/4 - nt/2,
\]
where the summand $j\pi/2$ maintains $\theta$ in the range 
$(-\pi,\pi)$ for $t\in ((j-1)\pi/n,j\pi/n)$. On the interval $(0,\pi/n)$ this is simply $\pi/4-nt/2$.  Clearly the derivative exists on $t\in ((j-1)\pi/n,j\pi/n)$ since $\sin(nt)=0$ only when $t$ is a multiple of $\pi/n$. We take the imaginary part and multiply by $4/n$ to obtain the derivative of the height function. For part (i) the claims for the sign of the derivative of the height function follow easily from the argument $\beta/2+\pi/4+j\pi/2$ of sine; since $\beta\in[0,\pi/2)$, $\beta/2+\pi/4$ is in the first quadrant so that the sine remains positive precisely when we add $j\pi/2$ for $j\equiv 0\, \bmod\,4$ and $j\equiv 1\, \bmod\,4$. 
For (ii) we assume that $\beta=\pi/2$. The mapping $e^{i\pi /4}h_2$ is a Schwarz Christoffel mapping onto a square centered on $0$ and with sides of length $\sqrt2\, h_2(1)$, parallel to the coordinate axes (note that $1$ maps to the first quadrant corner of this square). The maximum value of the imaginary part is therefore half the sidelength, The height function has maximum value $\frac{2\sqrt2}{n} h_2(1)$. By symmetry the minimum height is the negative of this, so the extrema of the height values are as stated. The sign of $\sin(\pi/2+j\pi/2)$ is easily seen to be as stated in (i), for even values of $j$.
\end{proof}
\noindent We show that the space curves $X_\beta(e^{it})$ are regular except for isolated singularities at $t=j\pi/n$, for $2n$ successive integers $j$, and that all of these isolated singular points are corners. We begin with the case $0\le\beta<\pi/2$ in Proposition \ref{corners} and prove the case $\beta = \pi/2$ in Theorem \ref{cornersPi2}. For $X_\beta$ when 
$\beta\in[0,\pi/2)$, the lower two graphics in Figure \ref{surf6} suggest that the extreme values of $X_\beta$ project not to the cusps of $f_\beta$ but to the removable nodes. We now show this to be the case. 
\begin{proposition}
\label{corners} Let $n\in\mathbb{N},$ where $n$ is even and $n\geq4$. Let $\beta\in[0,\pi/2)$ and let $X_\beta(z)$ be defined on $\overline{\mathbb{D}}$ as in Definition \ref{MSparam}. Then the height function of $X_\beta(z)$ achieves its global maximum and global minimum on the disk boundary. Moreover, $X_\beta(e^{it})$ is a regular curve with $2n$ distinct corners $X_\beta(e^{ij\pi/n})$, for $j=0,1,\cdots,2n-1$. When $j$ is odd, the height function has an extreme value at the corner $X_\beta(e^{ij\pi/n})$, which is a maximum when $j=1$, and alternates between the global maximum and the global minimum for successive odd integers. The corner $X_\beta(e^{ij\pi/n})$ projects to the removable node  of $f_\beta$ when $j$ is odd. When $j$ is even, $X_\beta(e^{ij\pi/n})$ is a corner at which the height function is not an extreme value, and the corner $X_\beta(e^{ij\pi/n})$ projects to the cusp $f_\beta(e^{ij\pi/n})$.
\end{proposition}
\begin{proof}
Since the height function is harmonic, it has no local extrema in the interior of the disk, and all local extrema must all occur on the disk boundary. We therefore examine the boundary curve $X_\beta(e^{it})$. The real and imaginary parts of $f_\beta(e^{it})$ form the first two coordinates of $X_\beta(e^{it})$. The third coordinate of $X_\beta(e^{it})$ is the height function $\operatorname{Im}\left(\frac{4}{n}e^{i\beta /2}h_{2}( e^{int/2})\right)$. Locating isolated singular points of $X_\beta(e^{it})$ requires us to examine isolated singular points of $f_\beta(e^{it})$, as well as the derivative of $\operatorname{Im}\left(\frac{4}{n}e^{i\beta /2}h_{2}( e^{int/2})\right)$.  By Corollary 4.10 in \cite{RosetteMappings}, $f_\beta(e^{it})$ is regular except for isolated singular points at $t=j\pi/n$ for $j\in\mathbb{Z}$. By the same corollary, $f_{\beta }\left( e^{ij\pi /n}\right)$ is a cusp when $j$ is even and a removable node when $j$ is odd. 
For even $j$, since $f_{\beta}(e^{i j \pi/n})$ is a cusp, the first two coordinates of the semi-tangents of $X_{\beta}$ at $X_{\beta}(e^{i j \pi/n})$ are not equal or parallel, so we conclude that $X_{\beta}(e^{i j \pi/n})$ is a corner. Each such corner projects to a cusp, and Lemma \ref{hasymp} (i) shows that the sign of the derivative does not change at  
 $t= j\pi/n$, so the height function does not have a local extremum. On the other hand Lemma \ref{hasymp} (i) shows that when $j\equiv 1\, \bmod\,4$ the 
 derivative of the height function changes from positive to negative at $t=j \pi/n$, and when $j\equiv 3\, \bmod\,4$ the change is from negative to positive. Thus when $j$ is odd the semi-tangents of $X_\beta(e^{i t})$ for $t=j \pi/n$ are distinct so that $X_{\beta}(e^{i j \pi/n})$ is a corner, and the height function has local maxima and local minima when $t=j \pi/n$ that alternate for successive odd integers $j$ as claimed.  By rotational symmetry in Proposition \ref{symm0} we conclude that the local extrema at these corners are global extrema. 
\end{proof}
\noindent We now consider the surface $X_{\pi/2}$ which has boundary arcs of $\partial \mathbb{D}$ on which the height function is constant.

\begin{theorem}
\label{cornersPi2} Let $n\in\mathbb{N},$ where $n$ is even and $n\geq4$, and consider intervals
$((j-1)\pi /n,j\pi /n)$ for $j=0,1,\cdots,2n-1$. The height function of the boundary curve $X_{\pi /2}(e^{it})$ is constant on these intervals when $j$ is odd, and the projection $f_{\pi /2}(e^{it})$ of $X_{\pi /2}(e^{it})$ to the complex plane is constant on these intervals when $j$ is even. The maximum and minimum values of the height function on $\mathbb{D}$ are $\pm\frac{2\sqrt2}{n}h_2(1)$.  Moreover we have the following:
\begin{enumerate}[(i)]
    \item When $j$ is odd, the height function has constant value $\frac{2\sqrt2}{n}h_2(1)$ for $j\equiv 1\, \bmod\,4 $, and constant value $-\frac{2\sqrt2}{n}h_2(1)$ for $j\equiv 3\, \bmod\,4 $. There are $n$ distinct curves $X_{\pi /2}(e^{it})$ with constant height values for $t\in ( (j-1)\pi /n,j\pi /n)$, for $n$ successive odd integers $j$.  
    \item For even values of $j$ the height function is strictly monotonic on $( (j-1)\pi /n,j\pi /n)$ and assumes all values between the extreme values $\pm\frac{2\sqrt2}{n}h_2(1)$. The height function is increasing for $j\equiv 0\, \bmod\,4 $ and decreasing for $j\equiv 2\, \bmod\,4 $, and for $n$ successive even integers $j$ we obtain $n$ distinct line segments $X_{\pi /2}(e^{it})$ orthogonal to $\mathbb{C}$ for $t\in ( (j-1)\pi /n,j\pi /n)$, each of which projects to a distinct node of $f_{\pi /2}$.
\end{enumerate} 
Thus $X_{\pi /2}(e^{it})$ is a continuous, piecewise regular curve, and includes $n$ line segments and $n$ curves of constant height. The endpoints of these segments are distinct corners $X_{\pi /2}(e^{ik\pi/n})$ of the boundary curve for $2n$ successive integers $k$.
\end{theorem}

\begin{proof}
By Corollary 4.11 of \cite{RosetteMappings}, $f_{\pi /2}(e^{it})$ is constant for $t\in ( (j-1)\pi /n,j\pi /n)$ for even values of $j$, and so is not a regular curve. However by Lemma \ref{hasymp} (ii), the derivative of the height function is strictly positive or strictly negative on those same intervals so $X_\beta(e^{it})$ is regular there. For odd values of $j$, Theorem 4.9 (ii) of \cite{RosetteMappings} states that $f_{\pi /2}( e^{it})$ has non-zero derivative on $((j-1)\pi/n,j\pi/n)$. Therefore $X_{\pi /2}( e^{it})$ is regular for $t\in [0,2\pi]$ except for isolated singularities when $t=j\pi/n$. By Lemma \ref{hasymp}, when $j$ is even the non-zero sign of the derivative of the height function on $((j-1)\pi/n,j\pi/n)$ is the same as the sign of $\sin((j+1)\pi/2)$, so is increasing when $j \equiv  0 \,(\bmod 4)$ and is decreasing when $j \equiv  2 \,(\bmod 4)$. The curve $X_{\pi/2 }\left( e^{it}\right) $ is clearly continuous, and in considering the derivative of the height function in Lemma \ref{hasymp}, the constant value of the height function is a local maximum when when $j \equiv  1 \,(\bmod \,4)$, and a local minimum on $((j-1)\pi/n,j\pi/n)$ when $j \equiv  3 \,(\bmod \,4)$. By Lemma \ref{hasymp} (ii), the maximum and minimum values are $\pm\frac{2\sqrt{2}}{n}h_2(1)$. By the rotational symmetry described in Proposition \ref{symm0} these extrema must be global extrema.  
\end{proof}
\subsection{Symmetries of the Minimal Graphs}
\label{symmS}
While the rosette harmonic mappings $f_\beta$ have n-fold rotational symmetry, the rosette minimal surfaces $X_\beta$ do not, and instead have n/2-fold rotational symmetry. We address rotational symmetry in Proposition \ref{symm0} below. As in the previous subsection and in view of Proposition \ref{DiffBet}, we assume that $\beta\in[0,\pi/2]$ in what follows, but we note that the proof of the proposition below applies for any real $\beta$. By symmetry of $X_{\beta}$ we mean a transformation of space that preserves $X_{\beta}(\overline{\mathbb{D}})$
\begin{proposition}
\label{symm0} 
Let $n\in\mathbb{N},$ where $n$ is even and $n\geq4$. Let $\beta \in [0,\pi/2]$ and let $l_S$ be the axis orthogonal to the complex plane that passes through $0$, oriented so when we take the real and imaginary axes together with $l_S$ as a third coordinate, we obtain a right handed system. Rotation by $2\pi/n$ about $l_S$ is not a symmetry of $X_{\beta}$, but the image of $X_{\beta}(\overline{\mathbb{D}})$ under this transformation is the reflection 
of $X_{\beta}(\overline{\mathbb{D}})$ in the complex plane. Rotation by $4\pi/n$ about $l_S$ is a symmetry of $X_{\beta}$ but $X_{\beta}(\overline{\mathbb{D}})$ is not invariant for any smaller angle of rotation. Thus the surface $X_{\beta}$ has rotational symmetry of order $n/2$ about $l_S$. 
\end{proposition}
\begin{proof} 
We consider a positive rotation as one that is counter-clockwise when viewed from the ``positive" part of the axis $l_S$. Theorem 3.10 (ii) of \cite{RosetteMappings} shows that $f_\beta$ has rotational symmetry of order $n$ via the equation $e^{i\frac{2\pi}{n}}f_\beta(z) = f_\beta(e^{i\frac{2\pi}{n}}z)$, so $2\pi/n$ is the smallest angle through which rotation about $l_S$. We show that rotating by $2\pi/n$ about $l_S$ is not a symmetry of $X_\beta(\overline{\mathbb{D}})$. Upon rotation by $2\pi/n$, the rotated minimal graph $X_\beta(z)$ is parametrized by  
\begin{equation*}
\left(
\operatorname{Re}\left(e^{i\frac{2\pi}{n}}f_{\beta}(z)\right),
\operatorname{Im}\left(e^{i\frac{2\pi}{n}}f_{\beta}(z)\right),
\operatorname{Im}\left(\frac4n e^{i\beta/2}h_{2}(z^{n/2})\right)
\right).
\end{equation*}
By the symmetry of $f_\beta$, this is the same as 
\begin{equation*}
\left(
\operatorname{Re}f_{\beta}(e^{i\frac{2\pi}{n}}z),
\operatorname{Im}f_{\beta}(e^{i\frac{2\pi}{n}}z),
\operatorname{Im}\left(\frac{4}{n}e^{i\beta/2}h_{2}(z^{n/2})\right)
\right).
\end{equation*}
We reparametrize, replacing $z$ by $e^{-i\frac{2\pi}{n}}z$
and obtain, using Proposition \ref{line2line}
\[
h_{2}\left(  \left(  e^{-\frac{i2\pi}{n}}z\right)  ^{n/2}\right)  =h_{2}\left(
e^{-i\pi}z^{n/2}\right) =  h_{2}\left( -z^{n/2}\right)=  -h_{2}\left( z^{n/2}\right).
\]
Thus after reparametrization, we have the rotated surface
\begin{equation}
\left(
\operatorname{Re}f_{\beta}(z),
\operatorname{Im}f_{\beta}(z),
-\operatorname{Im}\left(\frac{4}{n}e^{i\beta/2}
h_{2}(z^{n/2})\right)
\right).
\label{refparam}
\end{equation}
Due to the opposite height function in (\ref{refparam}), this parametrizes the reflection of $X_\beta$ in $\mathbb{C}$. Rotating again by $2\pi/n$ for a total rotation of $4\pi/n$, the sign of the height function changes once again and we obtain the original parametrization $X_\beta(z)$. Thus rotation of the surface by $4\pi/n$ about $l_S$ is a symmetry of the surface, while rotation by $2\pi/n$ about $l_S$ is not. There is no smaller angle of rotation possible since otherwise $f_\beta(\mathbb{D})$ would have rotational symmetry of order greater than $n$. 
\end{proof} 
\noindent The proof of this proposition shows that the reflection of the surface $X_\beta$ in the complex plane is equivalent to a rotation about the axis $l_S$. 
\begin{corollary}
\label{reflect} 
Let $n\in\mathbb{N},$ where $n$ is even and $n\geq4$. Let $\beta \in [0,\pi/2]$ and let $l_S$ be defined as in Proposition \ref{symm0}. We use $R_\mathbb{C}$ to denote reflection in the complex plane, and so denote the reflection of $X_{\beta}(\overline{\mathbb{D}})$ in the complex plane by 
$R_\mathbb{C}(X_{\beta}(\overline{\mathbb{D}}))$. Then $R_\mathbb{C}(X_{\beta}(\overline{\mathbb{D}}))$ is the image of $\overline{\mathbb{D}}$ under the isothermal parametrization in (\ref{refparam}). Moreover, $R_\mathbb{C}(X_{\beta}(\overline{\mathbb{D}}))$ is a rotation of $X_{\beta}(\overline{\mathbb{D}})$ about $l_S$ by $2\pi/n$, and the rotation about $l_S$ by $2\pi/n$ of $R_\mathbb{C}(X_{\beta}(\overline{\mathbb{D}}))$ is the set $X_{\beta}(\overline{\mathbb{D}})$.
\end{corollary}
\begin{proof}
The proof of Proposition \ref{symm0} shows that the reflection of $X_\beta$ is also a rotation about $l_S$ by $2\pi/n$. The rotation of the reflected graph by $2\pi/n$ is also a rotation by $4\pi/n$ about of $X_{\beta}(\overline{\mathbb{D}})$, where rotation by $4\pi/n$ is a symmetry of $X_\beta$.
\end{proof}
\noindent In \cite{RosetteMappings} we described rotations and reflections that generate the dihedral symmetry of order $2n$ of both $f_0(\mathbb{D})$ and $f_{\pi/2}(\mathbb{D})$, for $n\in\mathbb{N}$ and $n\ge 3$. Here we complete the description of the $2n$ axes of reflectional symmetry of $f_0(\overline{\mathbb{D}})$, and the $2n$ axes of reflectional symmetry of $f_{\pi/2}(\overline{\mathbb{D}})$, that will be needed for describing the corresponding symmetries of $X_0(\overline{\mathbb{D}})$ and of $X_{\pi/2}(\overline{\mathbb{D}})$. 
We now define additional boundary points of $f_{\pi/2}(\mathbb{D})$ that we call {\bf mid-nodal points}, that fall symmetrically between neighboring nodes. We will only work with mid-nodal points for $f_{\pi/2}$ but we define these for $f_\beta$ when $\beta$ is an odd multiple of $\pi/2$.
\begin{definition}
\label{mid-nodal}
    Let $\beta$ be an odd multiple of $\pi/2$ and $n\in\mathbb{N}$, where $n\ge3$ and $f_\beta$ be the rosette harmonic mapping of Definition \ref{rosetteDef}. A point $p$ on the boundary curve $f_{\beta}(e^{it})$ is a {\bf mid-nodal point} if there are two nodes 
    $f_{\beta}(e^{it_0})$ and $f_{\beta}(e^{i(t_0+2\pi/n)})$ so that 
    $p\in f_{\beta}([e^{it_0},e^{i(t_0+2\pi/n)}])$ and $p$ is equidistant from the two nodes, as measured by arclength. 
\end{definition}

\noindent Mid-nodal points can be visually identified in the upper graphic of Figure \ref{surf6} as the six points of $f_{\pi/2}(e^{it})$ that have minimum modulus - these can be seen to occur on the boundary midway between any neighboring pair of nodes. 
In Proposition \ref{mnp} we show that $f_{\pi/2}$ has $n$ mid-nodal points, each of which is a point in a line of symmetry for the graph $f_{\pi/2}(\overline{\mathbb{D}})$. We also show that there are lines of symmetry associated with the nodes of $f_{\pi/2}$, and lines of symmetry associated with the cusps and removable nodes of $f_{0}$. First we explain what we mean by reflectional symmetry, and how it is recognized. 
We say that a complex valued function $f$ has {\bf reflectional symmetry in the line} $L_2$ {\bf with respect to the line} $L_1$, if whenever $z$ and $z'$ in the domain of $f$ are reflections in $L_1$, the points $f(z)$ and $f(z')$ are reflections in $L_2$. 
We will describe symmetries for functions $f(z)$ defined on $\mathbb{\overline{D}}$, where the lines $L_1$ and $L_2$ pass through the origin, so there exist angles $\gamma$ and $\eta$ such that $L_2$ contains the points $w$ such that $arg(w) = \eta$, and $L_1$ contains the points $z$ such that $arg(z) = \gamma$. A pair of points $z$ and $z'$ in $\mathbb{D}$ that are reflections in $L_1$ can then be written $z=e^{i\gamma}z_0$ and $z'=e^{i\gamma}\overline{z_0}$ for some $z_0\in \mathbb{D}$. For such functions $f$, we write $f$ has reflectional symmetry in the line $L_2$ with respect to the line $L_1$ with directions determined by angles $\eta$ and $\gamma$ respectively in an equivalent form: for all $z_0\in \mathbb{\overline{D}}$ where $z=e^{i\gamma}z_0$ and $z'=e^{i\gamma}\overline{z_0}$, the points $f(z)$ and $f(z')$ are reflections in $L_2$, so there exists $Z\in\mathbb{C}$ for which 
\begin{equation}
f(e^{i\gamma}z_0) = e^{i\eta} Z  \text{ and }f(e^{i\gamma}\overline{z_0}) = e^{i\eta} \overline{Z}.
\label{reflectsymm}
\end{equation}
Equation (\ref{reflectsymm}) an be written more compactly as $
e^{-i\eta} f(e^{i\gamma}z_0)=
    e^{i\eta}\overline{  f(e^{i\gamma}\overline{z_0})}$.
In the next proposition we describe reflectional symmetries for $f_0$ and $f_{\pi/2}$. Before stating the proposition, we show that $f_{\pi/2}(e^{-i\pi/(2n)})$ satisfies Definition \ref{mid-nodal} and is a mid-nodal point. 
To do this we let $n\ge3$ and consider $f_{\pi/2}(e^{-i\pi/(2n)})$ and $f_{\pi/2}(e^{i3\pi/(2n)})$ which by Remark 4.12 in  \cite{RosetteMappings} are nodes of $f_{\pi/2}$. These two nodes are the images of the intervals $[-\pi/n,0]$ and $[\pi/n,2\pi/n]$ respectively. The midpoint of the endpoints $0$ and $\pi/n$ is $\pi/(2n)$. We will show that $f_{\pi/2}$ has reflectional symmetry in the ray from $0$ to the point 
   $f_{\pi/2}(e^{i\pi/(2n)})$, with respect to the ray from $0$ with argument $\pi/(2n)$. 
We show first that the image $f_{\pi/2}(re^{ i\pi/(2n)})$ for $r\in[-1,1]$ is a segment. Because we will need a similar calculation involving $re^{- i\pi/(2n)}$ in Proposition \ref{mnp}, we will carry out this calculation using $re^{\pm i\pi/(2n)}$.
Using (\ref{spokeshghalf}) we calculate 
\begin{align}
 f_{\pi/2}\left(e^{\pm i\pi/(2n)}z\right)&= 
 e^{i\pi/4}e^{\pm i\pi/(2n)}zH_n(-z^{2n})\mp e^{-i\pi/4} i e^{\pm i\pi/(2n)}\frac{\overline{z^{n-1}}}{n-1}G_n(-\overline{z^{2n}})\nonumber \\
 &=e^{i(\pi/4 \pm \pi/(2n))}
 \left( zH_n(-z^{2n}) \mp \frac{\overline{z^{n-1}}}{n-1}G_n(-\overline{z^{2n}}) \right).
 \label{wow}
\end{align}
We obtain
$ f_{\pi/2}(e^{i\pi/(2n)}r)
=  e^{i(\pi/4+\pi/(2n))} (rH_n(-r^{2n})-\frac{r^{n-1}}{n-1} G_n(-r^{2n}))$ by letting $z$ be real and using the positive sign choice. We have obtained a real quantity multiplied by $e^{i(\pi/4+\pi/(2n))}$. Thus the image of $re^{i\pi/(2n)}$ is a segment with argument $\pi/4+\pi/(2n)$.  
Denote by $Z=Z(z)$ the expression in parentheses on the right of (\ref{wow}) for a given $z$ and for the positive choice of sign, so $Z=zH_n(-z_0^{2n}) - \frac{\overline{z^{n-1}}}{n-1}G_n(-\overline{z_0^{2n}})$. Because $H_n$ and $G_n$ have reflectional symmetry in the real axis (see Proposition 2.2 (ii) of \cite{RosetteMappings}), $Z(\overline{z})=\overline{Z(z)}$. 
From (\ref{reflectsymm}) this symmetry can be expressed by 
\[
f_{\pi/2}(e^{ i\pi/(2n)}z_0) = e^{i(\pi/4 +\pi/(2n))}Z \text{ and }
f_{\pi/2}(e^{ i\pi/(2n)}\overline{z_0}) = e^{ i(\pi/4 +\pi/(2n))}\overline{Z},
\]
which shows reflectional symmetry of $f_{\pi/2}$ in the line for which $\arg w =\pi/4 +\pi/(2n)$, with respect to the line through $0$ with $\arg z = \pi/(2n)$. 
Since $e^{-i\pi/(2n)}$ and $e^{i3\pi/(2n)}$ are reflections of one another in the line formed by the ray from $0$ to $e^{i\pi/(2n)}$, the nodes $f_{\pi/2}(e^{-i\pi/(2n)})$ and 
$f_{\pi/2}(e^{i3\pi/(2n)})$ are reflections in the line formed by the ray from $0$ to $f_{\pi/2}(e^{i\pi/(2n)})$. The curves $f_{\beta}(e^{it})$ as images of $[0,\pi/(2n)]$ and of $[\pi/(2n),\pi/n]$ are also reflections in the same line, so by Definition \ref{mid-nodal}, $f_{\pi/2}(e^{i\pi/(2n)})$ is a mid-nodal point, and the line including $0$ and the mid-nodal point $f_{\pi/2}(e^{i\pi/(2n)})$ is an axis of reflectional symmetry for $f_{\pi/2}(\overline{\mathbb{D}})$.

\noindent In Proposition \ref{mnp} we state the properties of cusps, removable nodes, and nodes defined in Subsection \ref{cnrS} and in \cite{RosetteMappings}, and of the mid-nodal points of Definition \ref{mid-nodal}. The proposition also shows that 
$f_0(\overline{\mathbb{D}})$ has an axis of symmetry passing through $0$ and through each cusp, and an axis of symmetry passing through $0$ and each removable node, while $f_{\pi/2}(\overline{\mathbb{D}})$ has an axis of symmetry passing through $0$ and through each node, and an axis of symmetry passing through $0$ and each mid-nodal point. 
\begin{proposition}
\label{mnp}
    Let $n$ be an integer, $n\ge3$, and let $\beta \in[0,\pi/2]$.
    \begin{enumerate}[(i)]
        \item Suppose that $\beta\in[0,\pi/2)$. The planar curve $f_\beta(e^{it})$ is regular with $n$ cusps and $n$ removable nodes. Moreover, 
        \begin{enumerate}[a)]
            \item $f_\beta$ has $n$ cusps $f_\beta(e^{ik\pi/n})$ which are distinct for $k=0,2,\cdots 2n-2$. If $\beta=0$ then $f_{0}$ has reflectional symmetry in the line including $0$ and the cusp $f_\beta(e^{ik\pi/n})$, with respect to the ray from the origin with argument $k\pi/n$. The axis of symmetry through $0$ and the cusp includes the image of the segment $re^{ik\pi/n}$ under $f_{0}$, where $r\in[-1,1]$.
            \item $f_\beta$ has $n$ removable nodes 
            $f_\beta(e^{ik\pi/n})$ which are distinct for $k=1,3,\cdots 2n-1$.  If $\beta=0$ then $f_{0}$ has reflectional symmetry in the line including $0$ and the removable node $f_0(e^{ik\pi/n})$, with respect to the ray from $0$ with argument $k\pi/n$. The axis of symmetry through $0$ and the removable node $f_0(e^{ik\pi/n})$ includes the image of the segment $re^{ik\pi/n}$ under $f_{0}$, where $r\in[-1,1]$.
        \end{enumerate}
        \item The curve $f_{\pi/2}(e^{it})$ is regular on intervals $(2k \pi/n,(2k+1) \pi/n)$, and constant on intervals $[(2k-1) \pi/n,2k \pi/n]$ for $k\in\mathbb{Z}$, and this constant value is a node. Moreover, 
        \begin{enumerate}[a)]
            \item $f_{\pi/2}$ has $n$ nodes $f_{\pi/2}(e^{i(2k-1/2)\pi/n})$, which are distinct for $k=0,1,\cdots,n-1$. Also, $f_{\pi/2}$ has reflectional symmetry in the line including $0$ and the node $f_{\pi/2}(e^{i(2k-1/2)\pi/n})$, with respect to the ray from $0$ with argument $(2k-1/2)\pi/n$. The axis of symmetry through $0$ and the node includes the image of the segment $re^{i(2k-1/2)\pi/n}$ under $f_{\pi/2}$, where $r\in[-1,1]$.
            \item $f_{\pi/2}$ has $n$ mid-nodal points $f_{\pi/2}(e^{i(2k+1/2)\pi/n})$ which are distinct for $k=0,1,\cdots,n-1$. Also, $f_{\pi/2}$ has reflectional symmetry in the line including $0$ and the mid-nodal point $f_{\pi/2}(e^{i(2k+1/2)\pi/n})$, with respect to the ray through the origin with argument $(2k+1/2)\pi/n$. The axis of symmetry through $0$ and the mid-nodal point includes the image of the segment $re^{i(2k+1/2)\pi/n}$ under $f_{\pi/2}$, where $r\in[-1,1]$.
        \end{enumerate}
    \end{enumerate}
\end{proposition}

\begin{proof}
   For part (i), the regularity, and the expressions $f_\beta(e^{ik\pi/n})$ for the cusps and nodes was proved in Corollary 4.10 of \cite{RosetteMappings}. 
   For the symmetry when $\beta=0$ note that 
$h_n(\overline{z})=\overline{h_n(z)}$ and $g_n(\overline{z})=\overline{g_n(z)}$ from Proposition 3.3 (i) of \cite{RosetteMappings}. Applying this and (\ref{spokeshg}) we obtain
\begin{align*}
f_0(e^{ik\pi/n}z)&=h_n(e^{ik\pi/n}z) +\overline{g_n(e^{ik\pi/n}z)}\\
&=e^{ik\pi/n}h_n(z) +(-1)^k  e^{ik\pi/n}g_n(\overline{z})\\
&=e^{ik\pi/n}\left(h_n(z) +(-1)^k  g_n(\overline{z})\right).
\end{align*}
By letting $z$ be real, we see that $f_0(re^{ik\pi/n})$ has argument $k\pi/n$ and so the image of $re^{ik\pi/n}$ for $r\in[-1,1]$ under $f_0$ is a segment passing through $0$ and $f_0(e^{ik\pi/n})$. To see the reflectional symmetry $f_0$ in the line containing this segment, apply the calculation above for any $z_0\in\mathbb{D}$ to obtain 
$f_0(e^{ik\pi/n}z_0) = e^{ik\pi/n}\left(h_n(z_0)+(-1)^kg_n(\overline{z_0})\right)
$
and
$
f_0(e^{ik\pi/n}\overline{z_0}) = e^{ik\pi/n}\left(h_n(\overline{z_0})+(-1)^kg_n(z_0)\right).
$
The two quantities multiplying $e^{ik\pi/n}$ are conjugates, so by (\ref{reflectsymm}) $f_0$ has reflectional symmetry stated in (i). This applies equally to the cusps in (i) a) when $k$ is even, and the removable nodes in (i) b) when $k$ is odd. 

   The statements in (ii) about regularity and arcs of constancy of $f_{\pi/2}$ were proved in Corollary 4.11 of \cite{RosetteMappings}. The nodes of $f_{\pi/2}$ can be expressed by $f_{\pi/2}(e^{i(2k-1/2)\pi/n})$, since for each $k\in\mathbb{Z}$, $(2k-1/2)\pi/n$ is the midpoint on the interval $[(2k-1) \pi/n,2k \pi/n]$ on which $f_{\pi/2}(e^{it})$ is constant and these nodes are distinct for $n$ successive integers, by univalence.
 In the discussion before the proposition statement, we showed $f_{\pi/2}$ has reflectional symmetry in the line including $0$ and the mid-nodal point $f_{\pi/2}(e^{i\pi/(2n)})$ and that this line of symmetry includes the segment $f_{\pi/2}(re^{i\pi/(2n)})$. By applying (\ref{wow}) with the negative sign choice and letting $z$ be real we obtain 
 $ f_{\pi/2}(e^{-i\pi/(2n)}r)
=  e^{i(\pi/4-\pi/(2n))} (rH_n(-r^{2n})+\frac{r^{n-1}}{n-1} G_n(-r^{2n}))$.
Thus $f_{\pi/2}(re^{-i\pi/(2n))}$ is a segment including $0$ and the node $f_{\pi/2}(e^{-i\pi/(2n)})$. To see that $f_{\pi/2}$ has reflectional symmetry in this line, we consider $z=z_0$ and $z=\overline{z_0}$ in (\ref{wow}). We obtain 
$f_{\pi/2}(e^{ -i\pi/(2n)}z_0)$ and $f_{\pi/2}(e^{ -i\pi/(2n)}\overline{z_0})$ as being equal to conjugate quantities multiplied by $e^{i(\pi/4 -\pi/(2n))}$. Thus we have proved (ii) for the special case $k=0$. 
To complete our proof of (ii) we use rotational 
symmetry $f_{\pi/2}(e^{i2k\pi/n} z)=e^{i2k\pi/n}f_{\pi/2}(z)$ which holds for all $z\in\overline{\mathbb{D}}$ and $k\in\mathbb{Z}$ from Theorem 3.10 (ii) of \cite{RosetteMappings}.
In proving that $f_{\pi/2}(e^{i\pi/(2n)})$ is a mid-nodal point we showed that $f_{\pi/2}(e^{i\pi/(2n)})$ is equidistant from $f_{\pi/2}(e^{i3\pi/(2n)})$ and $f_{\pi/2}(e^{-i\pi/(2n)})$ on the arc $f_{\pi/2}(e^{it})$ for $t\in[0,\pi/n]$. We now let $k\in\{0,1,\cdots,n-1\}.$ By rotational symmetry, 
$f_{\pi/2}(e^{i(2k+1/2)\pi/n})$ is equidistant from the nodes $f_{\pi/2}(e^{i(2k+3/2)\pi/n})$ and $f_{\pi/2}(e^{i(2k-1/2)\pi/n})$ on the arc $f_{\pi/2}(e^{it})$ for $t\in[2k\pi/n,(2k+1)\pi/n]$. Thus $f_{\pi/2}(e^{i(2k+1/2)\pi/n})$ is also a mid-nodal point. 
We can rewrite $f_{\pi/2}(re^{i(2k\pm 1/2)\pi/n})=e^{i(2k\pi/n)}f_{\pi/2}(re^{\pm i\pi/(2n)})$ and so $f_{\pi/2}(re^{i(2k\pm 1/2)\pi/n})$ has argument $2k\pi/n+\pi/4\pm\pi/(2n)$, and must therefore be a segment, which passes through both $0$ and the mid-nodal point or node $f_{\pi/2}(e^{i(2k\pm 1/2)\pi/n})$ (depending on the choice of sign). 
To see $f_{\pi/2}$ has reflectional symmetry in the line containing the image of $f_{\pi/2}(re^{i(2k\pm 1/2)\pi/n})$ for $r\in[-1,1]$, we recall that for a given $z_0\in\overline{\mathbb{D}}$ that there exists $Z$ for which 
$ f_{\pi/2}(e^{\pm i\pi/(2n)}z_0)=  e^{i(\pi/4\pm \pi/(2n))} Z$ and 
$ f_{\pi/2}(e^{\pm i\pi/(2n)}\overline{z_0})=  e^{i(\pi/4\pm \pi/(2n))} \overline{Z}$. By rotational symmetry we then have 
\[
f_{\pi/2}(e^{i(2k \pm 1/2)\pi/n}z_0) = e^{i((2k \pm 1/2)\pi/n \pm\pi/4)}Z
\] and
\[
f_{\pi/2}(e^{i(2k \pm  1/2)\pi/n}\overline{z_0}) = e^{i((2k  \pm 1/2)\pi/n \pm\pi/4)}\overline{Z}.
\]
Once again (\ref{reflectsymm}) shows that $f_{\pi/2}$ has reflective symmetry in the line through $0$ the mid-nodal point or node $f_{\pi/2}(e^{i(2k\pm 1/2)\pi/n})$, with respect to the ray from $0$ with argument $\pi/4\pm(2k\pm 1/2)\pi/n$. We have proved the symmetries in (ii). 

\end{proof}

\noindent In Proposition \ref{mnp} we found an axis of symmetry for each node and each mid-nodal point of $f_{\pi/2}(\overline{\mathbb{D}})$, and so described $2n$ axes of symmetry, but only $n$ distinct reflection axes are present in $D_n$. A double counting occurs due to the relationship between the nodes and mid-nodal points of $f_{\pi/2}$, where inversion of a node or mid-nodal point in the origin is always another node or mid-nodal point. 
There is a similar relationship for $f_0$ , in which the $n$ cusps and removable nodes of $f_0$ occur in pairs that are inversions of one another through $0$. In Proposition \ref{midnodalsize} we consider only the case when $n$ is even, in which case the $n$ lines of reflectional symmetry for $f_0(\overline{\mathbb{D}})$ pass through the $n/2$ pairs of cusps and $n/2$ pairs of removable nodes of $f_0$, while the $n$ axes of reflectional symmetry of $f_{\pi/2}(\overline{\mathbb{D}})$ pass through the $n/2$ pairs of nodes and $n/2$ pairs of mid-nodal points  of $f_{\pi/2}$.



\begin{proposition}
\label{midnodalsize}
Let $n$ be an even integer, $n\ge4$, and $k\in\mathbb{Z}$. The axes of symmetry for $f_0(\overline{\mathbb{D}})$ and $f_{\pi/2}(\overline{\mathbb{D}})$ are as follows:
\begin{enumerate}[(i)]
    \item 
     The lines of reflectional symmetry of $f_0$ pass through either two cusps, or two removable nodes of $f_0$. The two cusps are inversions of one another in $0$, and have the form 
     $\pm f_{0}(e^{ik\pi/n})$ for some even $k$. The two removable nodes are also inversions of one another in $0$, and have the same form but for some odd $k$. In each case, the line of symmetry contains the segment 
     $f_{0}(re^{ik\pi/n})$ where $r\in[-1,1]$. There are $n/2$ axes of each type, that can be obtained by choosing any sequence of $n/2$ successive even integers for $k$ to obtain axes that pass through cusps, or any sequence of $n/2$ successive odd integers for $k$ to obtain axes that pass through removable nodes. Moreover, $\arg(f_{0}(e^{ik\pi/n}))=k\pi/n$ for $k\in\mathbb{Z}$ where $k\equiv k'\, \bmod \, 2n$, for $k'\in\{0,1,\cdots,2n-1\}$.
    
    \item The lines of reflectional symmetry of $f_{\pi/2}$ pass through either two mid-nodal points of $f_{\pi/2}$ or two nodes of $f_{\pi/2}$. The two mid-nodal points are inversions of one another through $0$, and have the form  $\pm f_{\pi/2}(re^{i(2k+ 1/2)\pi/n})$ for some integer $k$. The two nodes are also inversions of one another through $0$, and have the form  $\pm f_{\pi/2}(re^{i(2k- 1/2)\pi/n})$ for some integer $k$. The line of reflective symmetry contains the segment $f_{\pi/2}(re^{i(2k\pm 1/2)\pi/n})$ where $r\in[-1,1]$ respectively, depending on the choice of the sign. 
    There are $n/2$ reflection lines joining opposite nodes, that can be obtained by choosing any sequence of $n/2$ successive integers, using the negative choice of sign. There are $n/2$ reflection lines joining opposite mid-nodal points, also obtained by choosing any sequence of $n/2$ successive integers, using the positive choice of sign. Also $\arg(f_{\pi/2}(e^{i(2k\pm 1/2)\pi/n}))=\pi/4+(2k\pm 1/2)\pi/n$ holds for $k\in\mathbb{Z}$ where where $k\equiv k'\, \bmod \, n$, for $k'\in\{0,1,\cdots,n-1\}$.
    \end{enumerate}
\end{proposition}
\begin{proof} 
Suppose $k$ is even and write $k\equiv k'\, \bmod \, 2n$, for $k'\in\{0,2,\cdots,2n-2\}$. Here $k'$ is even because $n$ and $k$ are even, and 
$f_0(e^{ik\pi/n})=f_0(e^{ik'\pi/n})=e^{ik'\pi/n}f_0(1)$, by rotational symmetry of $f_0$ around the origin. 
Thus $f_0(e^{ik\pi/n})$ is the same cusp as $f_0(e^{ik'\pi/n})$ with argument $k'\pi/n$, and Proposition \ref{mnp} (i) a) applies to the cusp $f_0(e^{ik'\pi/n})=f_0(e^{ik\pi/n})$. We now show that
$-f_0(e^{ik\pi/n})$ is a cusp on the graph $f_{\pi/2}(\overline{\mathbb{D}})$. Noting that $k+n$ is even, we can write 
$-f_0(e^{ik\pi/n})=-e^{ik\pi/n}f_0(1)=e^{i(k+n)\pi/n}f_0(1)=f_0(e^{i(k+n)\pi/n})$, which is on the graph, and a cusp by rotational symmetry since $f_0(1)$ is a cusp.  Moreover the last expression is $f_0(-e^{ik\pi/n})$ so the cusp is also on the segment $f_{0}(re^{ik\pi/n})$ where $r\in[-1,1]$, and by  Proposition \ref{mnp} (i) a) this segment lies in the line of reflective symmetry through the cusp $f_0(e^{ik\pi/n})$. We must still show that we obtain $n/2$ distinct axes by choosing $k$ to be any $n/2$ consecutive even integers. For successive even integers, the arguments of the corresponding cusps differ by $2\pi/n$. Therefore for $n/2$ successive even integers, the arguments of these cusps has a range of $\pi$. These $n/2$ lie in a half-plane with boundary passing through $0$ so the cusps cannot be inversions of one another through $0$. The reflection lines through these $n/2$ cusps include the additional $n/2$ cusps of $f_0$, and so these $n/2$ axes lie in $n/2$ distinct lines of reflectional symmetry for $f_0$, and include all $n$ cusps of $f_0$. 
Similarly, if $k$ is odd, then $k\equiv k'\, \bmod \, 2n$, for some $k'\in\{1,3,\cdots,2n-1\}$. By rotational symmetry we can show that $f_0(e^{ik\pi/n})=f_0(e^{ik'\pi/n})$ is a removable node, to which Proposition \ref{mnp} (i) b) applies. It is easily shown that 
$-f_0(e^{ik\pi/n})$ is also a removable node equal to 
$f_0(-e^{ik\pi/n})$, and so it lies on the segment $f_{0}(re^{ik\pi/n})$ where $r\in[-1,1]$, which by Proposition \ref{mnp} (i) b) is also on the line of reflectional symmetry. The same argument used for the cusps shows that we obtain $n/2$ distinct axes by considering $n/2$ successive odd integers in place of even ones, and by using removable nodes in place of cusps. 
We now prove (ii).
Let $k\in\mathbb{Z}$ and write $k\equiv k'\, \bmod \, n$, for $k'\in\{0,1,\cdots,n-1\}$. Then 
$f_{\pi/2}(e^{i(2k\pm1/2)\pi/n})=f_{\pi/2}(e^{i(2k'\pm1/2)\pi/n})=e^{i2k'\pi/n}f_{\pi/2}(e^{\pm i\pi/(2n)})$. Thus $f_{\pi/2}(e^{i(2k\pm1/2)\pi/n})$ is a node or mid-nodal point respectively, depending on the choice of sign, and its argument is 
$2k'\pi/n+\pi/4\pm\pi/(2n)$ by Proposition \ref{mnp} (ii), which also shows that the line of reflectional symmetry contains the segment $f_{\pi/2}(re^{i(2k\pm1/2)\pi/n})$ for $-1\le r\le 1$. We can rewrite $-f_{\pi/2}(e^{i(2k\pm 1/2)\pi/n})$ to show it is on this segment:
 $-f_{\pi/2}(e^{i(2k\pm 1/2)\pi/n})=-e^{i2k\pi/n}f_{\pi/2}(e^{\pm i\pi/(2n)})=e^{i2(k+n/2)\pi/n}f_{\pi/2}(e^{\pm i\pi/(2n)})$. This is the rotation about $0$ of $f_{\pi/2}(e^{\pm i\pi/(2n)})$ by an even multiple of $\pi/n$, so is also a node or mid-nodal point of $f_{\pi/2}$ depending on the choice of sign. Moreover the last expression is also $f_{\pi/2}(-e^{i(2k\pm 1/2)\pi/n})$, so lies on the segment. Thus the axis of reflectional symmetry contains the segment that has endpoints that are either a pair of inverse nodes or a pair of inverse mid-nodal points. 
We take $k$ to be $n/2$ successive integers to get $n/2$ nodes or mid-nodal points $f_{\pi/2}(re^{i(2k\pm1/2)\pi/n})$ in the same half-plane, and by the same reasoning used in part (i), the corresponding $n/2$ axes $f_{\pi/2}(re^{i(2k\pm 1/2)\pi/n})$ through $0$ and these $n/2$ nodes or $n/2$ mid-nodal points are distinct, and also include the remaining $n/2$ nodes or mid-nodal points.
\end{proof}

\noindent The nodes are located symmetrically around $0$, with one separated from the next by an angle of $2\pi/n$, and similarly for the mid-nodal points. When the nodes and mid-nodal points are ordered by increasing argument, the nodes and mid-nodal points alternate with one another, and are separated from one point to the next by an angle of $\pi/n$ radians.
In Proposition \ref{symm0} and its corollary we described rotational symmetry of $X_{\pi/2}(\overline{\mathbb{D}})$ about an axis orthogonal to $\mathbb{C}$. We now describe further symmetries, namely rotational symmetry about axes lying in $\mathbb{C}$, and reflectional symmetry in planes orthogonal to $\mathbb{C}$, both of which occur when $\beta$ is a multiple of $\pi/2$. The planes and axes of symmetry are determined by the lines of reflectional symmetry of $f_{\pi/2}$ in Proposition \ref{midnodalsize}. Because these symmetries involve lines that contain rays emanating from $0$ where these rays map to a segment under $f_\beta$, it is convenient to specialize our description of symmetry in the following definition. 
\begin{definition}
    \label{appSym}
    Suppose that a complex function $f$ satisfies $f(0)=0$, that $\eta$ and $\gamma$ are real angles, and that the image of 
    $f(re^{i\gamma t})$ for $0\le r\le 1$ is a ray emanating from $0$ with argument $\eta$. Suppose also that $f$ has reflectional symmetry in the line $L_2$ with respect to the line $L_1$, where $L_2$ is the line containing the ray emanating from $0$ with argument $\eta$, and $L_1$ is the line containing the ray emanating from $0$ with argument $k\pi/n$ and for which (\ref{reflectsymm}) holds. Then we say that \emph{$f$ has reflectional symmetry with argument $\eta$, with respect to $\gamma$}.
\end{definition}

\begin{lemma}
\label{h2Symm}
Let $n \in \mathbb{N}$ be even with $n \ge 4$. For each integer $j$, $h_2(z^{n/2})$ has reflectional symmetry with argument $j\pi/4$, with respect to $j\pi/(2n)$, and $e^{i\pi/4}h_2(z^{n/2})$ has reflectional symmetry with argument $(j+1)\pi/4$, with respect to $j\pi/(2n)$. Moreover for integers $k$, 
\begin{enumerate}[(i)]
    \item the height function $\operatorname{Im}(h_2(z^{n/2}))$ for $X_0$ has opposite values at $z_1$ and $z_2$ that are reflections in the line passing through $0$ and $e^{i2k\pi/n}$, and the height function has the same values at $z_1$ and $z_2$ that are reflections in the line passing through $0$ and $e^{i(2k+1)\pi/n}$
    
    \item the height function 
    $\operatorname{Im}(e^{i\pi/4}h_2(z^{n/2}))$ for $X_{\pi/2}$ has opposite values for points $z_1$ and $z_2$ that are reflections in the line passing through $0$ and $e^{i(2k-1/2)\pi/n}$, and the height function has the same values for points $z_1$ and $z_2$ that are reflections in the line passing through $0$ and $e^{i(2k+1/2)\pi/n}$.
    
    \item Consider a fixed $r_0\in(0,1)$. For each integer $k$, the image of 
    $r_0e^{it}$ under $\operatorname{Im}(e^{i\pi/4}h_2(^{n/2}))$ has reflectional symmetry in $r_0e^{i(2k+1/2)\pi/n}$ in that for all real $t$, height function for $X_{\pi/2}$ has the same value when evaluated at 
    $r_0e^{i((2k+1/2)\pi/n\pm t)}$. 
\end{enumerate}

\end{lemma}

\begin{proof}
Recall that $h_2$ is the standard Schwarz-Christoffel map onto a square with vertices on the coordinate axes. For integers $j$ it maps segments $re^{ij\pi/4}$ for $r\in[0,1]$ to segments with the same argument. This is immediate for even values of $j$ from (\ref{spokeshg}), but holds for all integers by (\ref{spokesh2}) since when $z$ is real, 
$zH_2(-z^4)$ is positive.  Moreover for each integer $j$, $h_2$ has reflectional symmetry with argument $j\pi/4$, with respect to $j\pi/4$.  This is obvious from the symmetries of the square to which $h_2$ maps $\overline{\mathbb{D}}$, but we can also see this from (\ref{spokesh2}) since if $z_0\in \overline{\mathbb{D}}$ then $h_2(e^{ ij\pi/4}z_0)=   e^{ij\pi/4} z_0H_2((-1)^jz_0^{4})$. Since $H_2(\overline{z_0})=\overline{H_2(z_0)}$ we see $h_2(e^{ ij\pi/4}z_0)$ and $h_2(e^{ ij\pi/4}\overline{z_0})$ are conjugate quantities multiplied by $e^{ij\pi/4}$ so by (\ref{reflectsymm}) we have the stated reflectional symmetry. Multiplying $h_2$ by $e^{ i\pi/4}$ rotates the image of $h_2$ without affecting the domain. Thus $e^{ i\pi/4}h_2$ has reflection with angles that are increased by $\pi/4$, and with respect to the same angles for $h_2$, and the stated reflectional symmetries for $e^{ i\pi/4}h_2$ follow. In view of Definition \ref{appSym}, reflectional symmetry of the function $h_2(z^{n/2})$ follows from reflectional symmetry of $h_2(z)$ just described. If $\arg(z)=j\pi/4$, then $\arg(z^{n/2})=j\pi/(2n)$, so $h_2(z^{n/2})$ has reflectional reflectional symmetry with argument $j\pi/4$, with respect to $j\pi/(2n)$. The stated reflectional symmetry of $e^{i\pi/4}h_2(z^{n/2})$ clearly follows. 
We now turn to the properties of the height functions in (i) and (ii). By Proposition \ref{height}, the height functions of $X_0$ and $X_{\pi/2}$ are the imaginary parts of $h_2(z^{n/2})$ and  $e^{i\pi/4}h_2(z^{n/2})$ respectively. 
When $e^{ij\pi/4}$ is real, the symmetry of $h_2(z^{n/2})$ is in the real axis, and so $\operatorname{Im}(h_2(^{n/2}))$ has opposite values at points reflected in the ray emanating from $0$ with argument $j\pi/(2n)$. We have $e^{ij\pi/4}$ real when $j$ is divisible by $4$, so $j\pi/(2n)=2k\pi/n$ for some integer $k$. If $j$ is even but not divisible by $4$ then $j\pi/4$ is the argument of the imaginary axis, and $\operatorname{Im}(h_2(^{n/2}))$ has the same values at points reflected in $j\pi/(2n)=(2k+1)\pi/n$ for some integer $k$. 
For (ii), the rotated function $e^{i\pi/4}h_2(z^{n/2})$ has reflectional symmetry with argument $(j+1)\pi/4$, with respect to $j\pi/(2n)$. When $j\equiv 3\, \bmod\,4$ points for which the argument is $(j+1)\pi/4$ are on the real axis, and 
$\operatorname{Im}(e^{i\pi/4}h_2(z^{n/2}))$ has opposite values at points reflected in the ray emanating from $0$ with argument $j\pi/(2n)$. Then $j\pi/(2n)=(2k-1/2)\pi/n$ for some integer $k$. If $j$ is odd but $j\equiv 1\, \bmod\,4$, then $(j+1)\pi/4$ is the argument of the imaginary axis, and 
$\operatorname{Im}(e^{i\pi/4}h_2(z^{n/2}))$ has the same values at points reflected in $j\pi/(2n)=(2k-1/2)\pi/n$ for some integer $k$. 
For (iii), note that 
$r_0e^{i((2k+1/2)\pi/n\pm t)}$ are reflections in the ray emanating from $0$ with argument $(2k+1/2)\pi/n$. Therefore their images under 
$\operatorname{Im}(e^{i\pi/4}h_2(z^{n/2}))$ are equal. 
\end{proof}

\noindent We now describe two-fold symmetry axes and planes of reflection orthogonal to $\mathbb{C}$ for $X_0$ or $X_{\pi/2}$.

\begin{theorem}
\label{symmIn} Let $n\in
\mathbb{N},$ where $n$ is even and $n\geq4$. Let $X_\beta$ be defined as in Definition \ref{MSparam}.
\begin{enumerate}[(i)]
    \item The surface $X_{0}(\overline{\mathbb{D}})$ has the following symmetries.  
        \begin{enumerate}[a)]
            \item  Rotational symmetry through $\pi$ radians about the axis that passes through two cusps of $f_{0}$ which are collinear with and on opposite sides of $0$. This segment in the surface is an asymptotic curve lying in 
            $\mathbb{C}$, parametrized by $X_{0}(re^{i2k\pi/n})$ for $r\in[-1,1]$. There are $n/2$ such asymptotic segments that can be obtained using $n/2$ consecutive integers for $k$, and the line has argument $2k\pi/n$.
            
            \item Reflectional symmetry in a plane orthogonal to the complex plane and passing through two removable nodes of $f_{0}$ which are collinear with and on opposite sides of $0$. This segment is parametrized by $X_{0}(re^{i(2k+1)\pi/n})$ for $r\in[-1,1]$. There are $n/2$ such segments, obtained using $n/2$ consecutive integers for $k$, and the plane projected to $\mathbb{C}$ is a line with argument $(2k+1)\pi/n$.
        \end{enumerate}
    \item The surface $X_{\pi/2}(\overline{\mathbb{D}})$ has the following symmetries. 
    \begin{enumerate}[a)]
            \item Rotational symmetry through $\pi$ radians about the axis that passes through two nodes of $f_{\pi/2}$ which are collinear with and on opposite sides of $0$. This segment in the surface is an asymptotic curve lying in 
            $\mathbb{C}$, parametrized by $X_{\pi/2}(re^{i(2k-1/2)\pi/n})$ for $r\in[-1,1]$. There are $n/2$ such segments, obtained using $n/2$ consecutive integers for $k$, and the lines have argument $\pi/4+(2k-1/2)\pi/n$. 
            \item Reflectional symmetry in a plane orthogonal to the complex plane and passing through two mid-nodal points of $f_{\pi/2}$ which are collinear with and on opposite sides of $0$. The curve of intersection of the surface with this plane is parametrized by $X_{\pi/2}(re^{i(2k+1/2)\pi/n})$ for $r\in[-1,1]$. There are $n/2$ such curves exist that can be obtained with $n/2$ consecutive integers for $k$. The plane of reflection when projected to a line in $\mathbb{C}$ has argument $\pi/4+(2k+1/2)\pi/n$.  
        \end{enumerate}
    \item Suppose $\beta$ is not an integer multiple of $\pi/2$. Then the surface $X_{\beta}$ does not have reflectional symmetry in any plane orthogonal to the complex plane, and nor does it have rotational symmetry in any axis lying in the plane. 
   
    \end{enumerate}
\end{theorem}

\begin{proof}
 We use the symmetries in Lemma \ref{h2Symm} for even values of $j$ to prove (i) and odd values of $j$ to prove (ii). Let $k\in\mathbb{Z}$.
By Proposition \ref{midnodalsize} (i) and using Definition \ref{appSym},
$f_0$ has reflectional symmetry with argument $k\pi/n$, with respect to $k\pi/n$. Thus if $z_1$ and $z_2$ are reflections in the line passing through the points $\pm e^{ik\pi/n}$, then  $f_0(z_1)$ and $f_0(z_2)$ are reflections in the line containing $\pm f_0(e^{ik\pi/n})$ by Proposition \ref{midnodalsize} (i). 
By Lemma \ref{h2Symm}, when $k$ is even the height function $\operatorname{Im}(h_2(z^{n/2}))$ of $X_0$ evaluated at $z_1$ and $z_2$ are opposites, and by Proposition \ref{midnodalsize} (i) the points  $\pm f_0(e^{ik\pi/n})$ are cusps. Thus the points $X_0(z_1)$ and $X_0(z_2)$ are images of one another under rotation by $\pi$ about the axis joining the cusps $\pm f_0(e^{ik\pi/n})$ as stated in (i) a).
If $k$ is odd the height function 
$\operatorname{Im}(h_2(z^{n/2}))$ of $X_0$ evaluated at $z_1$ and $z_2$ are the same by Lemma \ref{appSym} (i), and by Proposition \ref{midnodalsize} (i) the points  $\pm f_0(e^{ik\pi/n})$ are removable nodes. Thus the points $X_0(z_1)$ and $X_0(z_2)$ are images of one another under reflection in the plane described in (i) b) as stated. 
To prove (ii), note that if $k\in\mathbb{Z}$ then by Proposition \ref{midnodalsize} (ii) 
$f_{\pi/2}$ has reflectional symmetry with respect to $(2k\pm 1/2)\pi/n$ with respect to $(2k\pm 1/2)\pi/n$. Suppose that $z_1$ and $z_2$ are reflections in the line containing the ray emanating from $0$ of argument $(2k\pm 1/2)\pi/n$. 
For the negative choice of sign, Lemma \ref{h2Symm} (ii) shows that the height function of $X_{\pi/2}$ has opposite values at $z_1$ and $z_2$, while by Proposition \ref{midnodalsize} (ii) the points  $\pm f_{\pi/2}(e^{i(2k- 1/2)\pi/n})$  are nodes. Thus the points $X_{\pi/2}(z_1)$ and $X_{\pi/2}(z_2)$ are images of one another under rotation by $\pi$ about the axis joining the nodes 
$\pm f_{\pi/2}(e^{i(2k- 1/2)\pi/n})$ as stated in (ii) a). 
For the positive choice of sign, 
 Lemma \ref{h2Symm} (ii) shows that the height function of $X_{\pi/2}$ has the same values at $z_1$ and $z_2$, while by Proposition \ref{midnodalsize} (ii) the points  $\pm f_{\pi/2}(e^{i(2k+1/2)\pi/n})$ are mid-nodal points. Thus the points $X_{\pi/2}(z_1)$ and $X_{\pi/2}(z_2)$ are images of one another under reflection in the plane orthogonal to $\mathbb{C}$ that passes through the mid-nodal points 
$\pm f_{\pi/2}(e^{i(2k+1/2)\pi/n})$ as stated in (ii) b).
Proposition \ref{midnodalsize} also shows that there are $n/2$ axes of each type in parts (i) and (ii), with the stated directions. In both (i) a) and (ii) a), the lines of rotational symmetry in the surface necessarily lie in the complex plane with height function $0$, and so the axes of rotational symmetry lie in the surface and are asymptotic curves. 
For part (iii), suppose now that $\beta$ is not a multiple of $\pi/2$. Then $f_{\pi/2}(\overline{\mathbb{D}})$ does not have reflectional symmetry, so $X_{\pi/2}(\overline{\mathbb{D}})$ cannot have reflectional symmetry through any plane orthogonal to $\mathbb{C}$. Moreover, $X_{\pi/2}(\overline{\mathbb{D}})$ cannot have rotational symmetry about any axis in the plane. 
\end{proof}

\noindent The proof of Theorem \ref{symmIn} shows that for $X_0$ and $X_{\pi/2}$, if we reflect the surface in a plane orthogonal to $\mathbb{C}$ that passes through an axis of rotational symmetry in $\mathbb{C}$ for the surface then we obtain the reflection of the surface in $\mathbb{C}$. Reflecting the surface in $\mathbb{C}$ also results from rotating about the axis where a plane of reflection described in Theorem \ref{symmIn} meets $\mathbb{C}$. Thus we have proved the following:

\begin{corollary}
\label{symmInC} Let $n$ be even and $n\ge 4$.
\begin{enumerate}[(i)]
    \item Reflection of $X_{0}(\overline{\mathbb{D}})$ in a plane orthogonal to $\mathbb{C}$ that passes through a pair of cusps of $f_{0}$ which are opposites is the reflected surface
    $R_\mathbb{C}(X_{0}(\overline{\mathbb{D}}))$. Rotation of $X_{0}(\overline{\mathbb{D}})$ by $\pi$ radians about a line passing through two removable nodes of $f_{0}$ which are opposites is the reflected surface
    $R_\mathbb{C}(X_{0}(\overline{\mathbb{D}}))$.
      
    \item Reflection of $X_{\pi/2}(\overline{\mathbb{D}})$ in a plane orthogonal to $\mathbb{C}$ and passing through two nodes of $f_{\pi/2}$ which are opposites sides of $0$ is the surface is the reflected surface 
    $R_\mathbb{C}(X_{0}(\overline{\mathbb{D}}))$. Rotation of $X_{\pi/2}(\overline{\mathbb{D}})$ by $\pi$ radians about a line passing through two mid-nodal points of $f_{\pi/2}$ which are opposites is the reflected surface 
    $R_\mathbb{C}(X_{0}(\overline{\mathbb{D}}))$.
    \end{enumerate}
\end{corollary}

\begin{remark}
    In the proof of Theorem \ref{symmIn}, the planes in (i) b) and (ii) b) trace out curves with tangential curvature zero, so these curves where the symmetry planes intersect the surface are {\bf lines of curvature}.
\end{remark}

\subsection{Minimal Curves and the Associate Family}
\label{ass}

We now consider the associate surfaces for a minimal surface - a family of minimal surfaces isometric to one another, and with the same Gauss map. We consider a range of the parameter $\beta$ larger than $[0,\pi/2]$, since the way the surface is embedded in Euclidean space becomes relevant. We consider the minimal curves, through which associate surfaces are easily described. 
\begin{definition}
\label{MinimalCurveDefn}{A} {\textbf{minimal curve} } $\mathbf{\Phi}$ is a triple of
analytic functions $\Phi_{1}$, $\Phi_{2}$ and $\Phi_{3}$ defined on a region
$\Omega$ in $\mathbb{C}$ for which
\[
\Phi_{1}^{2}+\Phi_{2}^{2}+\Phi_{3}^{2}=0\text{ }\emph{and}\text{ }\left\vert
\Phi_{1}^{2}\right\vert +\left\vert \Phi_{2}^{2}\right\vert +\left\vert
\Phi_{3}^{2}\right\vert >0.
\]
\end{definition}

\noindent From a minimal curve we obtain a minimal surface parametrized using components $\operatorname{Re}\int\Phi_j$ for $j = 1, 2, 3$, as described in Theorem C. 
\medskip

\noindent\textbf{Theorem C Minimal Curves} \emph{Let }$\mathbf{\Phi}$ \emph{be a minimal curve on a domain }$\Omega$ \emph{ in } $\mathbb{C}$\emph{, and let }$z_{0}\in\Omega.$ \emph{Then
we parametrize a minimal surface isothermally by}
\begin{equation}
\left(  \operatorname{Re}\int_{z_{0}}^{z}\Phi_{1}\left(
w\right)  dw,\text{ }\operatorname{Re}\int_{z_{0}}^{z}\Phi_{2}\left(
w\right)  dw,\text{ }\operatorname{Re}\int_{z_{0}}^{z}\Phi_{3}\left(
w\right)  dw\right)  ,\text{ }z\in\Omega.
\label{MS}%
\end{equation}
\emph{Moreover, up to an additive constant, any minimal surface defined on }$\Omega$
\emph{can be represented isothermally by (\emph{\ref{MS}}) for some minimal
curve }$\Phi$. \medskip

\noindent A proof of Theorem C can be found in the proof of Theorem 1 in Section 9.1 of \cite{PeterHMBook}. Theorem C gibes the same parametrization as Theorem B for harmonic mappings $f=h+\overline{g}$, when $h'$ and $g'$ have no common zeros and when $\omega_f = \frac{g'}{h'}$ has an analytic root. We then let $\Phi_1=h^\prime+g^\prime$, 
$\Phi_2= -i(h^\prime-g^\prime)$, and $\Phi_3=-2i\sqrt{g^{\prime}h^{\prime}}$.This forms a minimal curve $\mathbf{\Phi}$, since the assumption about $\omega$ guarantees that each $\Phi_i$ is analytic on $\mathbb{D}$, and a short calculation shows that
$\Phi_{1}^{2} +\Phi_{2}^{2}+\Phi_{3}^{2} = 0$ and that 
$\left\vert
\Phi_{1}^{2}\right\vert +\left\vert \Phi_{2}^{2}\right\vert +\left\vert
\Phi_{3}^{2}\right\vert =2(|h'|^2+|g'|^2)$. The latter is clearly positive. Then (\ref{MS}) is the same as the parametrization in Theorem B, for such minimal curves and when $z_0=0$.

\begin{proposition}
\label{rosetteMC}
Let $n$ be even and $n\ge 4$. Then on $\mathbb{D}$,
\begin{equation}
\mathbf{\tilde{\Phi}}=\frac{1}
{\sqrt{1-z^{2n}}}\left(  1+z^{n-2},-i\left(  1-z^{n-2}\right)  ,-2iz^{n/2-1}%
\right)
\label{mincurve}%
\end{equation} 
is a minimal curve for which equation (\ref{MS}) is the minimal surface parametrized by $X_0$, and $e^{i\beta/2}\mathbf{\tilde{\Phi}}$ is a minimal curve for which equation (\ref{MS}) is the minimal surface parametrized by $X_\beta$. 
\end{proposition}

\begin{proof} First let $h=h_n$ and $g=g_n$ from Definition \ref{HM}, and define $\Phi_{i}$ for this choice as in the discussion preceding this proposition. We apply Theorem C and noting the height function derived in Proposition \ref{height} is exactly the height function for $X_0$, and so we obtain the minimal surface $X_{0}$ from Definition \ref{MSparam}.
    From the definition of rosette harmonic mappings $f_\beta$ in equation (\ref{rosetteDef}), we see the derivatives of the analytic and co-analytic parts of the rosette harmonic mapping $f_\beta$ are simply those of $f_0$ multiplied by $e^{i\beta/2}$. Moreover the proof of Proposition \ref{height} shows that a factor of $e^{i\beta/2}$ is also introduced into the integrand for the height function for $X_\beta$. 
\end{proof}



\begin{figure}[h]
\includegraphics[width=1.0\textwidth]{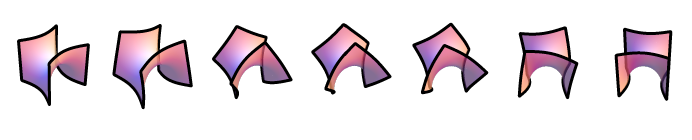}
\caption{Associate family of rosette minimal surfaces $X_\beta$ for $n=4$, with $\beta$ increasing from $-\pi/2$ (left) to $\pi/2$ (right). The surfaces $X_\beta$ are each self conjugate, in that $X_\beta$ and $X_{\beta+\pi}$ are proper rigid motions of one another. See for example $X_{-\pi/2}$ and $X_{\pi/2}$ on the extreme left and right.  }
\label{conjfig}
\end{figure}

\noindent The \textbf{associate family} for a minimal surface, and the related notion of \textbf{conjugate surface}, are described in many sources - see for instance Section 3.1 of \cite{DierkesI}.

\begin{definition}
\label{ConjugateDefn}
Given a minimal curve $\mathbf{\Phi}$ defined on the simply connected domain $\Omega$, we define the \textbf{associate family} for the minimal surface obtained by applying Theorem C to $\mathbf{\Phi}$ to be the set of minimal surfaces obtained by applying Theorem C the minimal curves 
$\{e^{i\theta}\mathbf{\Phi}:\theta\in[0,2\pi)\}$. The minimal surfaces obtained by applying Theorem C to $\mathbf{\Phi}$ and  $e^{-i\pi/2}\mathbf{\Phi}$ are \textbf{conjugate minimal surfaces}.
\end{definition}

\noindent Any two minimal surfaces in the associate family are isometries of one another, and the transformation from one surface in the family to another is smooth as a function of $\theta$. We obtain conjugate minimal surfaces $X\left(  u,v\right)  $ and $Y\left(  u,v\right)  $ by letting $X$ and $Y$ be parametrized by applying Theorem C to $\mathbf{\Phi}$ and $e^{-i\pi/2}\mathbf{\Phi}$, respectively, where $u+iv \in \Omega$. To see this, one can check that 
\[
X_{u}=Y_{v}\text{ and }X_{v}=-Y_{u}%
\]
which is frequently given as a definition for conjugate minimal surfaces. More generally, for any 
$\theta\in\mathbb{R}$, the surfaces obtained from $e^{i\theta}\mathbf{\Phi}$ and 
$e^{i(\theta + \pi/2)}\mathbf{\Phi}$ are conjugate. 
Applying Definition \ref{ConjugateDefn} to $e^{i(\beta/2+\pi/2)}\mathbf{\tilde {\Phi}}$, we obtain conjugate rosette minimal surfaces from the minimal curves $e^{i\beta/2}\mathbf{\tilde {\Phi}}$ and $e^{i(\beta/2+\pi)}\mathbf{\tilde {\Phi}}$. The corresponding minimal surfaces are precisely $X_{\beta}$ and $X_{\beta+\pi}$. But by Proposition \ref{DiffBet} (ii) these surfaces are rotations of one another. Thus every rosette minimal surface is self-conjugate. 
The associate surfaces for $X_0$ are obtained by applying Theorem C to the set of minimal curves $\{e^{i\theta}\mathbf{\tilde {\Phi}}:\theta\in[0,2\pi]\}$, where the minimal surfaces corresponding to $\theta=0$ and $\theta=2\pi$ are identical in that they occupy the same points in space.  This family can be rewritten as 
$\{e^{i2\theta/2}\mathbf{\tilde {\Phi}}:2\theta\in[0,4\pi]\}=
\{e^{i\beta/2}\mathbf{\tilde {\Phi}}:\beta\in[0,4\pi]\}$, and the corresponding set of associate minimal surfaces is $\{X_{\beta}:\beta\in[0,4\pi]\}.$
The full range of of values of $\beta$ over an interval of length $4\pi$ may be necessary in order to produce a smooth deformation of the surfaces resulting in the same surface oriented identically in space - this is necessary when $n=4$ for example. However by Proposition \ref{DiffBet} part (iii), this set reduces to $\{X_{\beta}:\beta\in[0,\pi/2]\}$ when we consider surfaces that are identical up to a rotation. If we begin with a surface $X_{\beta}$ for any given real $\beta$, then the associate family is $\{X_{\beta+\beta'}:\beta'\in[0,4\pi]\}.$
If we define $k$ such that $\beta\in[k\pi/2,(k+1)\pi/2]$ then the associate family reduces to $\{X_{\beta+\beta'}:\beta'\in[k\pi/2-\beta,(k+1)\pi/2-\beta]\}$, up to rotations. Thus a full set of distinct surfaces $X_{\beta}$ is obtained when $\beta$ is restricted to such an interval of length $\pi/2$. Moreover, for a given even $n$, the rosette minimal surfaces $X_\beta$ all belong to one associate family of minimal surfaces. Thus we have proved the following theorem:

\begin{theorem}
\label{assfam}
Let $n$ be even with $n\ge4$, $\beta$ be real, and the minimal surface $X_{\beta}$ be as in Definition \ref{MSparam}. Then $X_{\beta}$ is self-conjugate. Moreover the associate family for $X_{\beta}$ is 
\[
A=\{X_{\beta+\beta'}:\beta'\in[0,4\pi]\}
\] 
where every minimal surface in $A$ is a rosette minimal surface and is an isometry of every other member of $A$, and $X_\beta(\mathbb{D})=X_{\beta+4\pi}(\mathbb{D})$. The set $B=\{X_{\beta'}:\beta'\in[0,\pi/2]\}$ contains all rosette minimal surfaces in $A$, up to a rotation, for the given value of $n$. 
\end{theorem}

\noindent In Figure \ref{conjfig} we show members of an associate family of minimal surfaces $X_\beta$ for $n=4$ and for several evenly spaced values of $\beta\in [-\pi/2, \pi/2]$. The leftmost image is $X_{-\pi/2}$ and the rightmost is $X_{\pi/2}$, which are a self conjugate pair. Because $X_{-\beta}$ is a rotation of $X_{\beta}$, the surfaces are not distinct, although the four right most surfaces in the figure, $X_{0}$, $X_{\pi/6}$, $X_{\pi/3}$, and $X_{\pi/2}$, are all distinct from one another. Each surface graph, apart from $X_{0}$ in the center, appears in two rotated forms.


\section{Extending the Rosette Minimal Surfaces}
\label{MSProps}

The surfaces $X_\beta$ are not complete. We described the boundaries and corners of $X_{\beta}(\mathbb{D})$ in Proposition \ref{corners} and Theorem \ref{cornersPi2}. There are two symmetries that, when present, can be used to extend a minimal surface across portions of its boundary, thereby incorporating the boundary points as interior points of the extended surface. These types of boundary points are both present in $X_{\pi/2}(\mathbb{D})$.
In Subsection \ref{apply1} we apply the first symmetry principle that involves reflection of the surfaces $X_{\pi/2}(\overline{\mathbb{D}})$. We also show that this reflectional symmetry can be obtained through a proper rigid motion, specifically a screw motion involving rotation about an axis, followed by translation along the axis. In Subsection \ref{saddletowers} we obtain saddle towers arising from repeated application of the first symmetry principle. 
The second symmetry principle also applies, but does not generally lead to an embedded extension. However in Section \ref{complete4}, we show that the completion of the rosette minimal surface for $n=4$ is the surface that is commonly referred to as the ``CLP" surface, first conceived of by H. A. Schwarz in \cite{SchwarzBook}.

\bigskip
\noindent {\bf Two symmetry Principles for Extending Minimal Surfaces}

\vspace{.15cm}

\noindent {\bf First Symmetry Principle} Whenever a minimal surface meets a plane orthogonally, the surface can be extended by reflection in that plane. Thus the connected sum of the minimal surface and its reflection in the plane is also a minimal surface.

\vspace{.2cm}

\noindent {\bf Second Symmetry Principle} Whenever a line or  segment is included in a minimal surface, the surface can be extended by rotation by $\pi$ about that line or segment. Thus the connected sum of the minimal surface and its rotation in the axis determined by the line or segment is also a minimal surface.

\vspace{.3cm}

\noindent These symmetries are widely described - see for example Theorem 4.4 of \cite{Oprea}.
\subsection{Applying the first symmetry principle}
\label{apply1}

We first show that we may apply the first symmetry principle to 
$X_{\pi/2}(\overline{\mathbb{D}})$, obtaining an extended surface that has holes, in the sense that there are simple closed curves in the complement of the surface not homeomorphic to any point in the complement (the extended surface is shown in the right graphic of Figure \ref{sixbuild}).  
In Proposition \ref{saddle} we describe the geometry of these holes in terms of size and symmetry, and other symmetries that arise in the extension of $X_{\pi/2}(\mathbb{D})$.  To describe the holes, we require some technical facts about the minimum values of $|f_{\pi/2}|$, and the maximum values of the height function of $X_{\pi/2}$, on circles where $|z|$ is constant. First we show that $X_{\pi/2}(\mathbb{D})$ meets a reflection plane orthogonally, so that the first symmetry principle applies. 
Recall by Theorem \ref{cornersPi2}, the height function of the surface $X_{\pi/2}$ attains extreme values in $\overline{\mathbb{D}}$ on arcs of $\partial\mathbb{D}$ where the height function is constant, in which case the boundary curve forms arcs in planes that are parallel to $\mathbb{C}$. The next proposition shows that $X_{\pi/2}(\mathbb{D})$ meets the planes orthogonally. 

\begin{proposition} 
\label{right}
    Let $n$ be an even integer, $n\ge4$, and $\beta\in\mathbb{R}$. Let $e^{i\theta}\in\partial\mathbb{D}$ and suppose the sequence $\{z_n\} \rightarrow e^{i\theta}$ where $\{z_n\}$ is a sequence in $\mathbb{D}$. Then $\lim_{n\rightarrow \infty} f_\beta(z_n)=f_\beta(e^{i\theta})$. The surface normal vector $X_\beta(z_n)$ also converges to a vector parallel to $\mathbb{C}$.
\end{proposition} 
\begin{proof}
    For any sense preserving harmonic mapping on $\mathbb{D}$, the unrestricted limit $\lim_{z\rightarrow e^{i\theta}} f_\beta(z)=f_\beta(e^{i\theta})$ exists, except on a countable subset of $\partial\mathbb{D}$ - see the theorem on p. 35 of \cite{PeterHMBook}, for example. The boundary functions $f_\beta(e^{it})$ for $\beta \in [0,\pi/2]$ are continuous, as proved in  \cite{RosetteMappings}, so this subset of $\partial\mathbb{D}$ is empty. Now consider the normal vector, for which the stereographic projection of the normal vector is $-i/\sqrt{\omega}=-i/z^{n/2}$ - see for example p. 169 of \cite{PeterHMBook}. Let $\{z_n\}$ be a sequence in $\mathbb{D}$ with limit $e^{i\theta}$. Then by continuity, the stereographic projection of the surface normal vector at $\{X_\beta(z_n)\}$ approaches $-ie^{i\theta/2}$, a complex number with magnitude $1$. Any such sequence of normal vectors at $\{X_\beta(z_n)\}$ approaches a vector parallel to $\mathbb{C}$.
    \end{proof}

\noindent We apply this to the surface $X_{\pi /2}(\mathbb{D})$, with the plane containing the boundary curves of $X_{\pi /2}$ of constant maximum height as the reflection plane. 

\begin{corollary}
\label{reffy}
    Let $n \in \mathbb{N}$ be even with $n \ge 4$, and $E=2\Gamma(5/4)^2/\sqrt\pi$. Let $l_S$ be the axis orthogonal to the complex plane that passes through $0$, oriented so when we take the real and imaginary axes together with $l_S$ as a third coordinate, we obtain a right handed system. Then the first symmetry principle applies to $X_{\pi /2}(\mathbb{D})$ through reflection in the plane $l_S=4E/n$.

\end{corollary}

\begin{proof}
We define $E$ to be half the side-length of the boundary of the square region $h_2(\overline{\mathbb{D}})$. Since $h_2(\overline{\mathbb{D}})$ is centered on $0$ and has a vertex $h_2(1)$ on the real axis, the square has sidelength $\sqrt{2}h_2(1)$. From Proposition 2.2 of \cite{RosetteMappings}, and since $h_2(1)=H_2(1)$, we have $E=h_2(1)/\sqrt{2}=\sqrt{\frac{\pi}{2}}\frac{\Gamma(5/4)}{\Gamma(3/4)}$. This simplifies with the gamma function identity $\Gamma(1+z)\Gamma(1-z)=\pi z \sin(\pi/z)$ to the form in the corollary statement. 
 Theorem \ref{cornersPi2} shows that for $t\in ( (k-1)\pi /n,k\pi /n)$ where $k$ is an odd integer, $X_{\pi /2}(e^{it})$ lies in a fixed plane $l_S=\frac{2\sqrt2}{n}h_2(1)$. At the same time, Proposition \ref{right} shows that the normal vector to $X_{\pi/2}$ becomes parallel to $\mathbb{C}$ as $z$ approaches a point $e^{i\theta}$ for $\theta\in( (k-1)\pi /n,k\pi /n)$. Therefore the surface $X_{\pi /2}(z)$ meets the plane $l_S=4E/n$ orthogonally, and the first symmetry principle applies with the plane $l_S=4E/n$.    
\end{proof}

\noindent An application of the first symmetry principle is illustrated in the right graphic of Figure \ref{sixbuild}, where we see that combining two rosette minimal surfaces using reflection results in a surface of higher genus. 

\subsubsection{Extrema of $|f_{\pi/2}|$ and the height function}
We now prove several technical results needed to describe the resulting holes and symmetries present in the extended surface. We begin with a lemma that is essentially the first derivative test. 

\begin{lemma}
\label{curvline}
Let $\alpha(t)$ be a regular curve with values in the upper half plane, and defined on an interval $(c-a,c+a)$ where $c$ and $a$ are real numbers with $a>0$. 
Suppose that $\alpha(t)$ has reflectional symmetry in the imaginary axis with respect to $c$, in that if $t\in (c-a,c)$ and $t'\in (c,c+a)$ satisfies $t-c=c-t'$ then $\alpha(t)$ and $\alpha(t')$ are reflections in the imaginary axis. Suppose also that $\arg(\alpha'(t))\in(\pi/2,\pi)$ for $t\in(c-a,c)$. Then $\operatorname{Im}\alpha(t)$ is strictly increasing on $(c-a,c)$ and strictly decreasing on $(c,c+a)$, and $\operatorname{Im}\alpha(t)$ has a global maximum at $t=c$. 
\end{lemma}

\begin{proof}
The assumptions show that $\operatorname{Re}(\alpha(t))$ is decreasing and $\operatorname{Im}(\alpha(t))$ is increasing on the interval $(c-a,c)$. Thus for $t\in (c-a,c)$, the tangent direction $\arg(\alpha'(t))$ is in the second quadrant and so $\operatorname{Im}(\alpha(t))$ is increasing on this interval. The tangent at $(\alpha(t'))$ is a reflection of the tangent at $(\alpha(t))$ in the imaginary axis, and so $\operatorname{Im}(\alpha(t))$ is decreasing on the interval $(c, c+a)$. Thus $\operatorname{Im}(\alpha(t))$ has a global maximum at $t=c$.
\end{proof}

\noindent We apply this lemma in the next two propositions. 

\begin{proposition}
\label{MaxHeight}
Let $n \in \mathbb{N}$ be even with $n \ge 4$. Let $r\in(0,1)$ and consider the height function for $X_{\pi/2}$ evaluated at  $z=re^{it}$ for $t\in[(2k-1/2)\pi/n,(2k+3/2)\pi/n]$ where $k$ is an integer. Then the height function is zero at each endpoint, and achieves its extreme value at the midpoint $(2k+1/2)\pi/n$ of the interval, which is a maximum if $k$ is even and a minimum if $k$ is odd. Moreover, the height function is strictly monotonic on both half-intervals $((2k-1/2)\pi/n,(2k+1/2)\pi/n)$ and $((2k+1/2)\pi/n,(2k+3/2)\pi/n)$.
\end{proposition}

\begin{proof}

While $h_n$ is not a convex mapping for $n>2$, $h_2$ is univalent and strictly convex on $\mathbb{D}$. To see this, we note that $h_2(0)=0$, $h_2'(0)=1$ and we easily compute    
\[
1+\frac{z h_2^{\prime\prime}(z)}{h_2^\prime(z)}=\frac{1+z^4}{1-z^4}.
\]
The real part of this expression clearly has non-negative real part on $\mathbb{D}$, since $(1+z)/(1-z)$ maps $\mathbb{D}$ to the right half plane, so Theorem 2.11 of \cite{DurenUni} applies. Thus for each $r\in(0,1)$, $h_2(re^{it})$ is strictly convex as a function of $t$. 
By Lemma \ref{h2Symm}, $e^{i\pi/4}h_2(z^{n/2})$ has reflectional symmetry with argument $(j+1)\pi/4$ with respect to $j\pi/(2n)$, which by Definition \ref{appSym}
means that if $z$ has argument $j\pi/(2n)$ then its image has argument $(j+1)\pi/4$. Thus
the image of $re^{-i\pi/(2n)}$ has argument $0$, and
the image of $re^{i\pi/(2n)}$ has argument $\pi/2$.
By univalence of $h_2$ the height function maps 
$[-\pi/(2n),\pi/(2n)]$ to an arc in the first quadrant. To see this observe that the the height function at $-\pi/(2n)$ has argument $0$ and the height function at $\pi/(2n)$ has argument $\pi/2$. Thus the strictly convex curve image traces a path from the positive real axis to the positive imaginary axis on $[-\pi/(2n),\pi/(2n)]$, and since $h_2$ is strictly convex with reflective symmetry in the real and imaginary axes, its tangent on this interval must have argument in the range $[0,\pi/2]$. The values of the height function are $0$ at $-\pi/(2n)$ and $\pi/(2n)$ by Theorem \ref{midnodalsize} (ii) b). By Lemma \ref{h2Symm} (iii), the height function has reflectional symmetry in the ray emanating from $0$ with argument $\pi/(2n)$, so it extends to be symmetric about this ray, and we can apply Lemma \ref{curvline} to the curve $\alpha(t)$ which is the image of $r_0e^{it}$ on the interval $[-\pi/(2n),3\pi/(2n)]$. Thus Lemma \ref{curvline} applies so the imaginary part of the height function is strictly monotonic on the intervals $(-\pi/(2n),\pi/(2n))$ and on $(\pi/(2n),3\pi/(2n))$, with maximum at $t=\pi/(2n)$. 
We extend the properties of the height function of $X_{\pi/2}(re^{it})$ to the interval $(3\pi/(2n),7\pi/(2n))$, using the reflectional symmetry of $X_{\pi/2}(\mathbb{D})$ in the asymptotic curves of the surface described in Theorem \ref{symmIn} (ii). We denote by $l_a$ the line containing the asymptotic curve that is the segment $X_{\pi/2}(re^{i3\pi/(2n)})$ for $-1\le r\le 1$. Theorem \ref{symmIn} (ii) shows that for each fixed $r\in(0,1)$, the curve $X_{\pi/2}(re^{it})$ for $t\in[3\pi/(2n),7\pi/(2n))$ is the image under rotation by $\pi$ about the axis $l_a$ of $X_{\pi/2}(re^{it})$ for $t\in(-\pi/(2n),3\pi/(2n)]$. Thus the height function of $X_{\pi/2}(re^{it})$ is 
non-positive on the interval $(3\pi/(2n),7\pi/(2n))$, decreasing from $0$ at $t=3\pi/(2n)$ to a minimum at $t=5\pi/(2n)$, and then increasing from that minimum to $0$ at $7\pi/(2n)$. Thus the height function has the stated intervals of monotonicity and local extrema as stated in the theorem, for $k=0$ and $k=1$. 
We conclude the theorem by applying the rotational symmetry for $X_{\pi/2}(\mathbb{D})$ of order $4\pi/n$ about the central axis orthogonal to $\mathbb{C}$ described in Proposition \ref{symm0}.
\end{proof}

\noindent Now that we have described the extreme heights of the height function $X_{\pi/2}$ on circles $z=r$ in $\mathbb{D}$, we locate the minima of $|f_{\pi/2}|$ on the same circles in Proposition \ref{fmin}. We use the following two lemmas on a particular linear combination of the hypergeometric functions $H_n$ and $G_n$, to understand extrema of $|f_{\pi/2}|$. 
\begin{lemma}
\label{tc}
    Let $n\in\mathbb{N}$ with $n\geq4$. The function
$F_{n}\left(  z\right)  =H_{n}\left(  z\right)  
+\frac{1}{n-1}G_{n}\left(z\right)$ defined on $\overline{\mathbb{D}}$ for $n\in\mathbb{N}$ with $n\ge 4$, is analytic on $\mathbb{D}$ and continuous on $\overline{\mathbb{D}}$. 
The image of the real axis in
$\mathbb{D}$ under $F_{n}$ is the real interval $\left[  F_{n}\left(  -1\right)  ,F_{n}\left(1\right)  \right],$ where 
$1<F_{n}\left(  -1\right)  <F_n\left(  0\right)  =n/\left(  n-1\right)  <F_n\left(
1\right)$. Moreover for $z\in\overline{\mathbb{D}}$ we have $F_{n}(-1) \leq \operatorname{Re}(F_n(z))\leq F_{n}\left(1\right)$, and for $z$ in the upper half open unit disk,  $F_n(z)$ is also in the upper half plane.
Moreover, both $\frac{n}{n-1}-F_n(-1)$ and $F_n(1)-\frac{n}{n-1}$ are decreasing with $n$.
\end{lemma}

\begin{proof}
By Proposition 2.2 of \cite{RosetteMappings}, both $H_{n}$ and $G_{n}$ are typically real functions, since their Taylor coefficients are positive. Thus the same is true of $F_{n}$, so it maps the upper half unit disk into the upper half plane, and the image of the closed upper half unit disk under $F_{n}$ lies in the upper half plane (see \cite{DurenUni} Section 2.8 for instance).
Since 
$\left\vert F\left(  z\right)  -n/\left(  n-1\right)  \right\vert
\leq\left\vert H_{n}\left(  z\right)  -1\right\vert +\frac{1}{n-1}\left\vert
G_{n}\left(  z\right)  -1\right\vert 
\leq F_{n}\left(  1\right)   -n/\left(  n-1\right),$ the image of the closed upper half unit disk under $F_{n}$ is contained in a closed half-disk centered on $\frac{n}{n-1}$ and of radius $F_{n}\left(  1\right)-\frac{n}{n-1}$, and for which the imaginary part is non-negative. 
Since  $H_{n}\left(  -1\right) \leq 
\operatorname{Re}%
\left(  H_{n}\left(  z\right)  \right)  
\leq H_{n}\left(1\right)  $ and
$G_{n}\left(  1\right) \leq \operatorname{Re}\left(  G_{n}\left(  z\right)  \right)  \leq G_{n}\left(
1\right),$  
we have $F_{n}\left(  -1\right) \le\operatorname{Re}(F_n) \leq F_{n}\left(  1\right)$. 
Being typically real, the function $F_n(z)$ maps the real interval $[-1,1]$ to a real interval, and the stated inequalities involving $F_n(-1), F_n(0)$ and $F_n(1)$ all follow from the inequalities satisfied by $H_n$ and $G_n$ on the real axis described in Proposition 2.2 of \cite{RosetteMappings} for real $z$, except for the decreasing sequences involving $F_n(\pm 1)$ and $n/(n-1)$. 
By Proposition 2.2 of \cite{RosetteMappings}, the mth
Taylor coefficient $a_{m}$ of $H_{n}\left(  z\right)  \,$and $b_{m}$ of
$\frac{1}{n-1}G_{n}\left(  z\right)  $ (expanded at $0$) are the positive terms
\[
a_{m}=A_{m}\frac{1}{2mn+1}\text{ and }b_{m}=A_{m}\frac{1}{\left(  2m+1\right)
n-1},\text{ }m\geq0
\]
where $A_{m}=\left(  \frac{1}{2}\right)  _{m}/m!$. The
Taylor coefficients of $F_{n}$ for $m\ge 0$ are then
\[
a_{m}+b_{m}=A_{m}\left(  \frac{1}{2mn+1}+\frac{1}{\left(  2m+1\right)
n-1}\right)
\]
so that
\[
F_{n}\left(  z\right)  =\frac{n}{n-1}+\frac{1}{2}\left(  \frac{1}{2n+1}%
+\frac{1}{3n-1}\right)  z+\frac{3}{8}\left(  \frac{1}{4n+1}+\frac{1}%
{5n-1}\right)  z^{2}+\cdots
\]
Since $a_{m}+b_{m} > 0$,  we express
$F_{n}\left(  -1\right)  $ as an alternating series and from the linear expansion we obtain
\[
F_{n}\left(  -1\right)  \geq\frac{n}{n-1}-\frac{1}{2}\left(  \frac{1}%
{2n+1}+\frac{1}{3n-1}\right).
\]
Setting the last expression to be greater than $1,$ we obtain the equivalent
inequality $7n^{2}+7n-2>0.$ Since this quadratic has two real roots less than $1$, we conclude that the inequality is satisfied for any $n\geq1$, so that $F_{n}(-1) >1$. When $z=1$ we have 
\[
F_{n}\left(  1\right)  -\frac{n}{n-1}=\sum_{m=1}^{\infty}a_m+b_m.
\]
Since each $a_{m}+b_{m}$ is decreasing with $n,$ we see that
$F_{n}\left(  1\right)  -\frac{n}{n-1}$ is also decreasing. Similarly, 
\[
\frac{n}{n-1} - F_{n}\left( - 1\right) =\sum_{m=1}^{\infty}(-1)^{m+1}\left(a_m+b_m \right).
\]
Since the first term is positive and each term  $a_{m}+b_{m}$ is decreasing with $n,$ the sum of this convergent series also decreases strictly with $n$. 

\end{proof}

\begin{figure}[h]
\includegraphics[width=12cm]
{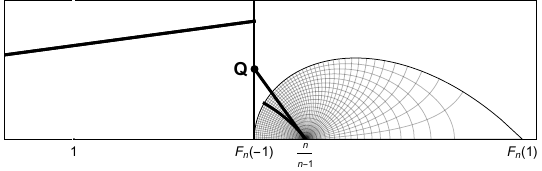}

\caption{The image of the upper half unit disk under $F_{n}$ for $n=4$, together with the curve $F_{n}(re^{i\theta_0})$ for $r\in(0,1)$ and some $\theta_0>3\pi/5$. The point $Q$ is the intersection of the ray emanating from $n/(n-1)$ with argument $\theta_0$ and the line $\operatorname{Re}(z) = F_n(-1)$. Also shown is a ray emanating from $0$ with argument $\pi/4-\theta_0/4$.}
\label{FigXXX}%
\end{figure}

\begin{lemma}
\label{thetaIneq}
    Let $n\in\mathbb{N}$ with $n\geq4$. The function
$F_{n}\left(  z\right)  =H_{n}\left(  z\right)  
+\frac{1}{n-1}G_{n}\left(z\right)$ defined on $\overline{\mathbb{D}}$ for $n\in\mathbb{N}$ with $n\ge 4.$ Then 
$\arg\left(  F_{n}\left(  re^{i\theta}\right)\right) 
\leq\pi/4-\theta/4$
for $0 \leq r \leq 1$ and $0 \leq \theta \leq \pi$. 
\end{lemma}

\begin{proof}
From the derivatives (\ref{deriv}) and the definitions of $h_n$ and $g_n$ of Definition \ref{rosetteDef},
\[
\frac{d}
{dz}
\left( zH_{n}\left(  z^{2n}\right)\right) =\frac{1}{\sqrt{1-z^{2n}}}
\text{ and }
\frac
{d}{dz}\left(  \frac{1}{n-1}z^{n-1}G_{n}\left(  z^{2n}\right)  \right)
=
\frac{z^{n-2}}{\sqrt{1-z^{2n}}},
\]
the derivatives of $H_{n}$ and $G_{n}$ are easily computed as
\[
H_{n}^{\prime}\left(  z\right)  =\frac{\frac{1}{\sqrt{1-z}}-H_{n}\left(
z\right)  }{2nz}\text{ and }\frac{1}{n-1}G_{n}^{\prime}\left(  z\right)
=\frac{\frac{1}{\sqrt{1-z}}-G_{n}\left(  z\right)  }{2nz}.
\]
Thus
$\arg\left(  \frac{\partial}{\partial r}H_{n}\left(  re^{i\theta_{0}}\right)
\right)  =\arg\left(  \frac{1}{\sqrt{1-re^{i\theta_{0}}}}-H_{n}\left(
re^{i\theta_{0}}\right)  \right)  $ 
and 
$\arg\left(  \frac{\partial}{\partial r}\frac{1}{n-1}G_{n}\left(  re^{i\theta_{0}}\right)  \right)  =\arg\left(
\frac{1}{\sqrt{1-re^{i\theta_{0}}}}-G_{n}\left(  re^{i\theta_{0}}\right)
\right)$. 
We show these expressions are increasing as functions of $r,$ for a fixed $\theta_{0}\in\left(  0,\pi\right)$. While convexity of $H_{n}$ and
$G_{n}$ imply that these expressions increase for fixed $r$ as the
argument increases, we must prove it for the plane curves $r\longmapsto H_{n}\left(re^{i\theta_{0}}\right)$ and 
$r\longmapsto G_{n}\left(re^{i\theta_{0}}\right)$. 
Elementary calculus shows that the
planar signed curvature of $r\longmapsto H_{n}\left(  re^{i\theta_{0}}\right)
$ is
\[
\operatorname{Im}\left(  \frac{e^{i\theta_0}H_{n}^{\prime\prime}\left(
re^{i\theta_{0}}\right)  }{\left\vert H_{n}\left(  re^{i\theta_{0}}\right)
\right\vert H_{n}^{\prime}\left(  re^{i\theta_{0}}\right)  }\right)  =\frac
{1}{\left\vert z\right\vert \left\vert H_{n}\left(  z\right)  \right\vert
}\operatorname{Im}\left(  \frac{zH_{n}^{\prime\prime}\left(  z\right)  }%
{H_{n}^{\prime}\left(  z\right)  }\right),
\] where $z=re^{i\theta_0}$.
We prove 
$\operatorname{Im}\left(  \frac{zH_{n}^{\prime\prime}\left(  z\right)  }{H_{n}^{\prime}\left(  z\right)  }\right)
>0$ for $z$ in the upper half disk, to conclude that this curvature is positive. 
From $H_{n}^{\prime}\left(  z\right)  $ we obtain
\[
H_{n}^{\prime\prime}\left(  z\right)  =\frac{\frac{z}{2\left(  1-z\right)
}-\left(  1+\frac{1}{2n}\right)  \left(  1-\sqrt{1-z}H_{n}\left(  z\right)
\right)  }{2nz^{2}\sqrt{1-z}}%
\]
and%
\[
\frac{zH_{n}^{\prime\prime}\left(  z\right)  }{H_{n}^{\prime}\left(  z\right)
}=\frac{\frac{z}{2\left(  1-z\right)  }-\left(  1+\frac{1}{2n}\right)  \left(
1-\sqrt{1-z}H_{n}\left(  z\right)  \right)  }{1-\sqrt{1-z}H_{n}\left(
z\right)  }.
\]
A similar calculation for $G_{n}$ yields
\[
\frac{zG_{n}^{\prime\prime}\left(  z\right)  }{G_{n}^{\prime}\left(  z\right)
}=\frac{\frac{z}{2\left(  1-z\right)  }-\left(  \frac{3}{2}-\frac{1}%
{2n}\right)  \left(  1-\sqrt{1-z}G_{n}\left(  z\right)  \right)  }%
{1-\sqrt{1-z}G_{n}\left(  z\right)  }.
\] 
These expressions are typically real, since the power series 
$\sqrt{1-z}$ has real Taylor coefficients, so both of the previous expressions have positive imaginary part when $\operatorname{Im}(z)>0$. Therefore the images of the radial lines in the upper half unit disk have positive curvature, and the
derivatives $\arg\left(  \frac{\partial}{\partial r}H_{n}\left(
re^{i\theta_{0}}\right)  \right)  $ and $\arg\left(  \frac{\partial}{\partial
r}G_{n}\left(  re^{i\theta_{0}}\right)  \right)$ are increasing with $r$.
Finally note that the minimum value of the argument of the tangent of each radial curve is $\theta_{0}.$ To see this, consider
\[
\frac{\partial}{\partial r}H_{n}\left(  re^{i\theta_{0}}\right)
=e^{i\theta_{0}}H_{n}^{\prime}\left(  re^{i\theta_{0}}\right)  \text{ and }
\frac{\partial}{\partial r}G_{n}\left(  re^{i\theta_{0}}\right)
=e^{i\theta_{0}}G_{n}^{\prime}\left(  re^{i\theta_{0}}\right).
\]
Since $H_{n}^{\prime}\left(  0\right)  $ and
$G_{n}^{\prime}\left(  0\right)  $ are non-zero and real, the arguments of the derivatives 
$\frac{\partial}{\partial r}
\left(H_{n}\left(  re^{i\theta_{0}}\right)\right)$
and
$\frac{\partial}{\partial r}
\left(G_{n}\left(  re^{i\theta_{0}}\right)\right)$
at $r=0$ are 
$\theta_{0}$. Thus each $\theta_{0}\in\left(
0,\pi\right)$ is a common lower bound for both 
$\arg\left(\frac{\partial}{\partial r}
\left(H_{n}\left(  re^{i\theta_{0}}\right)\right)\right)$
and
$\arg\left(\frac{\partial}{\partial r}
\left(\frac1nG_{n}\left(  re^{i\theta_{0}}\right)\right)\right)$, so the same is true for $\arg\left(\frac{\partial}{\partial r}
\left(F_{n}\left(  re^{i\theta_{0}}\right)\right)\right)$.

The curve
$F_{n}\left(  re^{i\theta_{0}}\right)  $ for $0\leq r\leq r_{0}$ is a path
from $n/\left(  n-1\right)  $ to $F_{n}\left(  r_{0}e^{i\theta_{0}}\right)$, and we can apply the mean value theorem to this path. 
Thus the secant line from $n/\left(
n-1\right)  $ to $F_{n}\left(  r_{0}e^{i\theta_{0}}\right)$ has argument greater than $\theta_0$ while 
$F_{n}\left(  r_{0}e^{i\theta_{0}}\right)$ is in the upper half plane. Thus $F_{n}\left(  r_{0}e^{i\theta_{0}}\right)$ lies in the sector in the upper half plane bounded by the ray emanating from $n/(n-1)$ with argument $\theta_0$, and the ray on real axis
$\operatorname{Re}(z)\le n/(n-1)$ (see Figure \ref{FigXXX}). 
Define $Q$ to be the point where the ray emanating from $n/\left(  n-1\right)  $ with argument $\theta_{0}$ meets
$\operatorname{Re}z=F_{n}\left(  -1\right).$
Then the imaginary part of $Q$ is
$\left(  \frac{n}{n-1}-F_{n}\left(  -1\right)  \right)  \tan\left(  \pi
-\theta_{0}\right)  $ and $\arg\left(  F_{n}\left(  re^{i\theta}\right)
\right)  <\arg Q.$ We prove the inequality stated in this lemma by showing that $\arg Q\leq
\pi/4-\theta/4.$ First consider a ray emanating from the
origin with $\arg z=\pi/4-\theta/4,$ that intersects the line
$\operatorname{Re}z=F_{n}\left(  -1\right)  $ at a point with imaginary value
$F_{n}\left(  -1\right)  \tan\left(  \pi/4-\theta/4\right)$. We show this latter point on the line has a larger imaginary value than $Q,$ so that
the argument of $Q$ is smaller than $\pi/4-\theta/4.$ Thus we
will prove
\[
\left(  \frac{n}{n-1}-F_{n}\left(  -1\right)  \right)  \tan\left(  \pi
-\theta\right)  <F_{n}\left(  -1\right)  \tan\left(  \pi/4-\theta/4\right)  .
\]
In fact we prove the stronger inequality 
    \begin{equation}
     \left(\frac{n}{n-1}-F_n(-1)\right)\tan(\pi-\theta) < \tan(\pi/4-\theta/4),    
     \label{fundIneq}
    \end{equation}
since by Lemma \ref{tc} $F_n(-1)>1$. The function $\tan(\pi-\theta)=-\tan(\theta)$ decreases from $\infty$ to $0$ on the interval $(\pi/2,\pi)$, while $\tan(\pi/4-\theta/4)$ decreases from $\infty$ to $0$ on $(-\pi,\pi)$, so both functions are decreasing and concave up on the interval 
$(3\pi/5,\pi)$. Thus on the interval $(3\pi/5,\pi)$, $\tan(\pi/4-\theta/4)$ from the right of (\ref{fundIneq}) lies above its tangent line at $(\pi,0)$, and $\left(\frac{n}{n-1}-F_n(-1)\right)\tan(\pi-\theta)$ from the left of (\ref{fundIneq}) lies below its secant line on $(3\pi/5,\pi)$. We prove (\ref{fundIneq}) by showing that this secant line is always less than this tangent line on the interval $(3\pi/5,\pi)$. 
The tangent line has slope $-1/4$, and so its value at $3\pi/5$ is $\pi/10$.
Evaluating at $3\pi/5$, the value of the left quantity in (\ref{fundIneq}) is $(\frac{n}{n-1}-F_n(-1))\tan(2\pi/5)$. We approximate $\frac{n}{n-1}-F_n(-1))$ from its alternating series, and the linear term gives a lower bound of $10/99$ for $n=4$, which is an overestimate for $\frac{4}{3}-F_4(-1))$, yet we note that 
$(\frac{n}{n-1}-F_n(-1))\tan(2\pi/5)<10/99\tan(2\pi/5) \approx 0.3109<\pi/10.$
The inequality holds for all $n\ge 4$ since 
Lemma \ref{tc} shows that $(\frac{n}{n-1}-F_n(-1))$ decreases with $n$.
 We now turn to the second case, when $z_{0}=r_{0}e^{i\theta_{0}}$
and $\theta<3\pi/5.$ First note that for such $\theta$,
$\pi/4-\theta/4>\pi/4-3\pi/20=\pi/10.$ We show that for $z\in \mathbb{D}$ with $\arg
z<3\pi/5$ we have $\arg F_{n}\left(  z\right)  <\pi/10.$ For $z\in \mathbb{D}$ we have
$\operatorname{Re}\left(  F_{n}\left(  z\right)  \right)  >$ $F_{n}\left(
-1\right)  $ and additionally with $\arg z<3\pi/5$ we have $\operatorname{Im}%
\left(  F_{n}\left(  z\right)  \right)  <F_{n}\left(  1\right)  -\frac{n}%
{n-1}.$ Recall that by Lemma \ref{tc} that 
$F_{n}\left(-1\right) >1$, so
\[
\arg F_{n}\left(  re^{i\theta}\right)  <\arctan\left(  \frac{F_{n}\left(
1\right)  -\frac{n}{n-1}}{F_{n}\left(  -1\right)  }\right)  <
\arctan\left(F_{n}\left(  1\right)  -\frac{n}{n-1}\right).
\]
By Lemma \ref{tc}, $F_{n}\left(  1\right)  -\frac{n}{n-1}$ is increasing with $n,$ so we evaluate
$F_4(1)=H_4(1)+G_4(1)/3=H_4(1)(1+\frac{G_4(1)}{3H_4(1)})$. But by Proposition 2.2 of \cite{RosetteMappings},  
$\frac{G_n(1)}{(n-1)H_n(1)}=\tan(\pi/(2n))$ so 
$F_4(1)=H_4(1)(1+\tan(\pi/8))=\sqrt{2}H_4(1)$ and we recall $H_4(1)=\sqrt{\pi}\Gamma(9/8)/\Gamma(5/8)$. Since  
$\arctan(\sqrt{2\pi}\Gamma(9/8)/\Gamma(5/8)-4/3)\approx
0.302<\pi/10$, the stated inequality holds for $n\ge 3$.

\end{proof}

\begin{proposition}
\label{fmin}  
  Let $n\ge 3$ be an integer and let $r\in(0,1)$. The minimum magnitude of $|f_{\pi/2}(re^{it})|$ on the circle $re^{it}$ for $0\leq t\leq 2\pi$ is assumed when $t=\pi/(2n)$.
\end{proposition}

\begin{proof}
A short calculation using Definition \ref{rosetteDef} gives
    \[
    |f_{\pi/2}(z)|^2 = |h_n(z)|^2+|g_n(z)|^2
    -2\operatorname{Im}\left( h_n(z)g_n(z) \right).
    \]
    By Proposition 2.2 in \cite{RosetteMappings}, both $H_n$ and $G_n$ are convex univalent mappings, and their images are symmetric about the real axis, and lie in the half plane $\operatorname{Re}(z) > 5/6$. Moreover we see the negative real axis in $\mathbb{D}$ is mapped to a real interval contained in $(5/6,1)$. Thus for each fixed $r$ with $0<r<1$, both $H_n(re^{it})$ and $G_n(re^{it})$ are convex curves with minimum magnitudes such that $5/6 < |G_n(-r)|, |H_n(-r)| < 1$. It is therefore obvious that both $|H_n(re^{it})|$ and $|G_n(re^{it})|$ achieve their minima $|H_n(-r)|$ and $|G_n(-r)|$ at $t=\pi$. Thus the minimum values of $|h_n(re^{it})|$ and $|g_n(re^{it})|$ occur when $|H_n(r^{2n}e^{i2nt})|$ and $|G_n(r^{2n}e^{i2nt})|$ achieve their minima, for example at $t=\pi/(2n)$. Due to rotational and reflectional symmetry of $f_{\pi/2}(\overline{\mathbb{D}})$ it is sufficient to consider values of $t$ in the range $0 \le t \le \pi/n.$ We show for a fixed $r$ for which $0<r<1$, that 
    $\operatorname{Im}(h_ng_n(re^{it}))$  achieves its maximum at $t=k\pi/(2n)$.
    The image of the sector of $\mathbb{D}$ determined by $0 < \arg(z) <\pi/n$ under $h_n(z)g_n(z)$ lies in the upper half plane. This is due to Proposition 3.3 of \cite{RosetteMappings}, which shows that the image of this sector of $\mathbb{D}$ under $h_n$ has argument in the same range, while $g_n$ maps that sector of $\mathbb{D}$ to a sector with argument between $0$ and $\pi-\pi/n$. We will show that Lemma \ref{curvline} applies. First note that the derivative of $h_ng_n(z)$ is $\left(g_n(z)+z^{n-2}h_n(z)\right)/\sqrt{1-z^{2n}}$ so that 
    \[
    \frac{\partial}{\partial t}\left( h_ng_n(re^{it}) \right)
    = ire^{it}\left(g_n(re^{it})
    +r^{n-2}e^{i(n-2)t}h_n(re^{i(n-2)t})\right)/\sqrt{1-r^{2n}e^{i2nt}}
    \]
The function $h_{n}g_{n}(z)$ has reflectional
symmetry in the imaginary axis, with respect to the line that contains the ray from $0$ with $\arg z=\pi/\left(  2n\right).$ To see this let $z_{0}\in \mathbb{D}$ with $|z_{0}|=r$ and write 
$z_{0}=r_{0}e^{i\left(  \pi/\left(  2n\right)  +\theta\right)  }$ for some $\theta$. Then the images of $z_{0}$ and 
$z_{0}^{\prime}=r_{0}e^{i\pi/(2n)-\theta}$ are
\begin{align*}
h_{n}g_{n}\left(  r_{0}e^{i\left(  \pi/\left(  2n\right)  \pm
\theta\right)  }\right)   &  =\frac{1}{n-1}r_{0}^{n}e^{i\left(  \pi/2\pm
n\theta\right)  }H_{n}\left(  r_{0}^{2n}e^{i\left(  \pi\pm2n\theta\right)
}\right)  G_{n}\left(  r_{0}^{2n}e^{i\left(  \pi\pm2n\theta\right)  }\right)
\\
&  =i\frac{1}{n-1}r_{0}^{n}e^{\pm in\theta}H_{n}\left(  -r_{0}^{2n}%
e^{\pm2in\theta}\right)  G_{n}\left(  -r_{0}^{2n}e^{\pm2in\theta}\right),
\end{align*}
so the images of $z_{0}$ and
$z_{0}^{\prime}$ are conjugate quantities multiplying $i$. To apply Lemma \ref{curvline}, it remains to show that $\arg\frac{\partial}{\partial t}\left(  h_{n}g_{n}\left(  re^{it}\right)  \right) $ lies in the second quadrant for $0\leq t \leq \pi/(2n)$. We compute the argument of this derivative: 
\[
\pi/2+\left(  nt-\frac{1}{2}\arg\left(
1-r^{2n}e^{i2nt}\right)  \right)  +\arg\left(  H_{n}\left(  r^{2n}%
e^{i2nt}\right)  +\frac{1}{n-1}G_{n}\left(  r^{2n}e^{i2nt}\right)  \right).
\]
Both $\arg\frac{z^{n}}{\sqrt{1-z^{2n}}}
=nt-\frac{1}{2}\arg\left(  1-r^{2n}e^{i2nt}\right)  $ and 
$\arg\left(
H_{n}\left(  z^{2n}\right)  +\frac{1}{n-1}G_{n}\left(  z^{2n}\right)  \right)
$ are positive, but we must show
\[
\pi/2+\left(  nt-\frac{1}{2}\arg\left(  1-r^{2n}e^{i2nt}\right)  \right)
+\arg\left(  H_{n}\left(  r^{2n}e^{i2nt}\right)  +\frac{1}{n-1}G_{n}\left(
r^{2n}e^{i2nt}\right)  \right)  \leq\pi.
\]
For any $\theta\in\left(  0,\pi\right)  \ $we easily show $\arg\left(
1-re^{i\theta}\right)  $ is decreasing with $r\in(0,1]$.
Note that $\arg\left(  1-re^{i\theta}\right)  =\arctan\left(  \frac{r\sin\theta}%
{r\cos\theta-1}\right)$ where $\frac{r\sin\theta}{r\cos\theta-1}<0$. This latter expression is decreasing
with $r,$ which can be seen for instance by considering its reciprocal
$\frac{r\cos\theta-1}{r\sin\theta}=\cot\theta-\frac{\csc\theta}{r}$, that has positive derivative. 
Using
\[
nt-\frac{1}{2}\arg\left(  1-r^{2n}e^{i2nt}\right)  \leq nt-\frac{1}{2}%
\arg\left(  1-e^{i2nt}\right)  =nt/2+\pi/4
\]
it is sufficient to show for $t\in\left(  0,\pi/\left(  2n\right)
\right)  $ that%
\[
\arg\left(  H_{n}\left(  r^{2n}e^{i2nt}\right)  +\frac{1}{n-1}G_{n}\left(
r^{2n}e^{i2nt}\right)  \right)  \leq\pi/4-nt/2.
\]
Noting the definition of $F_n$ in Lemma \ref{tc}, we simplify further, replacing $t$ with $\theta/\left(  2n\right)  $ and
replacing $r^{2n}$ with $r$, giving the equivalent inequality stated in Lemma \ref{thetaIneq}, where $0<\theta<\pi$ and $0<r<1$.
Thus Lemma \ref{curvline} applies to $\operatorname{Im}(h(re^{it})g(re^{it}))$ has its maximum at $t=\pi/(2n).$ Since each of $|h_n(re^{it})|$, $|g_n(re^{it})|^2$ and $-2\operatorname{Im}\left( h(re^{it}))g(re^{it})) \right)$ have their minimum values at $t=\pi/(2n)$, and by rotational symmetry of $f_{\pi/2}$, this is the smallest magnitude that can be attained by $|f_{\pi/2}(re^{it})|$.
\end{proof}

\begin{figure}[h]
\centering\parbox{6cm}{
\includegraphics[width=9cm]
{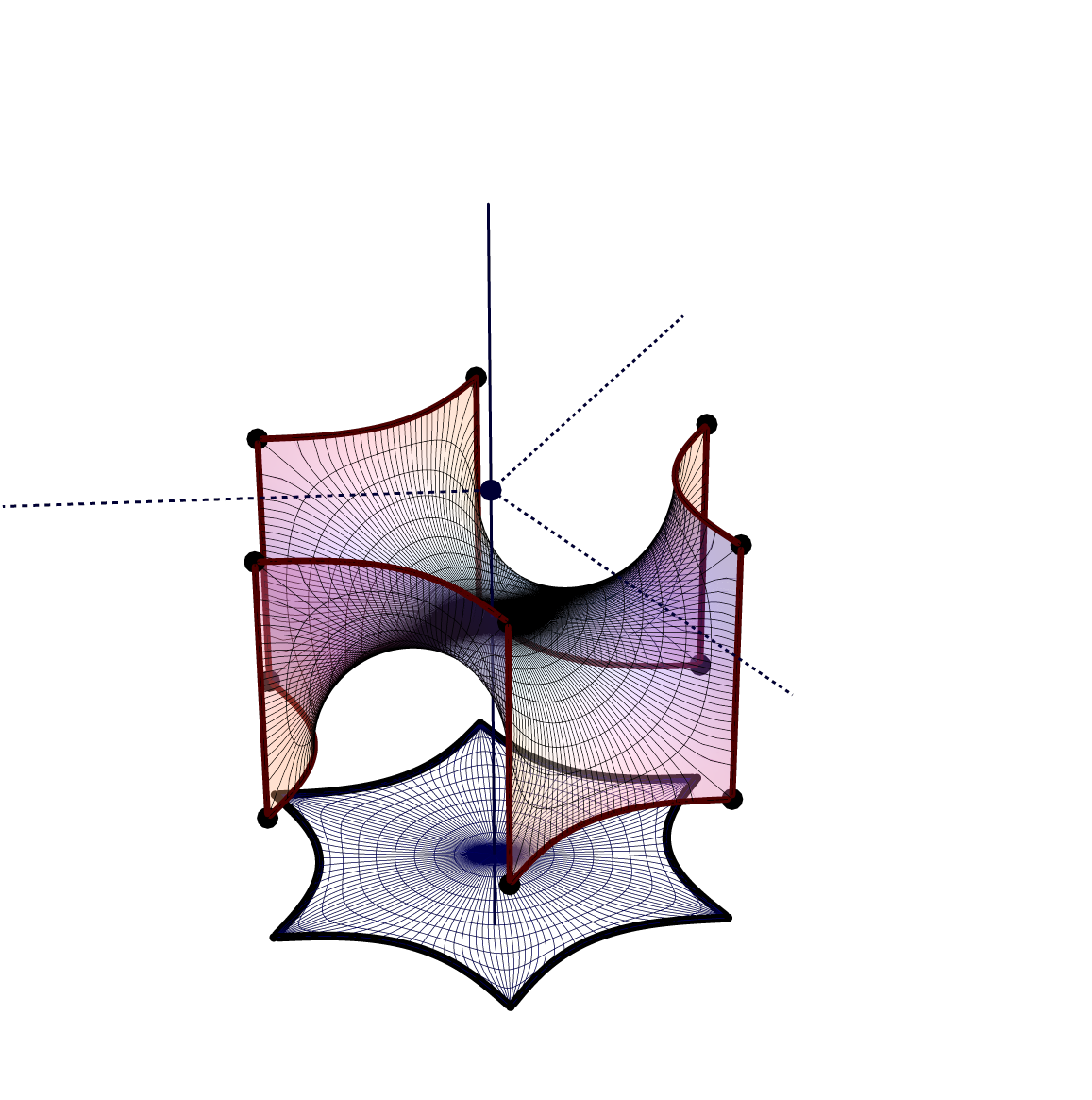}
} 
\qquad\begin{minipage}{5cm}
\includegraphics[width=5cm]{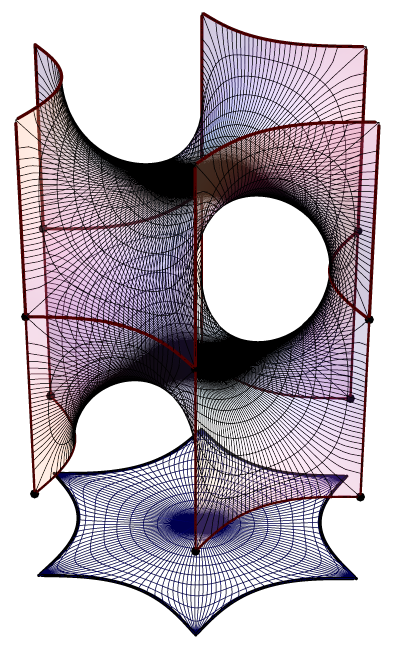}
\end{minipage}
\caption{The minimal graph $X_{\pi/2}(\mathbb{D})$ for $n=6$ (left), and its extension by the screw motion described in Proposition \ref{saddlesymm}, or equivalently by reflection in the plane $l_S=4E/n$ (right). The $n/2$ opening rays in the plane $l_S=4E/n$ are also indicated, by dashed lines in the left graphic as defined in Definition \ref{opening}. This plane $l_S=4E/n$ lies midway between the flat saddle points $0$ and at distance $8E/n$ along $l_S$. The projection $f_{\pi/2}(\mathbb{D})$ of $X_{\pi/2}(\mathbb{D})$ to $\mathbb{C}$ is shown, but translated away from the surfaces for ease of viewing. }%
\label{sixbuild}%
\end{figure}

\begin{proposition}
\label{fconvex}
 The magnitude $|f_{\pi/2}(re^{i\pi/(2n)})|$ is strictly increasing for $0< r<1$.  
 
\end{proposition}

\begin{proof}
By Definition \ref{rosetteDef} we have
$f_{\pi/2}(re^{i\pi/(2n)})=e^{i\pi/4}h_n(re^{i\pi/(2n)})+e^{-i\pi/4}\overline{g_n(re^{i\pi/(2n)})}$. 
Recall from (\ref{wow}) that
\[
f_{\pi/2}(re^{i\pi/(2n)})=e^{i(\pi/4+\pi/(2n))}
\left(rH_n(-r^{2n})-\frac{r^{n-1}}{n-1}G_n(-r^{2n})\right),
\] 
where the last factor is clearly real, so that $f_{\pi/2}(re^{i\pi/(2n)})$ is a segment for $r$ in the interval $[0,1]$. 
Using (\ref{spokeshghalf}) we write this last real factor as 
$ e^{-i\pi/(2n)} h(e^{i\pi/(2n)}r)-\frac{e^{i\pi/(2n)}}{i}  g(e^{i\pi/(2n)}r)$. Applying the derivative formulae for $h_n$ and $h_n$ given in (\ref{deriv}) we obtain 
\[
\frac{\partial}{\partial r}\left(rH_n(-r^{2n})-\frac{r^{n-1}}{n-1}G_n(-r^{2n})\right)
=\frac{1-r^{n-2}}{\sqrt{1+r^{2n}}},
\]
which is clearly positive for $r\in(0,1)$. Thus the quantity 
$rH_n(-r^{2n})-\frac{r^{n-1}}{n-1}G_n(-r^{2n})$ is increasing for $r$ in $(0,1)$ and positive, so
$|f_{\pi/2}(re^{i\pi/(2n)})|=rH_n(-r^{2n})-\frac{r^{n-1}}{n-1}G_n(-r^{2n})$. Thus we have shown that $|f_{\pi/2}(re^{i\pi/(2n)})|$ is strictly increasing with $r.$
\end{proof}

\subsubsection{Application of the first symmetry principle}
We return to extending $X_{\pi/2}(\overline{\mathbb{D}})$ through applying the first symmetry principle.
Recall that by Corollary \ref{reflect}, the reflection $R_\mathbb{C}(X_{\pi/2}(\overline{\mathbb{D}}))$ of $X_{\pi/2}(\overline{\mathbb{D}})$ is also a rotation of $X_{\pi/2}(\overline{\mathbb{D}})$. We use this to define the extension equivalently by a screw motion in the statement of Proposition \ref{saddlesymm}. We also describe the group of symmetries of this extended surface. The symmetry group of $f_{\pi/2}(\mathbb{D})$ is $D_{n}$ (see Corollary 4.14 in \cite{RosetteMappings}), where $D_{n}$ is the dihedral symmetry group of order $n$. Due to the height function of $X_{\pi/2}$, which changes between positive and negative on neighboring sectors of $\overline{\mathbb{D}}$, the symmetry group for $f_{\pi/2}(\mathbb{D})$ is $D_{n/2}$. In the next proposition we describe the symmetry group for the extended surface. Figure \ref{sixbuild} provides an illustration of this extended surface for $n=3$.

\begin{proposition}
\label{saddlesymm} 
Let $n \in \mathbb{N}$ be even with $n \ge 4$, and $E=2\Gamma(5/4)^2/\sqrt\pi$. Let $l_S$ be the axis orthogonal to the complex plane that passes through $0$, oriented so when we take the real and imaginary axes together with $l_S$ as a third coordinate, we obtain a right handed system. We form an extended surface consisting of the connected sum of $X_{\pi/2}(\overline{\mathbb{D}})$ and the image of $X_{\pi/2}(\overline{\mathbb{D}})$ under the screw motion of rotation by $2\pi/n$ about $l_S$, and translation along $l_S$ by $8E/n$. Then this extended surface is the minimal surface obtained by the first symmetry principle applied to $X_{\pi/2}(\overline{\mathbb{D}})$ in the plane $l_S = 4E/n$. Moreover, the extended surface is connected, and its group of symmetries is $D_{n/2}\times \mathbb{Z}_2$, of order $2n$. Three symmetries that generate the symmetry group are
\begin{enumerate}[(i)]
    \item reflection in the plane $l_S = 4E/n$
    \item rotational symmetry around the axis $l_S$ of $4\pi/n$ radians
    \item reflectional symmetry in a plane orthogonal to $\mathbb{C}$ and passing through a line containing two mid-nodal points of $f_{\pi/2}$ collinear with $0$ 
\end{enumerate}

\end{proposition}

\begin{proof}
The reflection of $X_{\pi/2}(\overline{\mathbb{D}})$ in $l_S=4E/n$ is a translation of $R_\mathbb{C}(X_{\pi/2}(\overline{\mathbb{D}}))$ by $8E/n$ along $l_S$, since we are reflecting in the plane $l_S=4E/n$ rather than $\mathbb{C}$. By Corollary \ref{reflect}, $R_\mathbb{C}(X_{\pi/2}(\overline{\mathbb{D}}))$ is a rotation of 
$X_{\pi/2}(\overline{\mathbb{D}}))$ about $l_S$ by $2\pi/n$, so the reflection of $X_{\pi/2}(\overline{\mathbb{D}})$ in $l_S=4E/n$ is the screw motion described. Thus the extended surface is the same one obtained by applying the first symmetry principle, and we have proved that the extended surface is a minimal surface. 
The surface $X_{\pi/2}(\overline{\mathbb{D}})$ is clearly connected as it is the continuous image of $\overline{\mathbb{D}}$, and the extended surface can be viewed as the connected sum of $X_{\pi/2}(\overline{\mathbb{D}})$ with its reflection in the plane $l_S=4E/n$. By Theorem \ref{cornersPi2} and Corollary \ref{reffy}, $4E/n$ is the maximum value of the height function of $X_{\pi/2}$ on $\overline{\mathbb{D}}$. Therefore $X_{\pi/2}(\overline{\mathbb{D}})$ intersects its reflection in this plane, so the extended surface is connected. 
The extended surface lies within a prism of a regular $n$-gon where the vertices of the prism are the corners of $X_{\pi/2}(\overline{\mathbb{D}})$ that lie in the plane $l_S=-4E/n$ and the points with the same projection to $\mathbb{C}$ but lying in the plane $l_S=12E/n$. 
The symmetry group of the prism formed by a regular $n$-gon is $D_n\times\mathbb{Z}_2$ so the symmetry group of the extended surface must be a subset of this group. 
The transformation in (i) is a symmetry of the extended surface, since applying a screw motion to $X_{\pi/2}(\overline{\mathbb{D}})$ is the same transformation as reflection in the plane $l_S=4E/n$. For (ii), rotation by $4\pi/n$ about the axis $l_S$ is a symmetry of 
$X_{\pi/2}(\overline{\mathbb{D}})$ by Proposition \ref{symm0}. It is also a symmetry of the image of
$X_{\pi/2}(\overline{\mathbb{D}})$ under the screw motion described in the proposition, since the screw motion is a proper rigid motion along $l_S$.
Finally we consider reflection in a plane described in (iii), which by Theorem \ref{symmIn} (ii) b) is a symmetry of $X_{\pi/2}(\overline{\mathbb{D}})$. The same result applies to the rotation of $X_{\pi/2}(\overline{\mathbb{D}})$ about the axis $l_S$ by $2\pi/n$ radians, due to the fact that the images of the mid-nodal points under this rotation are again mid-nodal points. The extended surface is thus a connected sum of two sets invariant under the reflection in this plane through the mid-nodal points and $0$, and so this reflection is a symmetry of the extended surface. 
We can take the reflection in (i), the rotation in (ii), and any of the reflections in a plane described in (iii) to generate the group of symmetries. The rotations in (ii) generate a cyclic group of order $n/2$, and with the reflection in (iii) we obtain a dihedral group $D_{n/2}$. Reflection may be composed with any of the elements of the symmetries forming the group $D_{n/2}\times \mathbb{Z}_2$. 
\end{proof}

\begin{remark}
\label{symmX}
    Another symmetry of the extended surface of Proposition \ref{saddlesymm} is rotational symmetry by $\pi$ around lines in the plane $l_S=4E/n$ that project to $\mathbb{C}$ in a line passing through two mid-nodal points of $f_{\pi/2}$ collinear with $0$. This can be viewed as reflection in a plane orthogonal to $\mathbb{C}$, described in Proposition \ref{saddlesymm} (iii), followed by reflection in the plane parallel to $\mathbb{C}$ described in Proposition \ref{saddlesymm} (i). 
    In the case that $n$ is divisible by $4$, inversion in the point on $l_S$ that lies in the plane $l_S=4E/n$ is a symmetry of the extended surface. This inversion can be obtained by rotation by $\pi$ about the axis $l_S$, followed by reflection in the plane $l_S=4E/n$, both of which are symmetries of the extended surface. 
    When $n/2$ is odd, rotation by $\pi$ about the axis $l_S$ is not a symmetry of the extended surface, and there is no inversion point in the extended surface (although $0$ is an inversion point for $X_{\pi/2}(\overline{\mathbb{D}})$ when $n/2$ is odd).
\end{remark}

\noindent The symmetry of Proposition \ref{saddlesymm} (iii) is illustrated for $n=6$ in Figure \ref{sixbuild}. A plane orthogonal to $\mathbb{C}$ passing through the dashed lines indicated in the left graphic is a plane of symmetry for the extended surface. Moreover, these dashed lines also define axes of rotational symmetry mentioned in Remark \ref{symmX}. We now describe further line segments in the extended surface in Proposition \ref{saddle}. The $n/2=3$ line segments that are asymptotic curves in each copy of $X_{\pi/2}(\overline{\mathbb{D}})$ of Proposition \ref{saddle} (ii) are present (but not emphasized) in Figure \ref{sixbuild}. Proposition \ref{saddle} (iv) also describes semi-infinite circular cylinders that remain disjoint from the extended surface, with axes formed by $n/2$ rays in the plane $l_S=4E/n$, and these cylinders can be visualized for $n=6$ as neighborhoods of the axes formed by the dashed lines in the left graphic of Figure \ref{sixbuild}.

\begin{proposition}
\label{saddle} 
The extended minimal surface of Proposition \ref{saddlesymm} has the following properties:

\begin{enumerate}[(i)]
    \item The extended surface contains $n$ line segments orthogonal to $\mathbb{C}$ of length $16E/n$. These segments pass through the $n$ nodes of $f_{\pi/2}$, extending from $l_S=-4E/n$ to $l_S = 12E/n$.

    \item The intersection of $X_{\pi/2}(\overline{\mathbb{D}})$ with $\mathbb{C}$ is a set of asymptotic curves that are segments in $X_{\pi/2}(\overline{\mathbb{D}})$ and that pass through the origin, and a pair of nodes of $f_{\pi/2}(\overline{\mathbb{D}})$. The extended surface also intersects the plane $l_S=8E/n$ in $n/2$ segments that are asymptotic curves, that when projected to $\mathbb{C}$ coincide with the asymptotic curves already described.

    \item Between the tangent planes $\mathbb{C}$ and $l_S=8E/n$, there are open circular cylinders with axes on $l_S$ that do not intersect the extended surface. Let $d_{mn}= \left|f_{\pi/2}\left(e^{i\pi/(2n)}\right)\right|$, the magnitude of a mid-nodal point, and let $d_0 < d_{mn}$ be positive. There exists $r_0\in(0,1)$ so that $\left|f_{\pi/2}\left(r_0e^{i\pi/(2n)}\right)\right|=d_0$, and we let 
    $h_0 = \frac4n\left(r_0^{n/2}H_2(-r_0^n)\right)$. Then the open circular cylinder with radius $d_0$ and axis formed by the interval $(h_0,8E/n-h_0)$ on $l_S$ is disjoint from the extended surface. This cylinder is maximal in that if the axis or radius of this cylinder is extended, then the enlarged open cylinder intersects the extended surface.

    \item  Consider $n/2$ rays emanating from $l_S$ in the plane $l_S = 4E/n$ which, when projected to $\mathbb{C}$, are rays emanating from the origin passing through the mid-nodal points $f_{\pi/2}(e^{i(2k+1/2)\pi/n})$ where we take $k$ to be any $n/2$ successive odd integers. Then each of these rays forms the axis of an open cylindrical neighborhood that does not intersect the extended surface. One such cylindrical neighborhood is obtained if the radius is $d_c\sin(\pi/n)$, where $d_c=\min\{d_0,4E/n-h_0\}$, where $0<d_0<d_{mn}$.  

    \item The extended minimal surface has a tangent plane $l_S=8E/n$ at the point where it meets the $l_S$ axis that is parallel to $\mathbb{C}$, and the plane $\mathbb{C}$ is also a tangent plane to the extended surface, at $0$. These are the only tangent planes of the extended surface that are parallel to $\mathbb{C}$.

\end{enumerate}
\end{proposition}

\begin{figure}[h]
\parbox{6cm}{
\includegraphics[width=6cm]
{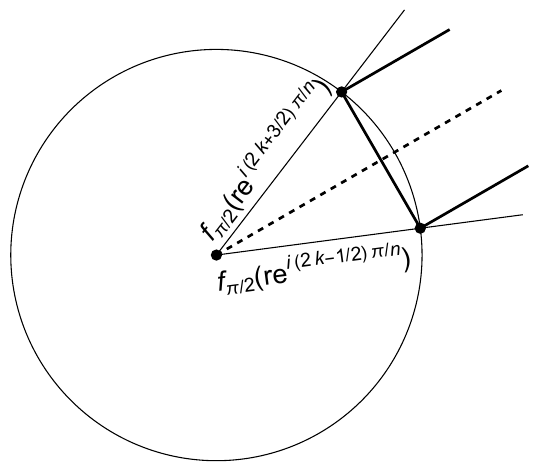}
} 
\qquad\begin{minipage}{4cm}
\includegraphics[width=4cm]{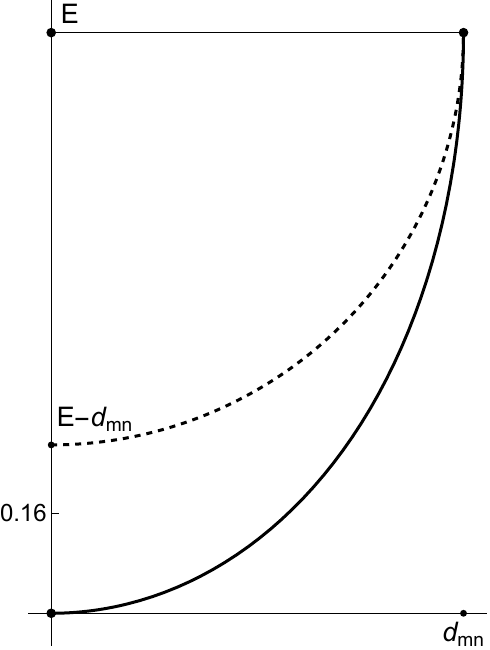}
\end{minipage}
\caption{Projection from the plane $l_S=4E/n$ to $\mathbb{C}$ of the ray $l_0$ of Proposition \ref{saddle} (iv) (dashed ray), together with a circle of radius $d_c$ and portions of the rays $f_{\pi/2}(re^{i(2k-1/2)\pi/n})$ and $f_{\pi/2}(re^{i((2k+1)-1/2)\pi/n})=f_{\pi/2}(re^{i(2k+3/2)\pi/n})$ for $0\le r\le1$. The height function is negative for the portion of $X_{\pi/2}(\overline{\mathbb{D}})$ that projects to 
$\mathbb{C}$ within the sector subtending $2\pi/n$. For $n=4$ the right graphic shows a portion of the bi-infinite cylinder (dashed line) where it intersects the plane in which $X_{\pi/2}(r e^{i\pi/8})$ lies, along with the curve $X_{\pi/2}(r e^{i\pi/8})$ for $0\le r\le1$ in the proof of Corollary \ref{tunnel4}.}%
\label{geom}%
\end{figure}

\begin{proof} For (i), Theorem \ref{cornersPi2} (ii) shows $X_{\pi/2}(\overline{\mathbb{D}})$ contains segments that extend from height $-\frac{2\sqrt2}{n}h_2(1)$ to $\frac{2\sqrt2}{n}h_2(1)$, or equivalently from the plane $l_S=-4E/n$ to $l_S=4E/n$. Because the extended surface can be viewed as a reflection in the plane $l_S=4E/n$ these segments extend to have length $16E/n$ in the extended surface.
For (ii), Theorem \ref{symmIn} (ii) a) shows that the surface $X_{\pi/2}(\overline{\mathbb{D}})$ has $n/2$ asymptotic line segments in $\mathbb{C}$ that pass through the origin and pairs of nodes of $f_{\pi/2}$ collinear with $0$. Upon reflection in the plane $l_S=4E/n$, these asymptotic line segments are present in the reflected surface in the plane $l_S=8E/n$, and project to $\mathbb{C}$ as described in the statement. 
For (iii), for a given $d_0$ as described, the monotonicity of 
$|f_{\pi/2}(re^{i\pi/(2n)})|$ of Proposition \ref{fconvex} shows we can choose $r_0$ so that $|f_{\pi/2}(r_0e^{i\pi/(2n)})| = d_0$. 
By Proposition \ref{fmin} $d_0$ is the minimum magnitude of $f_{\pi/2}(r_0e^{it})$, so we conclude for all $t$ that $|f_{\pi/2}(r_0e^{it})|\ge d_0$.
By Proposition \ref{MaxHeight}, the height function values of $X_{\pi/2}(r_0e^{it})$ are maximized with value $h_0$ at $t=\pi/(2n)$ which by the height function of Definition \ref{MSparam} and equation (\ref{spokesh2}) evaluates to the stated expression. Moreover since the maximum height of the surface is $4E/n$ on the boundary, we have $h_0 < 4E/n$.
By the maximum principle, the height function of 
$X_{\pi/2}(z)$ is strictly bounded above by $h_0$ for $z\in B(0,r_0)$, and consequently, the reflection of $X_{\pi/2}(z)$ in the plane $l_S=4E/n$ has height function bounded strictly below by $8E/n-h_0$. 
Now consider the open cylinder with axis and radius as described in the theorem, and let $(x',y',z')$ be in its interior, so we have the strict inequalities $h_0 < z'<8E/n-h_0$ and $|x'+iy'| < d_0$. Since $x'+iy'$ is in the interior of the closed curve $f_{\pi/2}(r_0e^{it})$, we can find $z_0$ such that $f_{\pi/2}(z_0)=x'+iy'$ and $|z_0|<r_0$. The height function of $X_{\pi/2}(z_0)$ is less than $z'$ and the height function for the reflection of $X_{\pi/2}(z_0)$ is greater than $z'$, so $(x',y',z')$ cannot belong to the extended surface. The cylinder boundary intersects the surface on $X_{\pi/2}(re^{i(2k+1/2)\pi/n})$ when $k$ is even, so neither the radius nor axis of the cylinder can be extended.
To prove (iv) we consider the rays emanating from $l_S$ in the plane $l_S=4E/n$, with projection to $\mathbb{C}$ that is the ray emanating from $0$ containing the segment $f_{\pi/2}(re^{i(2k+1/2)\pi/n}))$ for $0\le r\le1$. We also specify that $k$ is odd and denote such a ray by $l_0$. 
By Proposition \ref{MaxHeight}, the height function of $X_{\pi/2}(z)$ is negative for $z$ in the sector of $\overline{\mathbb{D}}$ with $0\le r\le1$ and $t\in((2k-1/2)\pi/n,(2k+3/2)\pi/n)$ for odd values of $k$. The image of this sector under $f_{\pi/2}$ is contained in the sector bounded by the rays containing the segments $f_{\pi/2}(re^{i(2k-1/2)\pi/n})$ and 
$f_{\pi/2}(re^{i(2k+3/2)\pi/n})=f_{\pi/2}(re^{i((2k+1)-1/2)\pi/n})$ for $0\le r\le1$.
Proposition \ref{midnodalsize} (ii) shows that $f_{\pi/2}(re^{i(2k-1/2)\pi/n})$ and 
$f_{\pi/2}(re^{i((2k+1)-1/2)\pi/n})$ for $0\le r\le1$ are segments that include $0$. We consider the sector with sides containing these two segments, which by Proposition \ref{midnodalsize} (ii) subtends an angle of $2\pi/n$ at the origin, and is bisected by the ray containing the segment $f_{\pi/2}(re^{i(2k+1/2)\pi/n})$, which is the projection of $l_0$ to $\mathbb{C}$.
The circle centered on $0$ of radius $d_c$ intersects the boundary of the sector in two points that define a chord of the circle that meets the bisector of the sector at distance $d_c \cos(\pi/n)$ from $0$. An unbounded rectangle with base formed by this chord has width $2d_c \sin(\pi/n)$, and is contained within the sector where the height function is negative in the sense that points $X_{\pi/2}(\overline{\mathbb{D}})$ that project to $\mathbb{C}$ within this sector have negative third coordinate. Note that the rectangle is on the side of the chord that does not include $0$, as illustrated in the left graphic of Figure \ref{geom} . 
The ray $l_0$ in the plane $l_S=4E/n$ does not meet the graph $X_{\pi/2}(\overline{\mathbb{D}})$. 
We define the semi-infinite open cylinder with the ray $l_0$ as its axis and with radius $d_c \sin(\pi/n)$, which lies above $\mathbb{C}$. The open ball $B((0,0,4E/n),d_c)$ of radius $d_c$ and centered on $(0,0,4E/n)$, is contained in another cylinder, with axis on $l_S$ described in part (iii), which is disjoint from the extended surface, so the same is true of its subset $B((0,0,4E/n),d_c)$. Thus the portion of the semi-infinite cylinder that intersects $B((0,0,4E/n),d_c)$ is also disjoint from the extended surface. 
It is readily seen that the portion of the semi-infinite cylinder contained in $B((0,0,4E/n),d_c)$ includes the cylinder with axis restricted to be of length $d_c\cos(\pi/n)$. Let $(x',y',z')$ belong to the semi-infinite cylinder but lie outside $B((0,0,4E/n),d_c)$. Then the projection of $(x',y',z')$ to the axis $l_0$ must lie further along $l_0$ than $d_c\cos(\pi/n)$. The projection $x'+iy'$ of $(x',y',z')$ therefore lies in the rectangle just described. Let $z_0\in \overline{\mathbb{D}}$ with 
$f_{\pi/2}(z_0)=x'+iy'$. Then $X_{\pi/2}(z_0)$ has a negative third coordinate, while $z'>0$. Thus the point $(x',y',z')\notin X_{\pi/2}(\overline{\mathbb{D}})$.
To prove (v), consider $z \neq 0$. By Proposition \ref{MaxHeight} the height function is strictly monotonic on the curve $|z|e^{it}$, so the tangent vector to $X_{\pi/2}$ at $z$
does not lie in $\mathbb{C}$. Thus $0$ is the only point on $X_{\pi/2}(\overline{\mathbb{D}})$ where the tangent plane is parallel to $\mathbb{C}$. Considering that the extended surface can be obtained using reflection of $X_{\pi/2}(\overline{\mathbb{D}})$, the extended surface has just one additional point with a tangent plane parallel to $\mathbb{C}$, which is the point $l_S=4E/n$.  

\end{proof}

\noindent The proof of Proposition \ref{saddlemany} (iv) required the cylinder described there to have a radius less than $d_{mn}$. However when $n=4$ (and only for $n=4$) we have $d_{mn} <4E/n$, and open cylindrical neighborhoods with axes formed by the rays in Proposition \ref{saddlemanyS} (iv) with radius $d_{mn}$ remain disjoint from the extended surface. 

\begin{corollary}
\label{tunnel4} 
When $n=4$, the mid-nodal points of $f_{\pi/2}$ of the form $f_{\pi/2}(e^{i(2k+1/2)\pi/n})$ where $k$ is odd are $f_{\pi/2}(e^{\pm i5\pi/8})$. The extended minimal surface of Proposition \ref{saddle} has $2$ rays emanating from $l_S$ in the plane $l_S = E$ that project to pass through these mid-nodal points, that form a single axis with an open cylindrical neighborhood of radius $d_{mn}$ that remains disjoint from the extended minimal surface. Moreover, $d_{mn}$ is maximal and if this radius is enlarged then the corresponding cylinder is not disjoint from the extended surface.
\end{corollary}
\begin{proof}
We obtain the mid-nodal points described by choosing $k=\pm 1$ in Proposition \ref{saddlemanyS} (iv), for $n=4$. Consider the curve $X_{\pi/2}(re^{i\pi/8})$
which by Theorem \ref{symmIn} (ii) b) lies in a plane orthogonal to $\mathbb{C}$, for which the first two coordinates are the real and imaginary parts of
$f_{\pi/2}(re^{i\pi/8})=e^{i3\pi/8}
\left(rH_4(-r^{8})-\frac13r^3G_4(-r^{8})\right)$ as calculated in the proof of Proposition \ref{fconvex}. 
The height function of $X_{\pi/2}(re^{i\pi/8})$ is 
$\operatorname{Im}e^{i\pi/4}h_2(e^{i\pi/4}r^2)=r^2H_2(-r^8)$. The cylinder described in the corollary statement has circular cross section in the plane of reflectional symmetry containing the curve $X_{\pi/2}(re^{i\pi/8})$, centered on the point $l_S=E$ and of radius 
$d_{mn}=H_4(-1)-\frac13G_4(-1)$. The cross section of the cylinder is indicated by the dashed circle in the right graphic of Figure \ref{geom}, where it is shown together with the image of $X_{\pi/2}(re^{i\pi/8})$ for $0\le r \le 1$. Within the plane in which it lies, the latter curve has coordinates 
$\left(\left(rH_4(-r^{8})-\frac13r^3G_4(-r^{8})\right),r^2H_2(-r^8)\right)$, and when $r=1$, $X_{\pi/2}(re^{i\pi/8})$ meets the circle since its height becomes $H_2(-1)=E$. The derivative of the curve is easily calculated to be
$(\frac{1-r^2}{\sqrt{1+r^8}},\frac{2r}{\sqrt{1+r^8}})$, so for $0\le r \le 1$ the graph of the curve increases from $(0,0)$ to $(d_{mn},E)$. Moreover the curvature is easily calculated as $\frac{-8r(1-r^6)}{(1+r^2)\sqrt{1+r^8}}$, and this is a decreasing function. Thus on the interval 
$0\le r \le 1$ the curvature decreases from $2$ to $1/\sqrt2$. The circle has radius $d_{mn}$, and this is easily computed using the alternating series test and the series expansion for the positive term series $H_4(r)-1/3G_4(r)$. The terms of this series $a_m-b_m>0$ since $a_m$ and $b_m$ are defined as in the proof of Lemma \ref{tc}, and for any $n$ these coefficients are clearly positive. Thus for $n=4$ the alternating series test applies and the first term shows that for $n=4$, $d_{mn}<2/3$ so $1/d_{mn} > 3/2$. The curvature of the
$X_{\pi/2}(re^{i\pi/8})$ is less than $3/2$ when $r=0.4$ so $X_{\pi/2}(re^{i\pi/8})$ has curvature less than $1/d_{mn}$ for $0.4\le r \le 1$, and so the curve $X_{\pi/2}(re^{i\pi/8})$ lies below the circle for these values of $r$. We also note that the height function $r^2H_2(-r^8)$ is an alternating series, since the coefficients of $H_2$ are positive, so by the alternating series test its value at $r=0.4$ is less than the first term expansion of $0.16$. The minimum height value of the circle is $E-d_{mn}>E-2/3\approx 0.260$. Thus the height function $r^2H_2(-r^8)$ lies below the circle for all $r$ within $0\le r \le 1$.
Let $(x',y',z')$ be in the interior of the cylinder described in the corollary statement, and we first consider the case that $z'\le E$.
We also suppose that $(x'+iy') \in f_{\pi/2}(\overline{\mathbb{D}})$ since otherwise it is immediate that $(x',y',z')$ is not in the graph $X_{\pi/2}(\overline{\mathbb{D}})$. Then 
$f_{\pi/2}(r_0e^{it_0}) =x'+iy'$ for some $r_0$ and $t_0$ where $r_0\in(-1,1)$.  First suppose that $t_0\neq \pm \pi/8$, so $(x',y',z')$ is not on the curve $X_{\pi/2}(re^{i\pi/8})$ described above. 
By Proposition \ref{fmin} we have 
$|f_{\pi/2}(r_0e^{i\pi/8})|\le |f_{\pi/2}(r_0 e^{it_0})|=|x'+iy'|$, so the point
$(\operatorname{Re}(f_{\pi/2}(r_0e^{i\pi/8})),\operatorname{Im}(f_{\pi/2}(r_0e^{i\pi/8})),z')$ is also in the interior of the cylinder, and this point lies ``above" the graph 
$X_{\pi/2}(\overline{\mathbb{D}})$ by the first part of this proof. By Proposition \ref{MaxHeight} the height function of $X_{\pi/2}$ is less at  $r_0e^{it_0}$ than at  $r_0e^{i\pi/8}$, so $(x',y',z')$ is also ``above" the graph 
$X_{\pi/2}(\overline{\mathbb{D}})$. 
If $z'>E$ then the argument above shows that the point $(x',y',E-z')$ is above $X_{\pi/2}(\overline{\mathbb{D}})$. Thus its reflection $(x',y',z')$ in the plane $l_S=E$ is ``below" the reflection of $X_{\pi/2}(\overline{\mathbb{D}})$ in that same plane, that defines the extended surface.  
Finally suppose $t_0 = \pm\pi/8$, so $f_{\pi/2}(r_0e^{i\pi/8}) =x'+iy'$ for some $r_0\in(-1,1)$. We proved that $z'$ is above the surface if $r_0\ge0$ in the first part of the proof. If $r_0 < 0$ then the result follows by reflectional symmetry of the cylinder and the surface in the plane orthogonal to $\mathbb{C}$ that passes through the axis of the cylinder. Thus the cylinder described in the corollary is disjoint from the extended surface, and clearly the radius cannot be enlarged.
\end{proof}


\subsection{Saddle towers}
\label{saddletowers}
\begin{figure}[h]
\centering\parbox{4cm}{
\includegraphics[width=4.9cm]{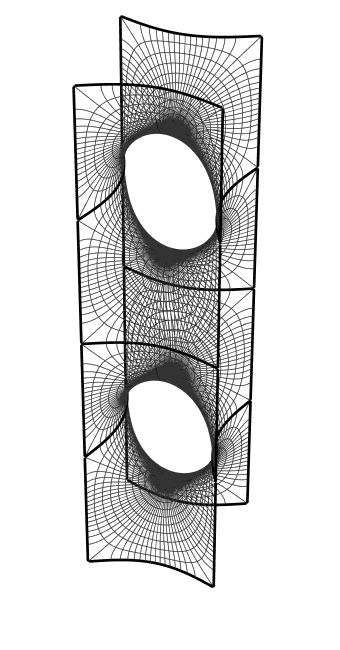}
} \qquad\begin{minipage}{4cm}
\includegraphics[width=5.6cm]{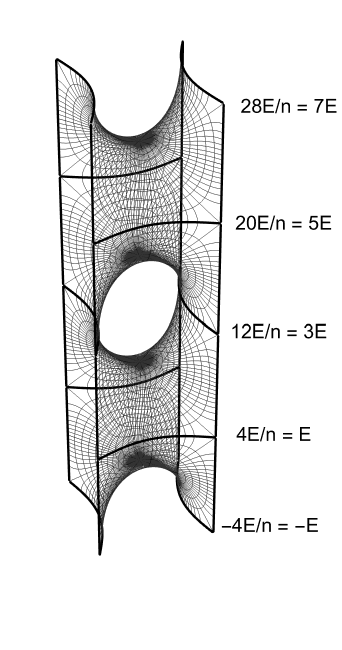}
\end{minipage}
\caption{Two views of the saddle tower $S$ for $n=4$. The portions shown each include four copies of $X_{\pi/2}(\overline{\mathbb{D}})$, obtained by screw motions along the axis $l_S$. Each void between flat saddle points includes $n/2=2$ two opposing opening rays, that pair into a single bi-infinite axis. One such opening is seen in the right graphic where opening rays lie in the plane $l_S=12E/n = 3E$, and two such openings appear in the left graphic, where the opening rays lie in the planes $l_S=4E/n = E$ and $l_S=20E/n = 5E$. By Theorem \ref{saddlesymm} (i), planes $l_S=8E(m+1/2)/n=2Em+1$ are planes of reflectional symmetry, and opening rays in neighboring reflection planes are orthogonal (for $n=4$)`, when projected to $\mathbb{C}$. 
}
\label{TwoTower}%
\end{figure}

 In view of completing the minimal surface $X_{\pi/2}(\overline{\mathbb{D}})$, we can repeat the process of applying the first symmetry principle in appropriate planes parallel to $\mathbb{C}$. In addition to reflection in $l_S = 4E/n$ already described in Proposition \ref{saddlesymm} (i), we apply the first symmetry principle to $X_{\pi/2}(\overline{\mathbb{D}})$ through reflection in the plane $l_S = -4E/n$, by extending the reasoning in Corollary \ref{reffy}. Reflection in $l_S = -4E/n$ results in $R_\mathbb{C}(X_{\pi/2}(\overline{\mathbb{D}}))$ translated along $l_S$ by $-8E/n$. Subsequent reflection of the translates of $R_\mathbb{C}(X_{\pi/2}(\overline{\mathbb{D}}))$ where they meet the planes $l_S = \pm12E/n$ result in further translates of $X_{\pi/2}(\overline{\mathbb{D}})$. The copies of $X_{\pi/2}(\overline{\mathbb{D}})$ resulting from reflection of the copies of $R_\mathbb{C}(X_{\pi/2}(\overline{\mathbb{D}}))$ in the planes $l_S = \pm12E/n$ are therefore translates of $X_{\pi/2}(\overline{\mathbb{D}})$ along $l_S$ by $\pm16E/n$. Continuing in this manner and reflecting translates of either $X_{\pi/2}(\overline{\mathbb{D}})$ or $R_\mathbb{C}(X_{\pi/2}(\overline{\mathbb{D}}))$ where they meet the planes $l_S=8E(m+1/2)/n$ for all integers $m$, we obtain a sequence of translated copies of $X_{\pi/2}(\overline{\mathbb{D}})$ and of its reflection $R_\mathbb{C}(X_{\pi/2}(\overline{\mathbb{D}}))$, alternating along the axis $l_S$. An example of a portion of this bi-infinite sequence formed from $X_{\pi/2}(\overline{\mathbb{D}})$ is illustrated in Figure \ref{TwoTower}, for $n=4$.  
\noindent By Proposition \ref{saddlesymm}, the particular screw motion described there applied to $X_{\pi/2}(\overline{\mathbb{D}})$ can be used interchangeably with reflection in $l_S=4E/n$ to extend the surface. We now define and denote by $S$ the sequence of copies of $X_{\pi/2}(\overline{\mathbb{D}})$ and $R_\mathbb{C}(X_{\pi/2}(\overline{\mathbb{D}}))$ just described, but where the applications of the first symmetry principle are achieved using screw motions. 
  

\begin{definition}
\label{saddleto}
    Let $n\ge 4$ be an even integer. Let $l_S$ be the axis orthogonal to the complex plane that passes through $0$, oriented so when we take the real and imaginary axes together with $l_S$ as a third coordinate, we obtain a right handed system, and let $E=2\Gamma(5/4)^2/\sqrt\pi$. Let $S$ the saddle tower surface that is the connected sum of the surface $X_{\pi/2}(\overline{\mathbb{D}})$ and iterated applications of screw motions applied to $X_{\pi/2}(\overline{\mathbb{D}})$ where the screw motions consist of rotation by $2\pi/n$ about $l_S$, and translation along $l_S$ by $8E/n$, or the inverse screw motion rotation by $2\pi/n$ about $l_S$, and translation along $l_S$ by $-8E/n$. 
\end{definition}

\noindent Just as a second reflection in neighboring planes parallel to $\mathbb{C}$ results in a translation along $l_S$, the application of two successive screw motions of Proposition \ref{saddlesymm} to $X_{\pi/2}(\overline{\mathbb{D}})$ results in a translation. Specifically, two applications of the screw motion to $X_{\pi/2}(\overline{\mathbb{D}})$ results in a translation of $16E/n$ and a rotation of $4\pi/n$ about $l_S$. But by Proposition \ref{symm0}, rotation of $4\pi/n$ is a symmetry of $X_{\pi/2}(\overline{\mathbb{D}})$, so the second screw motion results in a translation of $X_{\pi/2}(\overline{\mathbb{D}})$ by $16E/n$. Thus the saddle tower in Definition \ref{saddleto} can be viewed as a bi-infinite alternating sequence of transformed copies of $X_{\pi/2}(\overline{\mathbb{D}})$ that meet in the planes $l_S=8E(m+1/2)/n$, where neighboring copies of $X_{\pi/2}(\overline{\mathbb{D}})$ are rotated from one another by $2\pi/n$ radians around $l_S$. 



The saddle tower in Definition \ref{saddleto} is unbounded, and includes all of the same symmetries listed in Proposition \ref{saddlesymm} - beyond the obvious translations and screw motions the asymptotic lines in  $X_{\pi/2}(\overline{\mathbb{D}})$, and in its image under screw motions and translations, become axes of rotational symmetry by $\pi$ radians. Additionally there are always inversion centers. 
Before describing these symmetries, we first define two further qualities of the saddle tower, in relation to the points on $S$ at which the tangent plane is parallel to $\mathbb{C}$, and to $n/2$ rays, also in planes parallel to $\mathbb{C}$, but that are disjoint from $S$. 

\begin{definition}
\label{opening}
    Let $n\ge4$ be an even integer and the saddle tower $S$ and the axis $l_S$ be defined as in Definition \ref{saddleto}. Let $E=2\Gamma(5/4)^2/\sqrt\pi$. A point on $S$ where the tangent plane is parallel to $\mathbb{C}$ is a {\bf flat saddle point}. In each plane $l_S=8E/n(2m+1/2)$ for $m\in\mathbb{Z}$, we define the 
    {\bf opening rays} to be the $n/2$ rays in this plane emanating from $l_S$ for which the projection onto the complex plane is a ray emanating from $0$ and passing through the mid-nodal points $f_{\pi/2}(e^{i(2k+1/2)\pi/n)})$, where $k$ is restricted to have the opposite parity to $m$.
\end{definition}

\noindent By Proposition \ref{saddle} (v), the extended surface and hence $S$ has flat saddle points at $0$ and the point $l_S=8E/n$. We show in Proposition \ref{saddlemany} (ii) that the tangent planes parallel to $\mathbb{C}$ are $l_S=8Em/n$ for integers $m$. Two flat saddle points are apparent in the right graphic of Figure \ref{sixbuild}.  In Figure \ref{TwoTower} we see four flat saddle points at $l_S=2Em$ for $m=0,1,2$ and $3$ in the portion of the saddle tower illustrated. 

The $n/2$ rays opening rays in the complement of the extended surface described in Proposition \ref{saddle} (iv) are shown in Figure \ref{sixbuild}. The plane $l_S=4E/n$ in which these rays lie is also parallel to $\mathbb{C}$, and is midway between the tangent planes of the flat saddle points at $l_S=0$ and $l_S=8E/n$. Proposition \ref{saddle} (iv) additionally states that the opening rays have cylindrical neighborhoods, which also remain disjoint from the extended surface. For example, in Figure \ref{sixbuild} for $n=6$ in the plane $l_S = 4E/n$ in which the three opening rays lie, cylindrical neighborhoods around the three rays can be visualized that do not intersect the extended surface shown in the right graphic; each ray together with a cylindrical neighborhood passes through one of the three ``openings" formed by the reflected surfaces. Figure \ref{sixbuild} also illustrates opening rays aligned with three of the mid-nodal points.  By Proposition \ref{saddlemany} (iii) b) the planes $l_S=8(2Em+1/2)/n$ that lie midway between the tangent planes $l_S=8Em/n$ and $l_S=8E(m+1)/n$ each contain $n/2$ opening rays, and the opening rays in the plane when $m$ is incremented to $m+1$ have arguments (when projected to $\mathbb{C}$) changed by $2\pi/n$ radians. The extended surface in Figure \ref{sixbuild}, if extended further to a saddle tower, would also have opening rays in the plane $l_S = -4E/n$, corresponding to $m=0$. These opening rays can be visualized in the left graphic oriented so that their projections to $\mathbb{C}$ would pass through the three mid-nodal points not already aligned with the opening rays indicated in left graphic. 
In Figure \ref{TwoTower} we see four flat saddle points, at $l_S=2Em$ for $m=0,1,2$ and $3$. There are two opening rays in each plane $l_S=E(2m+1)$ which, because $n/2$ is even, combine into one bi-infinite axis. For planes corresponding to successive values of $m$, the orientations of the set of opening rays is rotated by $\pi/2$. The cylindrical neighborhoods that remain disjoint from $S$ are seen in the planes $l_S=E$, $l_S=3E$ and $l_S=5E$. In Proposition \ref{saddlemanyS} we describe the symmetries of the saddle towers. 

\begin{proposition}
\label{saddlemanyS} 
Let $n$ be even with $n \ge 4$. Let $l_S$ be the axis through $0$ orthogonal to $\mathbb{C}$, directed so that the real and imaginary axes together with $l_S$ as a third coordinate form a right handed system. Let $S$ be the saddle tower surface defined in Definition \ref{saddleto} and let $E=2\Gamma(5/4)^2/\sqrt\pi$. Then $S$ is an embedded connected minimal surface and has the following eight symmetries:
\begin{enumerate}[(i)]
    \item the symmetry of Proposition \ref{saddlesymm} (i): reflection in the plane $l_S = 4E/n$  as well as planes $l_S=8E(m+1/2)/n$ for $m\in\mathbb{Z}$
    \item the symmetry of Proposition \ref{saddlesymm} (ii): rotational symmetry around the axis $l_S$ of $4\pi/n$ radians
    \item the symmetry of Proposition \ref{saddlesymm} (iii):
    reflectional symmetry in a plane orthogonal to $\mathbb{C}$ and passing through a line containing two mid-nodal points of $f_{\pi/2}$ collinear with $0$
    \item rotational symmetry described in Remark \ref{symmX} where the lines of rotational symmetry are any line containing an opening ray in the plane
    $l_S=8E(m+1/2)/n$, or any line orthogonal to an opening ray in the plane $l_S=8E(m+1/2)/n$ that meets the opening ray on the axis $l_S$
    \item inversion symmetry described in Remark \ref{symmX} where the inversion point is any flat saddle point when $n/2$ is odd, and any point $l_S=8E(m+1/2)/n$ on the axis $l_S$ for $m\in\mathbb{Z}$ when $n/2$ is even
    \item translational symmetry of $16Em/n$ along the axis $l_S$ for $m\in\mathbb{Z}$, where $16E/n$ is the fundamental period
    \item screw motion consisting of rotation by $2\pi/n$ about the axis $l_S$ and translation by $8E/n$ along $l_S$
    \item rotational symmetry by $\pi$ around a line containing an asymptotic curve in $S$. There are $n/2$ such lines lie in each plane $l_S=8Em/n$, for $m\in\mathbb{Z}$
    \end{enumerate}
\end{proposition}
\begin{proof}
 In Proposition \ref{saddlesymm} we showed that extension of the  minimal surface $X_{\pi/2}(\overline{\mathbb{D}})$ using the screw motion described in Definition \ref{saddleto} results in a connected minimal surface. As successive screw motions are applied, the enlarged surface remains connected, due to the same argument. The minimal surface $X_{\pi/2}(\overline{\mathbb{D}})$ projects to $l_S$ in the interval $[-4E/n,4E/n]$ and is embedded, since it is a graph. The screw motions in Definition \ref{saddleto} that define $S$ involve translations of multiples of $\pm8E/n$, so the surface $S$ consists of transformed copies of $X_{\pi/2}(\overline{\mathbb{D}})$ each of which lies between planes of the form $l_S= 8E(m+1/2)/n$, for successive integers $m$. Each portion of $S$ bounded by the neighboring planes is an embedded minimal surface and therefore $S$ is embedded. By the discussion before Definition \ref{saddleto}, we can consider the transformed copies of $X_{\pi/2}(\overline{\mathbb{D}})$ on either side of the plane $l_S= 8E(m+1/2)/n$ to be reflections of one another, and so the first symmetry principle shows that the portions of $S$ intersecting these planes also forms a minimal surface. 
Moreover each plane $l_S= 8E(m+1/2)/n$ is a plane of reflectional symmetry for $S$, due to the alternating copies of $X_{\pi/2}(\overline{\mathbb{D}})$ and $R_\mathbb{C}(X_{\pi/2}(\overline{\mathbb{D}}))$ that comprise $S$. Thus we have proved that $S$ is an embedded minimal surface, as well as symmetry (i).
For the symmetry (ii), we already noted that by Proposition \ref{saddlesymm}, rotation of $4\pi/n$ around the axis $l_S$ is a symmetry of the extended surface. This rotation is also a symmetry of each translate of the extended surface along $l_S$, so by the definition of $S$, this rotation is a symmetry of $S$. 
For symmetry (iii), each plane of Proposition \ref{saddlesymm} (iii) is a reflection plane for each translate of the extended surface along $l_S$ by $16E/n$, since this translation is a symmetry of the reflection plane. Thus the planes described in Proposition \ref{saddlesymm} (iii) are also planes of reflectional symmetry for $S$.
Just as described in Remark \ref{symmX}, but now for a plane    $l_S=8E(m+1/2)/n$ for $m\in\mathbb{Z}$, rotational by $\pi$ around a line containing an opening ray in $l_S=8E(m+1/2)/n$ can be viewed as reflection in the plane orthogonal to $\mathbb{C}$ containing the opening ray (symmetry (iii)), followed by reflection in the plane $l_S=8E(m+1/2)/n$ of (i). Note that the projection of the line containing the opening ray to $\mathbb{C}$ passes through $0$ and two opposite mid-nodal points.
For symmetry (v), if $n/2$ is odd then reflection in $\mathbb{C}$ is not a symmetry of $S$, since it results in a rotation by $2\pi/n$ about the axis $l_S$, and similarly rotation by $\pi$ is not a symmetry since $\pi$ is not a multiple of $4\pi/n$, and it also results in a rotation of $2\pi/n$. Together the two transformations form a rotation by $4\pi/n$ and so inversion in $0$ is a symmetry. Similarly, inversion in the point $l_S=8E(m+1/2)/n$ is obtained from reflection in the plane $l_S=8E(m+1/2)/n$ and a rotation by $\pi$ about the axis $l_S$, which together combine to be a symmetry of $S$. If $n/2$ is even, then inversion in the point $l_S=8Em/n$ is obtained from reflection in the plane $l_S=8Em/n$ and a rotation by $\pi$ about the axis $l_S$, both of which are symmetries for $S$. 
The translations and screw motions described in (vi) and (vii) of the proposition statement respectively are clearly symmetries of $S$ from the definition of $S$ and the discussion before Definition \ref{saddleto}. Thus $16E/n$ is a period for $S$. To see it is the fundamental period, by part (i) a period must be a multiple of the minimum distance between two reflection planes, which is $8E/n$. However $8E/n$ is not a period because translation of $X_{\pi/2}(\overline{\mathbb{D}})$ by $8E/n$ results in 
$R_\mathbb{C}(X_{\pi/2}(\overline{\mathbb{D}}))$, which is not equal to $X_{\pi/2}(\overline{\mathbb{D}})$.
For (viii), rotation about a line containing an asymptotic curve was proved to be a symmetry for $X_{\pi/2}(\overline{\mathbb{D}})$ in Theorem \ref{symmIn} (ii) a), which identifies these axes in $\mathbb{C}$ passing through $0$ and a pair of opposite nodes. Such lines are not axes of rotational symmetry of the extended surface described in Proposition \ref{saddlemanyS}, but the transformation is a symmetry of $S$. To see this, first note that the axis passing through two opposite nodes of $X_{\pi/2}(\overline{\mathbb{D}})$ also passes through two opposite nodes of $R_{\mathbb{C}}(X_{\pi/2}(\overline{\mathbb{D}}))$, since rotation by $2\pi/n$ maps the nodes of $X_{\pi/2}(\overline{\mathbb{D}})$ to nodes of $R_{\mathbb{C}}(X_{\pi/2}(\overline{\mathbb{D}}))$, so rotation about the axis is also a symmetry of $R_{\mathbb{C}}(X_{\pi/2}(\overline{\mathbb{D}}))$.
Now consider any line containing an asymptotic curve of $S$, which lies in a plane $l_S=8Em/n$ for some $m\in\mathbb{Z}$. If $m$ is even then the line is in a translated copy of $X_{\pi/2}(\overline{\mathbb{D}})$. 
Since $S$ consists alternate copies of of translations of 
$X_{\pi/2}(\overline{\mathbb{D}})$ and $R_{\mathbb{C}}(X_{\pi/2}(\overline{\mathbb{D}}))$, we need only check that under the rotation around the axis, the flat saddle point in each other each copy of $X_{\pi/2}(\overline{\mathbb{D}})$ transforms to a plane $l_S=8Em'/n$ where $m'$ is even, and each copy of $R_{\mathbb{C}}(X_{\pi/2}(\overline{\mathbb{D}}))$ in $S$ transforms so that its flat saddle point is in a plane $l_S=8Em'/n$ where $m'$ is odd. This is clearly the case because each copy of $X_{\pi/2}(\overline{\mathbb{D}})$ has flat saddle point in $l_S=8Em_e/n$ where $m_e$ is even, and after rotation around the chosen asymptotic curve it is translated by $-16Em/n$, and so lies in the plane $l_S=(8m_e-16m)E/n$, and $m_e-2m$ is even. Similarly  each copy of $R_{\mathbb{C}}(X_{\pi/2}(\overline{\mathbb{D}}))$ has flat saddle point in $l_S=8Em_o/n$ where $m_o$ is odd, so transforms so that its flat saddle point is in the plane $l_S=(8m_o-16m)E/n$, and $m_o-2m$ is odd. A similar argument applies when the line of rotational symmetry lies in a plane $l_S=8Em/n$ for some odd $m$, and so passes through a flat saddle point in a copy of $R_{\mathbb{C}}(X_{\pi/2}(\overline{\mathbb{D}}))$.
\end{proof}

\noindent The following corollary is relevant for describing glide plane symmetries of $M$. 

\begin{corollary}
    \label{symmglide} The plane orthogonal to $\mathbb{C}$ and passing through a pair of opposite mid-nodal points of the projection of $S$ to the $U$-$V$ plane is a symmetry of $S$. The plane orthogonal to $\mathbb{C}$ and passing through an asymptotic curve of $S$ is a glide plane for $S$.
\end{corollary}

\begin{proposition}
\label{saddlemany} Let $n\ge4$ be an even integer and the saddle tower $S$ and the axis $l_S$ be defined as in Definition \ref{saddleto}. Let $E=2\Gamma(5/4)^2/\sqrt\pi$. Then $S$ has the following properties:
\begin{enumerate}[(i)] 
    \item The surface $S$ includes bi-infinite lines orthogonal to the complex plane and passing through each of the $n$ distinct nodes $f_{\pi/2}(e^{i(2k-1/2)\pi/n})$ of the projection $f_{\pi/2}$ of $X_{\pi/2}$ onto $\mathbb{C}$, where $k$ is a sequence of $n$ consecutive integers
    
    \item The planes $l_S=8Em/n$ are the tangent planes to $S$ that are parallel to $\mathbb{C}$, and the flat saddle points of $S$ are the points $l_S=8Em/n$ on the axis $l_S$ for $m\in\mathbb{Z}$. Each of these planes includes $n/2$ asymptotic curves that are line segments that intersect in the flat saddle point, and their projections to $\mathbb{C}$ are line segments with endpoints formed from a pair of nodes of $f_{\pi/2}$ collinear with $0$

    \item  For each integer $m$, the plane $l_S=8E(m+1/2)/n$ intersects $l_S$ midway between the flat saddle points at $8Em/n$ and $8E(m+1)/n$ on $l_S$. Moreover 
    \begin{enumerate}[a)]
        \item  if $d_{mn}$ is the magnitude $|f_{\pi/2}(e^{i\pi/(2n)})|$ of a mid-nodal point, and if $d_0 < d_{mn}$ is positive, there is an open circular cylinder with radius $d_0$ and axis equal to an interval on $l_S$ centered on  $8E(m+1/2)/n$ of length $2h_0$ that is disjoint from $S$, where $h_0$ is the maximum of the height function of $X_{\pi/2}(r_0e^{it})$ for $0\le t\le2\pi$
        \item the plane $l_S=8E(m+1/2)/n$ contains $n/2$ opening rays which, when projected to $\mathbb{C}$, emanate from the origin and pass through the mid-nodal points $f_{\pi/2}(e^{i(2k+1/2)\pi/n})$, where $k$ is a sequence of $n/2$ successive integers restricted to have opposite parity to $m$. Each opening ray is the axis of a semi-infinite cylindrical neighborhood that remains disjoint from $S$. If $n/2$ is even then $n/4$ pairs of opening rays form $n/4$ lines, and the circular cylindrical neighborhoods around the opening rays form $n/4$ bi-infinite cylinders that are disjoint from $S$, and one such cylindrical neighborhood is obtained if the radius is $d_c\sin(\pi/n)$, where $0<d_0<d_{mn}$ and $d_c=\min\{d_0,4E/n-h_0\}$. In the case $n=4$ the cylinder with axis formed by the two opening rays and with radius $d_{mn}$ is disjoint from $S$, but if the radius is increased the cylinder is not disjoint from $S$ 
        \item for the $n/2$ opening rays in the plane $l_S=8E(m+1/2)/n$, let $\Theta$ be the set of their arguments when projected to $\mathbb{C}$. The set of arguments of the $n/2$ opening rays in the plane $l_S=8E(m-1/2)/n$  when projected to $\mathbb{C}$ is $\Theta+2\pi/n$.
    \end{enumerate}

\end{enumerate}

\end{proposition}

\begin{proof}

By Proposition \ref{saddle} (i), the extended surface contains $n$ line segments orthogonal to $\mathbb{C}$ of length $16E/n$, each passing through one of the $n$ nodes of $f_{\pi/2}$. By translation by all multiples of $16E/n$ along $l_S$, these segments become full lines orthogonal to $\mathbb{C}$ so this proves (i). For (ii), recall Proposition \ref{saddle} (v) that showed the only tangent planes of the extended surface parallel to $\mathbb{C}$ were $\mathbb{C}$ itself, and the plane $l_S=8E/n$. Using the screw motions of Definition \ref{saddleto} we see that these tangent planes recur under translation by multiples of $16E/n$ along $l_S$. Thus the points $l_S=8Em/n$ on the surface for integers $m$ are flat saddle points, and by Proposition \ref{saddle} (ii) and translational symmetry, each plane $l_S=8Em/n$ contains the asymptotic curves described. 
For (iii) we note that a) holds for $m=0$ by Proposition \ref{saddle} (iii), since the interval $(h_0,8E/n-h_0)$ is the interval centered on $8E(m+1/2)/n$ for $m=0$ with length $2h_0$. Applications of the screw motion symmetry of Proposition \ref{saddlemanyS} (vii) (or of the inverse screw motion) show that the cylinders described for $m\in\mathbb{Z}$ are also disjoint from $S$. 
Part b) holds for $m=0$ by Proposition \ref{saddle} part (iv), where the $n/2$ rays in the plane $l_S=4E/n$ are seen to be opening rays in that plane, as defined by Definition \ref{opening}. By Proposition \ref{saddlesymm} (vi) the statement is true for opening rays in the planes $l_S=8E(m+1/2)$ where $m$ is even. Consider opening rays in a plane $l_S=8E(m+1/2)/n$ where $m$ is odd, in which case the opening rays in that plane project to rays emanating from $0$ in $\mathbb{C}$ and passing through mid-nodal points $f_{\pi/2}(e^{i(2k+1/2)\pi/n})$, where $k$ is a sequence of $n/2$ successive even integers. Because rotation by $2\pi/n$ about the origin is a symmetry of $f_{\pi/2}$, the segments $f_{\pi/2}(re^{i(2k+1/2)\pi/n})$ where $0\le r\le1$ from $0$ to $f_{\pi/2}(e^{i(2k+1/2)\pi/n})$ in the graph of $f_{\pi/2}$ are the images of the corresponding segments from $0$ to $f_{\pi/2}(e^{i(2(k-1)+1/2)\pi/n})$. Thus the opening rays in the plane $l_S=8E(m+1/2)/n$ are the images under the screw motion symmetry of Proposition \ref{saddlesymm} (vii) of the opening rays in the plane $l_S=8E(m-1/2)/n$. Moreover, the cylindrical neighborhoods of the opening rays in the plane $l_S=8E(m-1/2)/n$, that we have already proved are disjoint from $S$, transform under the screw motion symmetry to cylindrical neighborhoods of the opening rays in the plane $l_S=8E(m+1/2)/n$, and so these cylindrical neighborhoods for planes where $m$ is odd are also disjoint from $S$. 
When $n=4$, Corollary \ref{tunnel4} shows that the circular cylinder of radius $d_{mn}$ and with axis formed by the two opening rays in the plane $l_S=E$ is disjoint from the extended surface and therefore from $S$ since the set of points in $S$ but not in the extended surface do not lie between $\mathbb{C}$ and the plane $l_S=2E$. The argument for general values of $n$ above applies but with the radius $d_{mn}$ in place of $d_c\sin(\pi/n)$. Corollary \ref{tunnel4} also shows that $d_{mn}$ is maximal.
The proof of part (iii) c) follows from the proof of (iii) b).
\end{proof}

\noindent A portion of the saddle tower $S$ for $n=4$ is shown in Figure \ref{TwoTower} viewed from two different angles. Four units of $X_{\pi/2}(\overline{\mathbb{D}})$ and its transformations are shown. By Proposition \ref{saddlemany} (iii) b), and there $2$ opening rays in each plane $l_S=(2m+1)E$ for integers $m$, and the pair of opening rays form a single bi-infinite axis. 
Proposition \ref{saddlemany} (iii) b) also states that for $n=4$ there is a circular-cylindrical neighborhood about this axis of radius $d_{mn}$. In the plane $l_S=(2m+1)E$ the radius $d_{mn}$ can be visualized as the closest distance from the axis $l_S$ to the surface. 
Upon comparing the portions of the saddle towers $S$ shown in Figures \ref{sixbuild} and \ref{TwoTower} for $n=6$ and $n=4$ respectively, there appears to be more ``vertical elongation" in the openings between flat saddle points when $n$ is smaller. 
When $n=4$ we have height $8E/n = 2E\approx 1.854$ and the diameter of $f_{\pi/2}(\overline{\mathbb{D}})$ is $2f_{\pi/2}(1)\approx 2.519$  and its ratio is approximately 0.658.  
For comparison, the ratio of the height to the base-diamater of a cube is $1/\sqrt2\approx 0.707$. We compute this ratio for even $n$ in the next proposition and demonstrate that as $n$ increases this ratio decreases with limit $0$, and the surfaces become ``shorter and squatter". 
\begin{proposition}
\label{saddledim} 
Let $n \in \mathbb{N}$ be even with $n \ge 4$. The length of the interval formed by projecting $X_{\pi/2}(\overline{\mathbb{D}})$ to the axis $l_S$ defined in Definition \ref{saddleto} is $8E/n$, and the diameter of the projection $f_{\pi/2}(\overline{\mathbb{D}})$ of $X_{\pi/2}(\overline{\mathbb{D}})$ to $\mathbb{C}$ is $2K_n\sec(\frac{\pi}{2n})$, where $K_n=\sqrt{\pi}\Gamma(1+1/(2n))/\Gamma(1/2+1/(2n))$. This length and this diameter decrease with $n$, and the ratio of the former to the latter, 
$\frac{4E}{nK_n}\cos(\frac{\pi}{2n}),$ decreases monotonically to zero, as even values of $n$ increase.
\end{proposition}
\begin{proof}
We have already noted that the range of the height function values for $X_{\pi/2}(\overline{\mathbb{D}})$ is $8E/n$, which clearly decreases with $n$. The diameter of the projection of $X_{\pi/2}(\overline{\mathbb{D}})$ to $\mathbb{C}$ is the diameter of the image set 
$f_{\pi/2}(\overline{\mathbb{D}})$. By Proposition \ref{midnodalsize} (ii) b), the nodes occur in pairs collinear with zero, so the diameter is $2|f_{\pi/2}(e^{-i\pi/(2n)})|$, which by Lemma 3.11 (i) of \cite{RosetteMappings} is $2K_n\sec(\frac{\pi}{2n})$. We first prove that $K_n$ is decreasing with $n$, and so the same must be true of $2K_n\sec(\frac{\pi}{2n})$.  A straightforward calculation shows that 
\[
    \frac{d}{dx}\left(\frac{\Gamma\left(  1+1/\left(  2x\right)
    \right)  }{\Gamma\left(  1/2+1/\left(  2x\right)  \right)  }\right)  
    =-\left(\frac{\Gamma\left(  1+1/\left(  2x\right)  \right)  }{2x^{2}\Gamma\left(  1/2+1/\left(  2x\right)  \right)  }\left(  \psi\left(
    1+1/\left(  2x\right)  \right)  -\psi\left(  1/2+1/\left(  2x\right)  \right)\right)  \right), 
\]
where $\psi\left(  x\right) $ denotes the digamma function defined by 
$\psi\left(  x\right)  =\frac{d}{dx} \log\left(  \Gamma\left(  x\right)  \right) $. 
The digamma function is strictly increasing on the positive reals, and the gamma function is positive there. Thus the derivative is negative for $x\geq0$, and we conclude that $K_{n}$ is decreasing for $n\geq4$ (and in fact for $n\geq 1$).  We now consider the ratio $\frac{4E\cos(\pi/(2n))}{nK_n}$. We show that the
reciprocal quantity with $x$ in place of $n$, namely $x\sqrt{\pi}\frac{\Gamma\left(
1+1/\left(  2x\right)  \right)  }{\Gamma\left(  1/2+1/\left(  2x\right)
\right)  }\sec\left(  \pi/\left(  2x\right)  \right),$ is increasing for $x\geq4$. With a straightforward calculation we obtain the derivative
\[
\frac{\sqrt{\pi}\Gamma\left(  1+1/\left(  2x\right)  \right)
}
{2x\Gamma \left(1/2+1/\left(  2x\right)  \right)  }
\sec\left(\frac{\pi}{2x}\right)  
\left[  2x-\left(  \psi\left(  1+1/\left(  2x\right)  \right)
-\psi\left(  1/2+1/\left(  2x\right)  \right)  \right)  -\pi\tan\left(\frac{\pi}{2x}\right)    \right].
\]
The well known recurrence identity for the digamma function (valid for any complex $t$ except for non-positive integers) 
$\psi\left(  1+t\right)
=\psi\left(t\right)  +1/t$ allows for a simple estimate of $\psi\left(
1+1/\left(  2x\right)  \right)  -\psi\left(  1/2+1/\left(  2x\right)  \right)
$: noting that $\psi$ is increasing on the positive reals, we have
\[
\psi\left(  1+1/\left(  2x\right)  \right)  -\psi\left(  1/2+1/\left(
2x\right)  \right)  <\psi\left(  1+1/2+1/\left(  2x\right)  \right)
-\psi\left(  1/2+1/\left(  2x\right)  \right)  =\frac{2x}{x+1}.
\]
We use this to show positivity of the last factor in the derivative.
\[
2x-\left(  \psi\left(  1+1/\left(  2x\right)  \right)  -\psi\left(
1/2+1/\left(  2x\right)  \right)  \right)  -\pi\tan\left(  \pi/\left(
2x\right)  \right)  >2x-\frac{2x}{x+1}-\pi\tan\left(  \pi/\left(  2x\right)
\right).
\]
When $x=4$, the latter expression is $8-8/5-\pi\tan\left(  \pi/8\right)
$, which is positive. The derivative of the last expression in this inequality is easily seen
to be positive for $x>0$, so the quantity $2x-\frac{2x}{x+1}-\pi\tan\left(
\pi/\left(  2x\right)  \right)  $ remains positive for $x\geq4.$ Thus we have
$\frac{d}{dx}\left(  x\sqrt{\pi}\frac{\Gamma\left(  1+1/\left(  2x\right)
\right)  }{\Gamma\left(  1/2+1/\left(  2x\right)  \right)  }\sec\left(
\pi/\left(  2x\right)  \right)  \right)  >0,$ and we conclude that the ratio
$\frac{4E\cos(\pi/(2n))}{nK_{n}}$ is monotonically decreasing for $n\ge4$. 
Finally, the ratio of gamma functions in $K_n$ can be estimated. We apply the Corollary of Theorem 1 in \cite{Jameson} to the ratio $R(x,y) = \Gamma(x + y)/\Gamma(x)$ with $x=1/2+1/(2n)$ and $y=1/2$. Note that $R(x,y)=\frac{1}{\sqrt{\pi}}K_n$. Equation (7) of \cite{Jameson} provides the lower bound $x(x+y)^{y-1}$ for $R(x,y)$ when $y\in(0,1)$. We conclude that 
\[
    \frac{\sqrt{\pi}}{K_n}\le\frac{\sqrt{1+1/(2n)}}{1/2+1/(2n)}.
\]
Therefore the  height to diameter ratio is bounded by the following quantity:
\[
\frac{4E\cos(\pi/(2n))}{nK_n}
\le\frac{4E\sqrt{1+1/(2n)}}{\sqrt{\pi}n(1/2+1/(2n))}
\le\frac{8E\sqrt{1+1/(2n)}}{\sqrt{\pi}(n+1)}.
\]
This upper bound clearly goes to zero. 
\end{proof}

\section{A Surface due to Schwarz, Schoen, and Karcher}
\label{complete4}
The saddle tower minimal surface $S$, obtained by repeated screw motions of $X_{\pi/2}$ as described in Definition \ref{saddleto}, is not complete, since by Proposition \ref{saddlemany} (i) it contains lines that form the boundary of $S$. However the surface can be extended using the second symmetry principle described at the start of Section \ref{MSProps}. For $n>4$, extensions of $S$ by the second symmetry principle lead to self intersections of the enlarged surface. We will only consider $n=4$, and show that the completion of $S$ in this case is an embedded triply periodic minimal surface. In this final section we will show that the completion of the rosette minimal surface for $n=4$ is the well-known CLP surface, as named by Alan Schoen, but first conceived of by H. A. Schwarz in the 19th century. We will also describe the geometry and symmetries of this surface.

\subsection{A Complete Embedded Rosette Minimal Surface}
\label{CompEmbMS}

We now extend the surface $S$ of Definition \ref{saddleto} for the case $n=4$, by using translations parallel to $\mathbb{C}$, that are equivalent to applying the second symmetry principle. 
By Proposition \ref{midnodalsize} (ii) a), the nodes of $f_{\pi/2}$ occur in pairs that are collinear with $0$ and each node is equidistant from $0$. 
When $n=4$, $f_{\pi/2}$ has two pairs of nodes. We let $l_S$ be the axis through $0$ defined as in Proposition \ref{saddlemanyS}, and by part (ii) of that theorem, the asymptotic curves of $S$ form pairs of line segments that pass through the flat saddle point in each plane $l_S=2Em$, where $m\in\mathbb{Z}$. When projected to $\mathbb{C}$, these are line segments including $0$, with pairs of nodes of $f_{\pi/2}$ as endpoints. The length of these segments is twice the magnitude of a node of $f_{\pi/2}$, and can be expressed $d=2|f_{\pi/2}(e^{-i\pi/8})|=2\sqrt{\pi}\sec(\pi/8)\Gamma(9/8)/\Gamma(5/8)\approx 2.519$. We extend the surface $S$ by translating by distance $d$ along these line segments. We immediately see these translates of $S$ have asymptotic curves that line up end to end with those of $S$. Taking the connected sum of $S$ and a translated copy results in an extended surface, containing asymptotic curves that combine into segments of length $2d$.
We define a new orthogonal system of coordinates $\{U, V, W\}$ that is convenient for describing features of the extended surface, such as flat saddle points and asymptotic curves. 

\begin{definition}
\label{UVWcoord}
Let $n=4$ and let $f_{\pi/2}$ be the rosette harmonic mapping defined in Definition \ref{rosetteDef}. Let the $U$ and $V$ axes be the directed lines in $\mathbb{C}$ with arguments given by the nodes $f_{\pi/2}(e^{-i\pi/8})$ and $f_{\pi/2}(e^{i3\pi/8})$, respectively, and let $(U,V)=(0,0)$ be located in the $U$-$V$ plane so that $f_{\pi/2}(0)$ is $(d/2,d/2)$ where $d=2|f_{\pi/2}(e^{-i\pi/8})|$. We define a third coordinate axis by the line $W$ that also passes through $(U,V)=(0,0)$, and directed so that the axes $\{U, V, W\}$ are a positively oriented orthogonal coordinate system for $\mathbb{R}^3$. 
\end{definition}

\noindent Now let $l$ be one of the four lines parallel to $l_S$ passing through a node of $f_{\pi/2}$, as described in Proposition \ref{saddlemany} (i), and consider applying the second symmetry principle to this line, so we rotate about the axis $l$ by an angle of $\pi$ radians. This is the same transformation as translation of $S$ by distance $d$ along the asymptotic curve of $S$ that meets the line $l$. To see this, note that the distance between the axes $l_S$ and $l$ is $d/2$, so rotating around $l$ by $\pi$ radians is the same transformation as rotating around the axis $l_S$ by $\pi$, and then translating by distance $d$ in the direction of the node through which $l$ passes. By Proposition \ref{saddlemanyS} (ii), rotation about $l_S$ by $4\pi/n= \pi$ is a symmetry of $S$. We conclude that applying the second symmetry principle to $l$ is the same transformation as translation by distance $d$ along an asymptotic curve in the direction of the line $l$.  
These transformations are more simply described as translations by distance $d$ parallel to the $U$ axis or parallel to the $V$ axis.
The saddle tower $S$ is not complete due to the lines described in Proposition \ref{saddlemany} (i) that form a boundary for $S$. Suppose we extend $S$ forming an extended surface that is the connected sum of $S$ and its translate in the direction of the asymptotic curve meeting $l$. The line $l$ is eliminated from the boundary in the extended surface, although at the same time three three additional lines in the translated surface become part of the boundary. However we can repeat the process of extending the surface by translation by distance $d$ parallel to the $U$ or $V$ axis, extending the asymptotic curves of either $S$ or translates of $S$ to longer segments in the extended minimal surface. At each stage we obtain up to three new boundary lines (but possibly none) as we include each new translate of $S$ to form a larger surface. The enlarged surface remains a minimal surface, since as including each new translate of $S$ is an application of the second symmetry principle. After all translates of $S$ along the asymptotic lines have been included, we obtain the complete minimal surface defined below.

\begin{definition}
\label{MM}
   Let $S$ be the saddle tower of Definition \ref{saddleto} when $n=4$. 
  Let the coordinate system $\{U, V, W\}$ be defined as in Definition \ref{UVWcoord} and let $d=2|f_{\pi/2}(e^{-i\pi/8})|$.  Let $S_{k_1+1/2,k_2+1/2}$ be the saddle tower $S$ translated by $k_1d$ along the $U$ axis, and $k_2d$ along the $V$ axis, where $k_1,k_2\in\mathbb{Z}$, and define the minimal surface by the connected sum
$M = \#\{S_{k_1+1/2,k_2+1/2}:k_1,k_2\in\mathbb{Z}\}$. 
\end{definition}

\noindent Note that the flat saddle points in each $S_{k_1+1/2,k_2+1/2}$ project to the point $(U,V)=((k_1+1/2)d,(k_2+1/2)d)$ in the $U$-$V$ plane, and that $S$ of Definition \ref{saddleto} can be written $S_{1/2,1/2}$.

\begin{figure}[h]
\centering\parbox{11cm}{
\hspace{-1in}\begin{minipage}{6cm}
\includegraphics[width=9cm]
{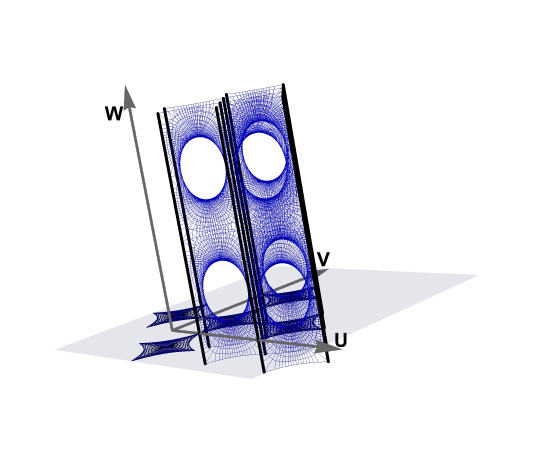}
\end{minipage}
\qquad\begin{minipage}{10cm}
\includegraphics[width=10cm]{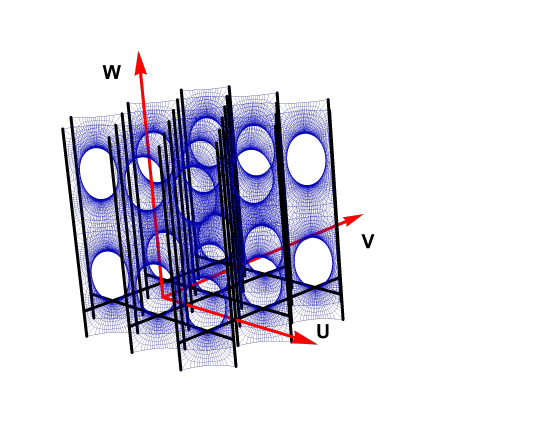}
\end{minipage}
}
\caption{The left graphic shows a portion of $S$ together with two of its translations by $2f_{\pi/2}(e^{-i\pi/8})$ and $2f_{\pi/2}(e^{i3\pi/8})$. A projection onto $\mathbb{C}$ is also shown for the portion of $M$ that includes the translations of $S$ by $d$ in the direction of each of the four nodes. The asymptotic curves in $S$ are line segments passing through the flat saddle points, and extend in the translates of $S$ to longer segments. These are emphasized in the complex plane passing through $0$ in the right graphic, where additional translates of $S$ illustrate how the line segments extend to become infinite lines in $M$. The asymptotic curves of $M$ are also present as infinite lines in each plane $W=2Em$, for $m\in\mathbb{Z}$, and project to the same infinite grid of infinite lines indicated in $\mathbb{C}$.}
\label{TPMS9}%
\end{figure}

\noindent In Figure \ref{TPMS9} we see portions of the saddle tower $S$ with two translated copies (left image). The extensions of the asymptotic curves are present in planes parallel to the $U$-$V$ plane. We also see the cylindrical neighborhoods of the opening rays of different copies of $S$ aligning to form tunnels in the surface, that become longer as additional copies of $S$ are included (eight translates are shown along with $S$ in the right image of Figure \ref{TPMS9}). More tunnels parallel to the $U$-$V$ plane are also present, but obscured by the viewpoint in Figure \ref{TPMS9} due to their axes being orthogonal to those that are visible. There is a third set of tunnels with axes orthogonal to the $U$-$V$ plane .

\subsection{The CLP Surface}
\label{SecCLP}
The surface $M$ defined in Definition \ref{MM} turns out to be a well-known surface, originally explored by H. A. Schwarz in his collected works \cite{SchwarzBook}. The tunnels in Figure \ref{TPMS9} of the previous section are prominent features of $M$, and were studied more fully but informally by NASA physicist Alan Schoen in his 1970 report \cite{Schoen}. Schoen described the tunnels using infinite space graphs, disjoint from the surface, that he named ``Crossed Layers of Parallels". On p. 56 he writes ``This graph … is constructed from equidistant parallel layers of parallel lines. Each layer lies in a plane … and is made up of an infinite set of equidistant parallel lines. All pairs of adjacent layers are equidistant; the lines in adjacent layers are orthogonal (``crossed")." Thus it seems that Schoen regarded the crossed parallels to be the central axes of the tunnels parallel to the $U$-$V$ plane in Figure \ref{TPMS9}, although Schoen also referred to the space graph including the axes of the tunnels orthogonal to the $U$-$V$ plane as ``crossed layers of parallels". In Subsection \ref{tunnel} we will show that the axes parallel to the $U$-$V$ plane have the properties that Schoen described.  A more formal description using the Weierstrass-Enneper representation, the lines of curvature and the Gauss map, was published in 1989 in \cite{Karcher89}.

\subsubsection{The Weierstrass-Enneper equations}

We now prove that $M$ is the CLP surface, by comparing the Weierstrass representation, for which there seem to be few references in mathematical literature. We show that the minimal surface arising from the Weierstrass-Enneper equations for the CLP surface given in \cite{Cvij} is the same as ours, after reparametrization.
  


\begin{proposition}
\label{CLP}
    The completed embedded minimal surface $M$ is the CLP surface.  
\end{proposition}
\begin{proof}

We consider the surface 
$X_{\pi/2}(\overline{\mathbb{D}})$ in \ref{MSparam} with $n=4$ and $\beta = \pi/2$, the completion of which is the minimal surface $M$.
The minimal curve for the CLP surface given in \cite{Cvij} arises from 
the analytic function $F\left(  w\right)  =\frac{1}{\sqrt{1+w^{8}}}$. The authors use a standard minimal curve formulation 
\[
   \Psi\left(  w\right) =\left(  \left(  1-w^{2}\right)  F\left(  w\right),i\left(  1+w^{2}\right)  F\left(  w\right)  ,2wF\left(  w\right)  \right)
\]
(see for example Theorem 2 on p. 113 of \cite{DierkesI}), 
through which the minimal surface can be parametrized. 
We will show that up to a rigid motion, $X_{\pi/2}(\overline{\mathbb{D}})$ is the same surface as a simple reparametrization of the surface obtained from the minimal curve of \cite{Cvij}. 
The analytic and co-analytic parts of the canonical decomposition of $f_{\pi/2}$ are $e^{i\pi/4}h_{4}$ and $e^{i\pi/4}g_{4}$ and the real and imaginary parts of $f_{\pi/2}$ form the first two coordinates of $X_{\pi/2}$. We consider instead the sense preserving harmonic mapping 
$e^{i\theta_c}f_{\pi/2}$ that is a rotation of $f_{\pi/2}$ through some constant angle $\theta_c$, for which the analytic and co-analytic parts of the canonical decomposition are  $e^{i(\pi/4+\theta_c)}h_{4}$ and $e^{i(\pi/4-\theta_c)}g_{4}$.
The surface with first two coordinates from the real and imaginary parts of $e^{i\theta_c}f_{\pi/2}$, but with the same height function 
$\operatorname{Im}\left(e^{i\pi/4}h_{2}\left(  z^{2}\right)\right)$ as $X_{\pi/2}$, is a parametrization of a rotation of $X_{\pi/2}$ by angle $\theta_c$ about the axis orthogonal to $\mathbb{C}$ and passing through $0$. The coordinates of our rotated surface have the same height function, but the first two coordinates become the real and imaginary parts of 
$e^{i\theta_c}f_{\pi/2}$. 
We rewrite the real and imaginary parts of $e^{i\theta_c}f_{\pi/2}$, respectively as real parts of the functions below:
\[
\operatorname{Re}(e^{i\theta_c}e^{i\pi/4}h_4+e^{-i\theta_c}e^{i\pi/4}g_{4}) \text { and } \operatorname{Re}(-ie^{i\theta_c}e^{i\pi/4}h_4+ie^{-i\theta_c}e^{i\pi/4}g_4).
\]
We will show that choosing $\theta_c = -7\pi/8$ leads to the same parametrization obtained from the minimal curve of \cite{Cvij}, after a rigid motion. With $\theta_c = -7\pi/8$ the equations above become
\[
   \operatorname{Re}(e^{-i5\pi/8}h_4 - e^{i\pi/8}g_4) \text { and  } 
  \operatorname{Re}(e^{i7\pi/8}h_4 - e^{i5\pi/8}g_4).
\]
These two expressions are the first two coordinates of this rotation of $X_{\pi/2}$ by $\theta_c$, and the height function remains the same, and can be written $-\operatorname{Re}(\left(e^{i3\pi/4}h_{2}\left(  z^{2}\right)\right))$.
The formula $F\left(  w\right)  =\frac{1}{\sqrt{1+w^{8}}}$ for the CLP surface is given on p. 2216 of \cite{Cvij}. 
The minimal surface parametrization is then 
$\mathbf{Y}\left(  z\right) = \left( 
Y^1\left(  z\right),
Y^2\left(  z\right),
Y^3\left(  z\right)
\right)$ where $Y^i\left(  z\right)  =  \operatorname{Re}\int_{z_{0}}^{z}\psi
_{i}\left(  w\right)  dw,$ and $z$ is assumed to belong to a simply connected
domain, $\overline{\mathbb{D}}$ here. Note that this formulation provides a harmonic function $\operatorname{Re}(Y^1(z))  +i \operatorname{Re}(Y^2(z))$
that is sense reversing rather than sense preserving, in contrast to the minimal curve $\mathbf{\Phi}$ obtained as described following Theorem C, and from which the parametrization for $X_{\pi/2}$ was derived. 
The minimal curve for the CLP surface in \cite{Cvij} is
\[
    \psi_{1}\left(  w\right)  =\frac{ 1-w^{2}  }{\sqrt{1+w^{8}}},\text{ }
    \psi_{2}\left(  w\right)  =i\frac{ 1+w^{2}  }
    {\sqrt{1+w^{8}}}\text{  and  }
    \psi_{3}\left(  w\right)  =\frac{2w}{\sqrt{1+w^{8}}}.
\]
We obtain the integrals by adapting the derivative formulae that result from (\ref{hypg1}) from Proposition \ref{hypint}. Let $\zeta$ be a $2n$-th root of negative unity, and apply the chain rule with the variable $\zeta w$ to these derivatives with $m=2n$ and for integers $k$.  Then 
\begin{align*}
& \frac{d}{dw}\left(\frac{1}{k+1}w^{k+1}\text{ }_{2}F_{1}\left(  \frac12,\frac{k+1}{2n},1+\frac{k+1}{2n}
,-w^{2n}\right)\right) \\
& = \frac1{\zeta^{k+1}}\frac{d}{dw}\left(\frac{(\zeta w)^{k+1}}{k+1}\text{ }_{2}F_{1}\left(  \frac12,\frac{k+1}{2n},1+\frac{k+1}{2n}
,(\zeta w)^{2n}\right)\right)
=\frac{w^{k}}{\left(  1+w^{2n}\right)  ^{1/2}}.
\end{align*} 
Applying this for $n=8$ and with $k=0,1$ and $n-1 = 7$, the integrals of $\psi_{1}$, $\psi_{2}$, and $\psi_{3}$ are, respectively

\begin{align*}
    & z\,_{2}F_{1}\left(  1/2,1/8;9/8;-z^{8}\right)
    -\frac{1}{3}z^{3}\,_{2}F_{1}
    \left(  1/2,3/8;11/8;-z^{8}\right)  \\
    & iz\,_{2}F_{1}\left(  1/2,1/8;9/8;-z^{8}\right)
    +\frac{1}{3}iz^{3}\,_{2}F_{1}\left(  1/2,3/8;11/8;-z^{8}\right)  \\
    & z^{2}\,_{2}F_{1}\left(  1/2,1/4;5/4;-z^{8}\right),
\end{align*}
where we let $z_{0}=0$.
The real parts of these three functions parametrize a minimal surface, and we introduce an eighth root of negative unity through substitution of $\zeta z$ in place of $z$, where $\zeta = e^{-i5\pi/8}$ to obtain the parametrization  
$Y^1(e^{-i5\pi/8}z)$, $Y^2(e^{-i5\pi/8}z)$, and $Y^3(e^{-i5\pi/8}z)$ as 
\begin{align}
    \nonumber & \operatorname{Re}\left(e^{-i5\pi/8}z\,_{2}F_{1}
    \left(1/2,1/8;9/8,z^{8}\right)  -\frac{1}{3}e^{i\pi/8}z^{3}\,_{2}F_{1}
    \left(1/2,3/8;11/8;z^{8}\right)  \right)\\
    \nonumber & \operatorname{Re}\left(e^{-i\pi/8}z\,_{2}F_{1}\left(  1/2,1/8;9/8,z^{8}%
    \right)  +\frac{1}{3}e^{i5\pi/8}z^{3}\,_{2}F_{1}\left(  1/2,3/8;11/8;z^{8}\right) \right) \\
    & \operatorname{Re}\left(e^{i3\pi/4}z^{2}\,_{2}F_{1}
    \left(1/2,1/4;5/4;z^{8}\right)\right).
    \label{WEcvij}
\end{align}
 This is the same surface up to a rigid motion as the one we parametrized with coordinates $\operatorname{Re}(e^{-i7\pi/8}f_{\pi/2}(z))  +i \operatorname{Im}(e^{-i7\pi/8}f_{\pi/2}(z)))$ and height function $\operatorname{Im}\left(e^{i\pi/4}h_{2}\left(  z^{2}\right)\right)$. The rigid motion arises from the harmonic function $\operatorname{Re}(Y^1(e^{-i5\pi/8}z))  +i \operatorname{Re}(Y^2(e^{-i5\pi/8}z))$ not being sense preserving - we therefore change the sign of the second coordinate, which amounts to a reflection through a plane orthogonal to $\mathbb{C}$. 
 There is also a reflection in the complex plane, since the height functions of the two parametrizations are opposites.
 
\end{proof}

\noindent H.A. Schwarz wrote about the CLP surface in his Collected Works \cite{SchwarzBook}. The authors of \cite{Cvij} claim to be the first to have derived a Weierstrass representation, but on page 92 of \cite{SchwarzBook}, Schwarz uses a Weierstrass representation similar to the one in \cite{Cvij}, through the function $1/\sqrt{R(s)}$ where $R(s) = 1-s^4+s^8$. Further, on page 101 Schwarz states that $R(s)$ may be replaced by some other entire degree 8 function, and indicates one for which eight roots of unity lie symmetrically on the unit circle, meaning $R(s) = 1+s^8$ as in \cite{Cvij}. In connection to this choice of $R(s)$, Schwarz also refers to a spatial hexagon which he depicts in Figure 31 on p. 101. The figure is a sketch of a wireframe outline that is very similar to the thickened boundary of the tile $\Upsilon_1$ on the far left of Figure \ref{Flah} of this manuscript, except for ratios of the lengths, that are unspecified in \cite{SchwarzBook}. Clearly Schwarz was describing what would in future be called the CLP surface, even if he did not explicitly write down the Weierstrass-Enneper equations, or have $_2F_1$ hypergeometric functions available to evaluate a parametrized form.  

\begin{remark}
    An alternative formulation of the rosette harmonic mappings, can be obtained using relative rotations of analytic and anti-analytic functions defined analogously to Definition \ref{rosetteDef}, but with $zH_n(-z^{2n})$ and $\frac{1}{(n-1)}z^{n-1}G_n(-z^{2n})$ in place of $h_n(z) = zH_n(z^{2n})$ and $g_n(z) = \frac{1}{(n-1)}z^{n-1}G_n(z^{2n})$. This alternative formulation is analogous to that of Definition \ref{rosetteDef}, and the corresponding rosette harmonic mapping for  $f_{\pi/2}$ with $n = 4$ is 
    \[
    \tilde{f}(z) = zH_4(-z^8) + z^3/3 G_4(-z^8) =
     z _2F_1(1/2, 1/8; 9/8; -z^8) + z^3/3 _2F_1 (1/2, 3/8; 11/8;-z^8).
    \]
    in which $\arg(z)=\arg(f\tilde(z))$ when $\arg(z)$ is an integer multiple of $\pi/(2n)$. The height function lifted from $\tilde{f}$ is $\operatorname{Im}(z^2\,_2F_1 (1/2,1/4;5/4 ;-z^8))$. The image of $\overline{\mathbb{D}}$ under this parametrization is a rotation of $X_{\pi/2}(\overline{\mathbb{D}})$ for $n=4$. 
    
\end{remark}

\subsubsection{A Tiling of the Plane}
\label{tiling}
We describe the tiling of the plane that arises naturally from Definition \ref{MM} of the minimal surface $M$. From the coordinates in Definition \ref{UVWcoord}, the flat saddle points of $S$ project to the point $(U,V)=(d/2,d/2)$ in the $U$-$V$ plane, and the projection of $S$ lies in a square with the nodes of $f_{\pi/2}$ as its vertices, for which the $U$-$V$ coordinates are $(d,d/2)$, $(d/2,d)$, $(0,d/2)$ and $(d/2,0)$. The diagonals of the square are parallel to the $U$ axis and $V$ axis, with length $d$. Since $M$ is defined as the connected sum of translations of the saddle tower $S$ by multiples of $d$ along the diagonals, the projection of $M$ to the $U$-$V$ plane lies inside the translations of this closed square, where translations are by integer multiples of $d$ parallel to the $U$ and $V$ axes. We consider the square containing the projection of $S$ to be colored ``green". The translations just described lead to a pattern that extends to the entire plane, forming the green squares of an infinite checkerboard. Two sides of the ``green square" enclosing the projection of $S$ have equations $V=U+d/2$ and $V=-U-d/2$, and so the sides of all the translated squares are described by $V=\pm U+(2k+1)d/2$, where $k\in\mathbb{Z}$. These lines also form the boundaries of a second set of squares that we refer to as ``beige squares". The beige squares include a square centered on the origin, and the centers of the beige squares are ordered pairs of the form $(k_1,k_2)d/2$, where $k_1$ and $k_2$ are integers with the same parity. The ``green squares" contain the projection of $S_{k_1+1/2,k_2+1/2}$ for integers $k_1$ and $k_2$, so the projection of $M$ to the $U$-$V$ is contained in the set of closed green squares, and remains disjoint from the connected sum of the open beige squares. 
Following \cite{GS}, a tiling of the plane is a countable set of closed tiles where the translates of the tiles cover the plane, and where the translates have pairwise disjoint interiors. The checkerboard just described is a regular tiling in that the tiles are a set of translates of a single motif, which is a regular polygon, namely the square. Section 8.1 of \cite{GS} describes $k$-color tilings involving a fixed number of colors. We consider our infinite checkerboard to have two color classes formed by the set of green squares and the set of beige squares.

\begin{figure}[!h]
\centering
\vspace{-.35 in}
\includegraphics[scale=1]
{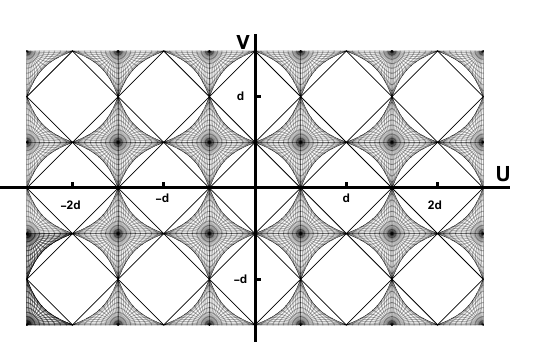}
\caption{Projection of $M$ onto a portion of the $U$-$V$ plane, and a 2-Color Tiling $\hat{\mathcal{T}}$ indicated by the oblique lines bounding the tiles of $\mathcal{T}$ that are either green (containing a translate of $f_{\pi/2}(\overline{\mathbb{D}})$) or beige. }
\label{TilePic}
\end{figure}

\begin{definition}
\label{Tiles}
Let the coordinate system $\{U, V, W\}$ of Definition \ref{UVWcoord} and let $d=2|f_{\pi/2}(e^{-i\pi/8})|$. The regular tiling $\mathcal{T}$ of the $U$-$V$ plane is the set of closed squares bounded by lines $V=\pm U+(2k+1)d/2$, where $k\in\mathbb{Z}$, and where the tiles are squares of side-length $d/\sqrt{2}$, centered on $(U,V)=(k_1d/2,k_2d/2)$ for integers $k_1$ and $k_2$ with the same parity. The {\bf color function} $\chi$ on the set of tiles of $\mathcal{T}$ maps tiles centered on $(2k_1+1,2k_2+1)d/2$ to green, and tiles centered on $(2k_1,2k_2)d/2$ to beige where $k_1,k_2\in\mathbb{Z}$. This results in the {\bf 2-color tiling} denoted 
$\hat{\mathcal{T}}=(\mathcal{T},\chi)$ where $\chi$ defines the {\bf color classes} of green tiles and beige tiles of $\mathcal{T}$. A {\bf color symmetry} of $\hat{\mathcal{T}}$ is a symmetry of $\mathcal{T}$ that preserves the color classes of green tiles and beige tiles.
\end{definition}

\noindent Note that the vertices of tiles in $\mathcal{T}$ have coordinates $(U,V)=(k_1,k_2)d/2$ where $k_1$ and $k_2$ are integers of different parity.

\begin{remark}
\label{colsym}
    In addition to the obvious color symmetries of $\hat{\mathcal{T}}$ of translation by $kd$ in the direction of a `diagonal' of the `checkerboard' (so parallel to the $U$ and $V$ axes), and translation by $\sqrt2kd$ in the direction of a `row' or `column' of the `checkerboard' for integers $k$, there are three types of rotational and reflectional color symmetries of $\hat{\mathcal{T}}$ that will be useful in describing the symmetries of $M$:
    \begin{enumerate}[(i)]
        \item reflectional symmetry in the axes 
        $V=\pm U +kd$ for integers $k$
        \item reflectional symmetry in the axes 
        $V=kd/2$ and $U=kd/2$ for integers $k$
        \item rotational symmetry by $\pi/2$ radians about the center of each tile $(U,V)=(k_1d/2,k_2d/2)$ for integers $k_1$ and $k_2$ with the same parity.
    \end{enumerate}
\end{remark}

\noindent In Theorem \ref{Embed} we use the 2-color tiling $\hat{\mathcal{T}}$  to show that $M$ is embedded. We will also use $\hat{\mathcal{T}}$ in describing the symmetries of $M$ in Theorem \ref{Sym4}. 

\begin{theorem}
\label{Embed}
The minimal surface $M$ of Definition \ref{MM} is complete, embedded and connected.
\end{theorem}
\begin{proof}
By construction, $M$ has no boundary so is complete. Proposition \ref{saddlemanyS}, the saddle tower $S$ is embedded and connected, so the same is true of each translate of $S$. Let 
$\hat{\mathcal{T}}$ be the 2-color tiling of Definition \ref{Tiles}. For $k_1$ and $k_2$ in $\mathbb{Z}$, each $S_{k_1+1/2,k_2+1/2}$ lies in the cylinder with base formed by a closed green tile in $\hat{\mathcal{T}}$ that has axis orthogonal to the $U$-$V$ plane passing through $(k_1+1/2,k_2+1/2)d$. Each cylinder is disjoint from other cylinders that project to the closed green tiles except for the the four neighboring tiles that share a vertex. 
The lines orthogonal to the $U$-$V$ plane that pass through these four vertices are already boundary lines of $S_{k_1+1/2,k_2+1/2}$, but are ``glued" to the identical lines in the four neighboring saddle towers. Thus each boundary line of $S_{k_1+1/2,k_2+1/2}$ becomes a single line of interior points in $M$, and so the connected sum of saddle towers in Definition \ref{MM} is still embedded. 
We also see from this argument that $M$ is connected, since each saddle tower $S_{k_1+1/2,k_2+1/2}$ in $M$ is connected, and is connected to its four neighboring saddle towers. 
\end{proof}

\subsubsection{Tunnels in the surface}
\label{tunnel}
\begin{figure}[!h]
\centering
\includegraphics[scale=.08]
{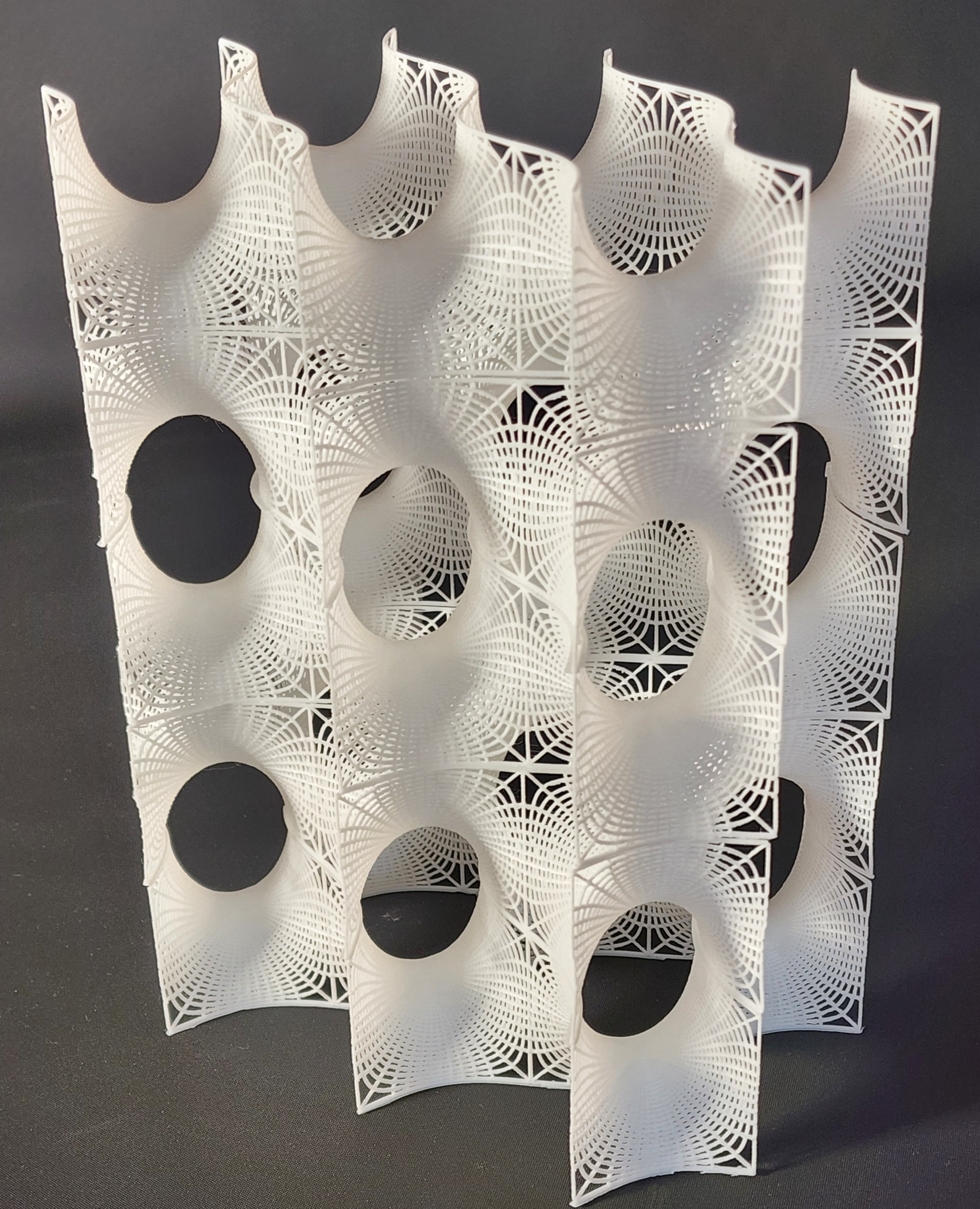}
\caption{3D printed portion of the CLP surface, height 23cm.}
\label{physical}
\end{figure}

We now describe infinite circular cylinders that remain disjoint from $M$, and the larger open neighborhoods containing them that are also disjoint from $M$, and form tunnels in the surface. The axes of these cylinders are either parallel to or orthogonal to the $U$-$V$ plane. 
The cylinders with bases formed from open beige squares of the 2-color tiling $\hat{\mathcal{T}}$ contain circular-cylindrical neighborhoods with a bi-infinite axis orthogonal to the $U$-$V$ plane that remain disjoint from $M$. 
Cylindrical neighborhoods that remain disjoint from the saddle tower $S$ have axes formed by opening rays. The opening rays in a given saddle tower align with opening rays of other translates of $S$, to form bi-infinite lines parallel to the $U$-$V$ plane with open cylindrical neighborhoods that remain disjoint from $M$. We begin by describing the opening rays in the saddle tower $S$ of Definition \ref{saddleto}, and the planes to which they belong. By Proposition \ref{saddlemany} (iii) b) with $n=4$, there are $n/2=2$ opening rays in the plane $W=(4m\pm1)E$ for choice of sign and for each $m\in\mathbb{Z}$. Since $n/2$ is even, the two rays form a single axis in each plane $W=(4m\pm1)E$, passing through $(U,V)=(d/2,d/2)$ in that plane. We will refer to an axis formed by the union of the two opening rays when $n=4$ emanating from each flat saddle point as an {\bf opening ray axis}. Upon projection to the $U$-$V$ plane, the opening ray axes are rotated from the asymptotic curves by $\pi/n=\pi/4$ (for example by Proposition \ref{saddlemany} (ii) and (iii) c)) and so are lines of slope $\pm 1$ in the $U$-$V$ plane, as illustrated in Figure \ref{tilingAll}. From the flat saddle point we find that the opening ray axis of $S$ in the plane $W=(4m + 1)E$ is $V= -U+d$, while the opening ray axis of $S$ in the plane $W=(4m - 1)E$ is $V=U$. 
For $k_1, k_2, m\in\mathbb{Z}$, the opening ray axis of the translate  $S_{k_1+1/2,k_2+1/2}$ of $S$ in the plane 
$W=(4m-1)E$ is $V=U + (k_2-k_1)d$, where the constant is obtained from the opening ray axis passing through the flat saddle point 
$(U,V) = (k_1+1/2,k_2+1/2)d$. Thus for each $k,m\in\mathbb{Z}$, the saddle tower $S_{k_1+1/2,k_1+k+1/2}$ has opening ray axis $V=U + kd$ in the plane $W=(4m-1)E$. Proposition \ref{saddlemany} (iii) b) also shows that when  $n=4$, the opening ray axis in the plane $W=(4m-1)E$ has a cylindrical neighborhood of radius $d_{mn}$ that remains disjoint from $S$, so its translation by $k_1d$ in the direction of the $U$ axis and $(k+k_1)d$ in the direction of the $V$ axis remains disjoint from each $S_{k_1+1/2,k_1+k+1/2}$. We fix $k$ so that we have a single cylindrical neighborhood that remains disjoint from $S_{k_1+1/2,k_1+k+1/2}$ for each $k_1\in\mathbb{Z}$, and so the saddle towers for integers $k_1$ project to the $U$-$V$ plane in a single row of green tiles in $\hat{\mathcal{T}}$. The cylindrical neighborhood with axis $V=U + kd$ in the plane $W=(4m-1)E$ is also disjoint from $M$, since the saddle towers $S_{k_1+1/2,k_1+k+1/2}$ lie between the planes orthogonal to the $U$-$V$ plane, with equations $V=U + (k\pm 1/2)d$. There are no other points of $M$ between these parallel planes. 
Similarly each saddle tower $S_{k_1+1/2,k_2+1/2}$ has opening ray axis 
$V=-U + kd$ in the plane $W=(4m+1)E$ where $k=k_1+k_2+1$. Thus for each $k\in\mathbb{Z}$, the line $V=-U + kd$ is the opening ray axis in the plane $W=(4m+1)E$. An open cylindrical neighborhood of Proposition \ref{saddlemany} (iii) b) translated to have axis $V=-U + kd$ is disjoint from each saddle tower in $M$, and so disjoint from $M$. This proves the second statement of Proposition \ref{size}.
The opening rays in the planes $W=(4m\pm1)E$ for integers $m$ also address the description of Schoen in \cite{Schoen} crossed layers of parallels, as quoted at the beginning of Section \ref{SecCLP}. The second quoted sentence concerns an infinite family of equidistant parallel lines in 
each ``layer". We see this in the opening rays in a given plane $W=(4m\pm1)E$ where we choose an integer $m$ and sign. Within the plane each opening ray is at distance $\sqrt2d$ from the adjacent opening ray in the same plane. 
The third quoted statement from Schoen states that ``pairs of adjacent layers are equidistant". Schoen means that the layers are planes, and the planes $W=(4m\pm1)E$ are parallel and each at a fixed distance of $2E$ from its two nearest parallel planes in this family. The third quoted statement also includes ``lines in adjacent layers are orthogonal". For a given integer $m$ and using the positive sign choice, the adjacent planes to $W=(4m+1)E$ are $W=(4m-1)E$ and $W=(4(m+1)-1)E$. The opening rays in the plane $W=(4m+1)E$ are of the form $V=U+kd$ for all integers $k$ while the opening rays in the adjacent planes are of the form $V=-U+kd$ for all integers $k$, and these opening rays in the adjacent planes are orthogonal to those in the plane $W=(4m+1)E$, when the opening rays are projected to the $U$-$V$ plane. The other quoted statement by Schoen that appeared first is that the lines in each layer are parallel, which clearly also holds for the set of opening rays in any of the planes $W=(4m\pm1)E$.
To illustrate, these cylindrical neighborhoods forming a portion of a tunnel passing through two translates of $S$ can be visualized passing through $S_{3/2,1/2}$ and $S_{1/2,3/2}$ in the plane $W=E$ and $W=3E$ in the left graphic of Figure \ref{TPMS9}. Note also that the axes of the cylindrical neighborhoods in a given plane $W=(4m \pm 1)E$ either coincide or are parallel when projected to the $U$-$V$ plane. 
We 3D printed a portion of the surface in PLA on a Creality Ender 3 V3-Plus. Figure \ref{physical} is a photograph in which the tunnels with axes parallel to the $U$-$V$ plane in one direction are apparent. The physical model allows for other viewpoints from which the tunnels parallel to the $U$-$V$ plane in the direction orthogonal to those in the photograph are visible, and from which the tunnels with axes orthogonal to the $U$-$V$ plane are visible.

\noindent We now obtain maximal circular cylinders that lie within the tunnels described. The radii of these cylinders can be visualized in Figure \ref{tilingAll} that shows the projection of the surface $M$ of Definition 
\ref{MM} to the $U$-$V$ plane. Any of the lines in this figure, for example $V=U$, intersects the projection in segments (contained in a green square). Half the length of each segment is $d_{mn}$, the radius of a maximal ``horizontal cylinder", and half the length of the segments that do not intersect the projection we call $D$, that we will show in the next proposition to be the radius of a maximal ``vertical cylinder". The ratio of the lengths of these segments is the ratio of the radii of the vertical and horizontal maximal circular cylinders that lie inside the tunnels of the surface $M$. 

\begin{proposition}
Let $M$ be the minimal surface of Definition \ref{MM}. For $n=4$, let $d$ be twice the magnitude of a node and $d_{mn}$ the magnitude of a mid-nodal point of $f_{\pi/2}$. Then the open circular cylindrical neighborhoods with axes orthogonal to the $U$-$V$ plane centered on $(U,V)=(k_1,k_2)d$ for integers $k_1$ and $k_2$ and with radius $D=d/\sqrt2-d_{mn}$ are disjoint from $M$. The open circular cylindrical neighborhoods with axes centered on the opening ray axes of $M$ and with radius $d_{mn}$ are disjoint from $M$. The radii $D$ and $d_{mn}$ are maximal with respect to the property of being disjoint from $M$.
\label{size}
\end{proposition}
\begin{proof}
    Consider the complement of the projection of $M$ to the $U$-$V$ plane. One component of this set can be seen in Figure \ref{tilingAll}, centered on $(U,V)=(0,0)$. The four nearest mid-nodal points lie on the lines $V=\pm U$ at distance $D$ from $(U,V)=(0,0)$.
    We will show the circle centered on $(U,V)=(0,0)$ of radius $D$ remains disjoint from the projection of $M$ to the $U$-$V$ plane. The boundary of the component just described consists of four copies (rotated and translated) of the curve $f_{\pi/2}(e^{it})$ for $t\in (0,\pi/4)$. 
    By Theorem 4.9 (ii) of \cite{RosetteMappings}, the tangent of the curve $f_{\pi/2}(e^{it})$ has argument $-t$ at $t$, while the magnitude of the tangent at $t$ achieves its minimum of $\sqrt2$ at $t=\pi/8$. Thus the maximum curvature of $f_{\pi/2}(e^{it})$ is $1/\sqrt2$, which occurs at the mid-nodal point $f_{\pi/2}(e^{i\pi/8})$. The curvature of $f_{\pi/2}(e^{it})$ for $t\in (0,\pi/4)$ is strictly less than $1/\sqrt2$ if $t\neq \pi/8$, so $d/2>D$ since $d/2=|f_{\pi/2}(1)|=|f_{\pi/2}(e^{-i\pi/8})|$ where the last equality is due to the arc of constancy of $f_{\pi/2}$. The osculating circle for the curve $f_{\pi/2}(e^{it})$ at the mid-nodal point $f_{\pi/2}(e^{i\pi/8})$ does not intersect $f_{\pi/2}(\overline{\mathbb{D}})$, due to the concavity or $f_{\pi/2}(e^{it})$. 
    Now consider the circle centered at $(U,V)=(0,0)$ of radius $D$, which intersects the four transformed mid-nodal points of $f_{\pi/2}(e^{it})$. Since $D<\sqrt2$ (which follows for example from $D<d/2$), this circle is contained in the closed disk bounded by each osculating circle, and so the open disk centered on $(U,V)=(0,0)$ remains disjoint from the interior of the projection of $M$.
    By Proposition \ref{saddlemany} (iii) b) for the case $n=4$, the bi-infinite open cylinder of radius $d_{mn}$ with axis an opening ray axis in each translate $S_{k_1+1/2,k_2+1/2}$ of $S$ remains disjoint from $M$, and the radius $d_{mn}$ is maximal. Thus the proof is complete by the discussion at the start of this subsection. 
\end{proof}
\begin{remark}
    \label{tunnelsize} The ``horizontal tunnels" contain an circular-cylinder of radius $d_{mn}=H_4(-1)-\frac13G_4(-1)\approx 0.658$ while the ``vertical tunnels" contain an open circular-cylinder of radius  have radius $D\approx 1.123$, and these radii are maximal.
\end{remark}
\subsubsection{Sides of the surface}
\label{tunnel}
A connected triply periodic minimal surface is known to have two sides.  In this subsection we will informally describe the two sides of the surface $M$, where the sides are the two components of $\mathbb{R}^3\setminus M$. 
For integers $k$ and $m$, the opening ray axes in the planes $W=(4m+1)E$ have the form $V=-U+kd$, while the opening ray axes in the planes $W=(4m-1)E$ have the form $V=U+kd$. We will argue that when $k$ is even the opening ray axes are on side A, and when $k$ is odd the opening ray axes are on side B. 
Thus the opening ray axes in any plane $W=(4m\pm1)E$, and are interleaved in that each opening ray is on the opposite side of the surface from its two neighbors. Moreover the opening ray axes that pass above and below the same flat saddle point are also on opposite sides of the surface. To provide a concrete example, consider Figure \ref{TPMS9}. The leftmost two tunnels visible in the left graphic there have opening ray axes that lie in the planes $W=E$ and $W=5E$, which are of the form $W=(4m+1)E$. They are both on side B of the surface since their opening ray axes are each $V=-U+d$. However the tunnels visible on the right side of that graphic each have opening ray axes $V=-U+2d$ that belong to side A, since $2$ is even. 
The opening ray axes parallel to the $U$-$V$ plane are part of space graphs that Schoen named the Crossed Layers of Parallels. We now define these space graphs that we call $\mathcal{G}_A$ and $\mathcal{G}_B$. In Proposition \ref{graphs} we prove that these graphs are connected and disjoint from $M$. We will then prove informally that open neighborhoods of these graphs define two disjoint components of $\mathbb{R}^3\setminus M$ that we refer to as side A and side B of $M$. 

\begin{figure}[h]
\begin{center} 

\includegraphics[width=11cm]{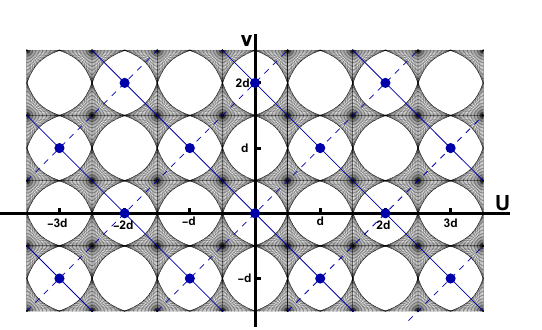}
\caption{
The surface $M$ projected to the $U$-$V$ plane with coordinates defined in Definition \ref{UVWcoord}, and a depiction of the three sets of mutually orthogonal lines that lie on side A of $M$ (see Remark \ref{Sides}). The solid lines indicate opening ray axes in 
in the planes $W=(4m+1)E$, while the dashed lines indicate opening ray axes in in the planes $W=(4m-1)E$, where the solid and dashed lines both belong to $\mathcal{G}_A$. A third set of lines in $\mathcal{G}_A$ are indicated by the dots in the center of the beige tiles, and  represent lines orthogonal to the $U$-$V$ plane $(U,V)=(2k_1,2k_2)d/2$, where integers $k_1$ and $k_2$ have the same parity.}
\label{tilingAll}
    
\end{center}
\end{figure}

\begin{definition}
\label{CPV}
    Define $\mathcal{G}_A$ to be the space graph consisting of the sets of opening ray axes in the planes $W=(4m\pm1)E$ of the form
    $V=\pm U+2kd$ for integers $k$ and $m$, together with the lines orthogonal to the $U$-$V$ plane passing through the centers of the tilings with coordinates $(k_1,k_2)d$, where $k_1, k_2\in\mathbb{Z}$ have the same parity. Similarly, we define $\mathcal{G}_B$ to be the space graph that consists of the three sets of lines $W=(4m\pm1)E$ of the form
    $V=\pm U+(2k+1)d$ for integers $k$ and $m$ together with the lines orthogonal to the $U$-$V$ plane passing through the centers of the tilings with coordinates $(k_1,k_2)d$, where $k_1, k_2\in\mathbb{Z}$ have the different parity. 
\end{definition}

\begin{proposition}
\label{graphs}
The graphs $\mathcal{G}_A$ and $\mathcal{G}_B$ are connected and disjoint from one another. Each of these space graphs can be transformed to the other using a rigid motion of translation by $d$ along either the $U$ axis or the $V$ axis.
\end{proposition}
\begin{proof}
The graph $\mathcal{G}_A$ is connected since we can reach each line in $\mathcal{G}_A$ from any other, using only the lines in $\mathcal{G}_A$. To see this, consider the opening ray axes in the planes $W=(4m-1)E$ for each integer $m$ with equation $V= U$. The lines in the planes $W=(4m+1)E$ for each integer $m$ with equation $V= -U$ are connected to these lines since both families meet the line orthogonal to the $U$-$V$ plane defined by $U=0$ and $V=0$. 
Now note that each opening ray axis in $W=(4m+1)E$ has equation $V=U+2kd$ for some integer $k$ (these are represented by dashed lines in Figure \ref{tilingAll}). The line $(U,V)=(-kd,kd)$ orthogonal to the $U$-$V$ plane is in $\mathcal{G}_A$, since $k$ and $-k$ have the same parity, and by inspection we see that it intersects $V=U+2kd$ in the planes $W=(4m-1)E$ (see Figure \ref{tilingAll}, where the lines in $\mathcal{G}_A$ orthogonal to the $U$-$V$ plane are represented by dots). Finally, the line $V=-U$ in the planes $W=(4m+1)E$ belongs to $\mathcal{G}_A$, and clearly meets the line $(U,V)=(-kd,kd)$ (lines in the planes $W=(4m+1)E$ are represented by solid lines in Figure \ref{tilingAll}, and $V=-U$ is one of them).
A similar argument shows that the lines on side A in  
 $W=(4m+1)E$ are all connected to one another by lines in $\mathcal{G}_A$. 
To show the graph $\mathcal{G}_A$ is connected it remains only to show that any line orthogonal to the $U$-$V$ plane in $\mathcal{G}_A$ is connected to a line of the form $V=U+2kd$ both in the plane $W=(4m+1)E$ and $W=(4m-1)E$. Consider the line defined by $(U,V)=(kd,k'd)$, where $k$ and $k'$ have the same parity. Solving $V=U+k_1d$ and $V=-U+k_2d$ while setting $(U,V)=(kd,k'd)$ we obtain $k_1=k'+k$ and $k_2=k'-k$, both of which must be even. Thus $V=U+k_1d$ in $W=(4m+1)E$ and $V=-U+k_2d$ in $W=(4m-1)E$ are the required lines in $\mathcal{G}_A$, and $\mathcal{G}_A$ is a connected graph. 
A similar proof shows that $\mathcal{G}_B$ is a connected space graph.
However the space graph formed by $\mathcal{G}_A$ and $\mathcal{G}_B$ taken together is not a connected graph. Suppose that there is a path from some point on a line in $\mathcal{G}_A$ to a point on a line in $\mathcal{G}_B$. Since both $\mathcal{G}_A$ and $\mathcal{G}_B$ are connected graphs, there is a path from any point in 
$\mathcal{G}_A$ to $\mathcal{G}_B$. Consider however the points $(U,V,W)=(0,0,E)$ and $(U,V,W)=(0,d,E)$ that belong to $\mathcal{G}_A$  and $\mathcal{G}_B$ respectively, and suppose there is a path from the former to the latter using the lines in $\mathcal{G}_A$ and $\mathcal{G}_B$. Following a path lying on the lines in $\mathcal{G}_A$ and $\mathcal{G}_B$, the $U$ and $V$ coordinates can reach the centers of tiles in the beige color class that differ from $(U,V)=(0,0)$ by integer multiples of $(d,d)$ by following lines in the planes $W=(4m-1)E$ of the form $V=U+kd$, or by integer multiples of $(-d,d)$, by following lines the planes $W=(4m+1)E$ of the form $V=-U+kd$. The $U$-$V$ coordinates at the center of a beige tile on any path using lines in $\mathcal{G}_A$ and $\mathcal{G}_B$ is therefore $(k_1,k_2)d$ where $k_1$ and $k_2$ have the same parity, and no such path can reach $(U,V,W)=(0,d,E)$.
The connected graphs $\mathcal{G}_A$ and $\mathcal{G}_B$ can be obtained from one another by a transformation by distance $d$ along either the $U$ or $V$ axis. It is clear that under this transformation, the opening ray axes $V=U+kd$ in the planes $W=(4m+1)E$ change the parity of the constant $k$, as do the opening ray axes $V=-U+kd$ in the planes $W=(4m-1)E$. The set of lines orthogonal to the $U$-$V$ plane of the form $\{(U,V)=(k_1,k_2)d\}$ change between $k_1$ and $k_2$ having the same parity to $k_1$ and $k_2$ having the opposite parity, and vice versa.
\end{proof}

\begin{remark}
\label{Sides}
The graphs $\mathcal{G}_A$ and $\mathcal{G}_B$ can each be expanded into an open set that forms a component of $\mathbb{R}^3\setminus M$. We can define the set $C_A$ to be the points 
$(u,v,w)\in \mathbb{R}^3\setminus M$ for which there is a continuous path in $\mathbb{R}^3\setminus M$  from $(u,v,w)$ to a point in $\mathcal{G}_A$.
Similarly we can define the set $C_B$ with regard to $\mathcal{G}_B$. It is straightforward to show that these are disjoint open sets that contain $\mathbb{R}^3\setminus M$. We sketch a proof of this in the discussion below. 
\end{remark}
\noindent Let $(u_0,v_0,w_0)\in \mathbb{R}^3\setminus M$. We show that either $(u_0,v_0,w_0)\in C_A$ or $(u_0,v_0,w_0)\in C_B$. We refer to the 2-color tiling $\hat{\mathcal{T}}$ of Definition \ref{Tiles}, and its color classes of beige squares and green squares. Suppose first that $(u_0,v_0)$ is in an the interior of a beige tile, and further that the center of the square is $(k_1,k_2)d$ where $ k_1$ and $k_2$ are integers. Then the line orthogonal to the $U$-$V$ plane passing through $(U,V)=(k_1,k_2)d$ is in either $\mathcal{G}_A$ or $\mathcal{G}_B$, depending on whether the parity of the integers match or not.  The continuous path that shows membership of $(u_0,v_0,w_0)$ in $C_A$ or $C_B$ is obtained by dropping a perpendicular to from the point $(u_0,v_0,w_0)$ to the line $(U,V)=(k_1d,k_2d)$ in the plane $W=w_0$. Thus $(u_0,v_0,w_0)\in C_A$ or $(u_0,v_0,w_0)\in C_B$. 
Now suppose that $(u_0,v_0)$ belongs to a green tile in $\mathcal{T}$, but that it lies outside translation of the set $f_{\pi/2}(\overline{\mathbb{D}})$. There are four adjacent tiles in $\mathcal{T}$ of the beige color class, where adjacent means that the tiles share an edge, and we can pick a beige tile with center $(U,V)=(k_1,k_2)d$ to which $(u_0,v_0)$ is closest. We follow a segment from  $(u_0,v_0,w_0)$ to $(U,V)=(k_1,k_2)d$ in the plane $W=w_0$. The axis $U=k_1d,V=k_2d$ belongs to either $\mathcal{G}_A$ or $\mathcal{G}_B$ and $(u_0,v_0,w_0)$ belongs to $C_A$ or $C_B$, depending on the matching of the parity of the integers $k_1$ and $k_2$.
Now suppose $(u_0,v_0)$ is in a closed green tile with center $((2k_1+1),(2k_2+1))d/2$, and suppose $(u_0,v_0)$ also belongs to the translated closed set $f_{\pi/2}(\overline{\mathbb{D}})$, where translation is by $k_1d$ and $k_2d$ in the directions of the $U$ and $V$ axes, respectively. Let $m$ be the integer such that $w_0\in[(2m-1)E,(2m+1)E)$. If $m$ is even then a translation of $X_{\pi/2}(\overline{\mathbb{D}})$ lies between the planes $W=(2m-1)E$ and $W=(2m+1)E$, while if $m$ is odd then a translation of $R_\mathbb{C}(X_{\pi/2}(\overline{\mathbb{D}}))$ lies between the planes $W=(2m-1)E$ and $W=(2m+1)E$. Suppose that the point $(u_0,v_0,w_0)$ lies below the graph of the surface. Then we can make continuous path formed by two segments. First we follow a segment parallel to the $W$ axis to reach the plane $W=(2m-1)E$. We then follow a segment in that plane by dropping a perpendicular to the opening ray axis that lies in $W=(2m-1)E$. The first segment is clearly disjoint from $M$ since $(u_0,v_0,w_0)$ lies below the graph of the surface, and the latter segment lies within the plane $W=(2m-1)E$, since this plane intersects $M$ only in a set that projects to the boundary of the translation of $f_{\pi/2}(\overline{\mathbb{D}})$, but we have assumed that $(u_0,v_0)$ lies in the interior of that boundary. Similarly, if $(u_0,v_0,w_0)$ lies above the graph of the surface, we make a continuous path by concatenating two segments to the opening ray axis in the plane  $W=(2m+1)E$ by following the linear segment from $(u_0,v_0,w_0)$ to $(u_0,v_0,(2m+1)E)$, and then dropping a perpendicular within the plane $W=(2m+1)E$ to the opening ray axis in that plane. 
The sets $C_A$ and $C_B$ are clearly open. 
They are also disjoint since if a point belongs to both sets, it would imply that $\mathcal{G}_A$ and $\mathcal{G}_B$ were connected to one another, contradicting Proposition \ref{graphs}.

\subsection{Further Properties of the CLP surface. }

\subsubsection{Tiling the surface}

\begin{figure}[h]

\includegraphics[width=14cm]{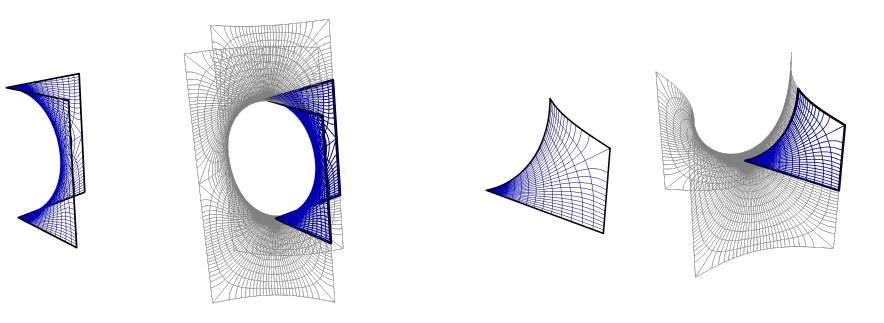}
\caption{The tile $\Upsilon_1$ (left) and tile $\Upsilon_2$ (right) with additional graphics showing their placement on a larger portion of the surface $M$.}%
\label{Flah}%
\end{figure}

We discuss connected compact portions of the minimal surface $M$ of Definition \ref{MM} which can be used as a tile to form a tiling of $M$ for a given set of isometries. This means that under the specified set of isometries, the tile covers $M$, and the transformed tiles have pairwise disjoint interiors. The set $X_{\pi/2}(\overline{\mathbb{D}})$ provides a tiling of $M$ with isometries that are proper rigid motions in the form of translations and rotations. To see this recall that the saddle tower $S$ of Definition \ref{saddleto} was defined using screw motions applied to
$X_{\pi/2}(\overline{\mathbb{D}})$, and Definition \ref{MM} used translations of $S$ to define $M$. 
Another choice of tile is the extended surface $X_{\pi/2}(\overline{\mathbb{D}})$ together with its reflection in the plane $W = E$, as described in Proposition \ref{saddlesymm} for $n=4$. We obtain a tiling for $M$ that uses translations alone.
The choice of tile $X_{\pi/2}(\overline{\mathbb{D}})$ is convenient in that the transforms of the tile can be arranged in a stable manner to build up a larger physically portion of $M$ using translations and rotations. There are other tiles that can be used to tile $M$ using translations and rotations with surface area smaller than that of $X_{\pi/2}(\overline{\mathbb{D}})$. One choice is $\Upsilon_1$ defined below in Definition \ref{Upsy}, which is notable in that its boundary consists of segments, and it also tiles $M$ by rotations and translations.  
If our isometries are inclusive of proper rigid motions, then a tile with an even smaller surface area can be used to tile $M$ - see $\Upsilon_2$ defined in Definition \ref{Upsy}. The tiles $\Upsilon_1$ and $\Upsilon_2$ are illustrated in Figure \ref{Flah}. 


\begin{definition}
\label{Upsy}
    Let $n=4$ and consider the parametrization $X_{\pi/2}$. We define $\Upsilon_1$ to be the image of the sector of $\mathbb{D}$ defined by $-\pi/8\leq t \leq 3\pi/8$ and $0\le r\le 1$ under $X_{\pi/2}$, together with its reflection in the plane $l_S=E$.  We define $\Upsilon_2$ to be the image of the sector of $\mathbb{D}$ defined by $-\pi/8 \leq t \leq \pi/8$ and $0\le r\le 1$ under $X_{\pi/2}$.  
\end{definition}
\noindent The boundary of $\Upsilon_1$ is a six-sided polyhedron, with edges
comprised of six of the eight edges of a right triangular prism. The edges parallel to $\mathbb{C}$ are contained in asymptotic curves of $M$, and the edges orthogonal to $\mathbb{C}$ are segments in the lines described in Proposition \ref{saddlemany} (i). To see $\Upsilon_1$ tiles $M$ by proper rigid motions, we note that $\Upsilon_1$ together with a rotation of $\Upsilon_1$ by $\pi$ about the axis $l_S$ includes the portion of $X_{\pi/2}(\overline{\mathbb{D}})$ with positive height function. The image of $\Upsilon_1$ under a screw motion of rotation through $\pi/2$ radians and translation by $-E$ along $l_S$, includes the portion of $X_{\pi/2}(\overline{\mathbb{D}})$ with negative height function. Thus using rotations and translations alone, the tile $\Upsilon_1$ covers $X_{\pi/2}(\overline{\mathbb{D}})$, and hence all of $M$. 
It we allow proper rigid motions, which includes reflection, then we can show $\Upsilon_2$ tiles $M$ with respect to these types of isometries. Consider the image of $re^{i\pi/8}=re^{i\pi/(2n)}$ for $0\le r<1$ under $X_{\pi/2}$. By Theorem \ref{symmIn} (ii) b), this image lies in a plane orthogonal to $\mathbb{C}$ that is a plane of reflective symmetry for $X_{\pi/2}(\overline{\mathbb{D}})$ so $\Upsilon_2$ extends by reflection in this plane to the image of  $-3\pi/8\leq t\leq \pi/8$ and $0\leq r\leq 1$ under $X_{\pi/2}$. We now apply a reflection in the plane $l_S=E$ to obtain the tile $\Upsilon_1$. Thus $\Upsilon_2$ tiles $M$ by reflections, rotations and translations. We have proved the following proposition:

\begin{proposition}
\label{unity} Let $M$ be the minimal surface $M$ of Definition 
\ref{MM}. Then the following sets tile $M$ for the given sets of isometries. 
\begin{enumerate}[(i)]
    \item The extended surface consisting of the connected sum of $X_{\pi/2}(\overline{\mathbb{D}})$ and the screw motion of $X_{\pi/2}(\overline{\mathbb{D}})$ described in Definition \ref{saddleto}, using only translations.
    \item The surface $X_{\pi/2}(\overline{\mathbb{D}})$,  using  translations and rotations.
    \item The surface $\Upsilon_1$,  using translations and rotations.
    \item The surface $\Upsilon_2$,  using translations, reflections and rotations.
\end{enumerate}

\end{proposition}

\noindent Tilings of space by various schemes have long been considered in crystallography. In the next and final subsection we describe the symmetry group using the Hermann Mauguin system. Much work by crystallographers and physicists has been carried out with tiles that lie inside a cube. We note that the surface $X_{\pi/2}(\overline{\mathbb{D}})$ lies inside a closed square prism, with vertices formed by the corners of $X_{\pi/2}(e^{it})$ and that this prism is almost but not quite cubic, while noting that rotations as well as translations are needed for this tile to tile $M$. We compute the ratio of the height to the side of the square base of the prism containing $X_{\pi/2}(\mathbb{D})$. The height is $2E=4\Gamma(5/4)^2/\sqrt\pi$ while the side of the base of the prism is $d/\sqrt{2}$ where $d=2|f_{\pi/2}(1)|=\sqrt{2}K_4\sec(\pi/8)$. Thus the ratio is $4\cos(\pi/8)\Gamma(5/4)^2\Gamma(5/8)/(\Gamma(9/8)\pi)
\approx 1.0409$, which is very close to being a cube (see also Proposition \ref{saddledim}).

\subsubsection{Symmetries of the CLP surface}

We now describe the symmetries of the surface $M$ of Definition \ref{MM}. By the second symmetry principle, lines contained in a complete minimal surface must be axes of two fold rotational symmetry. Thus part of our discussion of the symmetries of the CLP surface involves describing the lines contained in $M$. Recall that $M$ is defined as a connected sum of translates of the saddle tower $S$. Lines in the saddle tower are described in Proposition \ref{saddlemanyS} (i) and (ii) for $n=4$, which states that there are four lines in $S$ orthogonal to the $U$-$V$ plane, and two line segments in $S$ in each plane $W=2mE$ for integers $m$, and these segments pass through the flat saddle point of $S$ in the plane $W=2mE$ and are asymptotic curves of $S$.
The four lines in $S$ orthogonal to the $U$-$V$ plane become an infinite number of translated lines orthogonal to the $U$-$V$ plane in $M$. The 2 asymptotic curves that are line segments in each plane $W=2mE$ for integers $m$ are orthogonal to one another, and parallel to the $U$ and $V$ axis when projected to the $U$-$V$ plane, and so pass through the diagonals of a green tile in $\mathcal{T}$. These segments extend to infinite lines in the connected sum of translates of $S$ defining $M$, and pass through each flat saddle point of $M$ in each plane $W=2mE$. The resulting infinite lines parallel to the $U$-$V$ plane are asymptotic curves of $M$. 
Together these lines form a space graph with edges comprising three sets of mutually orthogonal lines lying in $M$.  We define this set of lines below as $\mathcal{G}_M$.
\begin{definition}
\label{GM}
    Let $M$ be the minimal surface in Definition \ref{MM}, and let 
    $\{U,V,W\}$ be the axes of Definition \ref{UVWcoord}. Define 
    $\mathcal{G}_M$ to be the set of lines formed by the asymptotic curves of $M$, as well as the lines orthogonal to the $U$-$V$ plane in the saddle tower $S$ and their translates by $k_1d$ and $k_2d$ in the directions of the $U$ axis and $V$ axis respectively, for integers $k_1$ and $k_2$.
\end{definition}

\begin{remark}
 The intersections of lines in $\mathcal{G}_M$ are as follows: each pair of orthogonal asymptotic lines in a plane $W=2Em$ in $\mathcal{G}_M$ passes through a flat saddle point in that plane, where $m$ is an integer. For any line in $\mathcal{G}_M$ in a plane $W=2Em$, the midpoint of any two closest-neighbor flat saddle points on the line intersects a line in $\mathcal{G}_M$ orthogonal to the $U$-$V$ plane. Also, each line orthogonal to the $U$-$V$ plane that passes through an asymptotic curve of $M$ a line in $\mathcal{G}_M$ and intersects the asymptotic curve at the midpoint of two closest-neighbor flat saddle points on the asymptotic curve.   
\end{remark}

\begin{theorem}
\label{Sym4} 
Let $\{U,V,W\}$ be the coordinate system of Definition \ref{UVWcoord} and let $d=2|f_{\pi/2}(e^{-i\pi/8})|$ and $E=2\Gamma(5/4)^2/\sqrt\pi$.  The connected complete embedded minimal surface $M$ of Definition \ref{MM} is triply periodic, with fundamental periods $d$ in the direction of the $U$-axis, $d$ in the direction of the $V$-axis, and $4E$ in the direction of the $W$-axis. The surface $M$ contains the lines in $\mathcal{G}_M$ of Definition \ref{GM}. 
The symmetries of $M$ are described below: 
\begin{enumerate}[(i)]
    \item Translation by $kd$ either along $U$ or along $V$, for $k\in\mathbb{Z}$
    \item Glide plane symmetry for the planes orthogonal to the $U$-$V$ that pass through asymptotic lines, and for the planes orthogonal to the $U$-$V$ plane that meet the $U$-$V$ plane in lines parallel to the asymptotic lines, lying midway between each pair of asymptotic lines, and where the glide translation is by $2mE$ in the direction of the $W$ axis. 
    \item Rotation by $\pi$ radians about any of the following lines as axes:
    \begin{enumerate}[a)]
        \item the lines in $\mathcal{G}_M$ from Definition \ref{GM}
        \item the lines in $\mathcal{G}_A$ and $\mathcal{G}_B$, with additional lines $V=\pm U+k d$ in the planes $W=(4m\pm1)E$ of unrestricted slope 
        \item lines orthogonal to the $U$-$V$ plane passing through flat saddle points of $M$
        \item lines in the plane $W=2Em$ for $m\in\mathbb{Z}$ that project to the $U$-$V$ plane to lines parallel to the asymptotic lines, lying midway between each pair of asymptotic lines (these lines are along the diagonals that pass through the centers of beige tiles).
    \end{enumerate}
    \item Screw motions consisting of rotation by $\pi/2$ about an axis and translation by $2E$ along the axis, for axes of rotational symmetry described in part (iii) b) and c) that are orthogonal to the $U$-$V$ plane.
    \item Reflection in planes $W=(2m+1)E$, for $m\in\mathbb{Z}$.
    \item Inversion in a point in the plane $W=(2m+1)E$ with $(U,V)=(k_1,k_2)d/2$ where $k_1$ and $k_2$ are integers with the same parity (all tile centers in $\mathcal{T}$).
    \item Reflection in planes orthogonal to the $U$-$V$ plane that contain an opening ray axis.
    \item Translation by $4mE$ along $W$, for $m\in\mathbb{Z}$.
\end{enumerate}
\end{theorem}
\begin{proof}
The discussion after Definition \ref{GM} shows that each line of $\mathcal{G}_M$ is contained in $M$.
The surface $M$ was defined by translations $S_{k_1+1/2,k_2+1/2}$ of the saddle tower $S$ defined in Definition \ref{saddleto}, by multiples $k_1$ and $k_2$ of $d$ in the directions of the $U$ and $V$ axes, where $k_1$ and $k_2$ are any integers. Translating each translate of $S$ in the surface $M$ by $k'd$ for an integer $k'$, either in the direction of the $U$ axis or $V$ axis, transforms each $S_{k_1+1/2,k_2+1/2}$ to $S_{k_1+k'+1/2,k_2+1/2}$ or $S_{k_1+1/2,k_2+k'+1/2}$. The infinite connected sum defining $M$ is unaffected in either case, so the translation is a symmetry of $M$. 
We prove (viii) and (iii) before proving (ii). For (viii), the translational symmetry orthogonal to the 
$U$-$V$ plane for $S$ in Proposition \ref{saddlemanyS} (vi) holds for each translate $S_{k_1+1/2,k_2+1/2}$ of $S$. Thus it is also a symmetry of $M$ and we see that $M$ is a triply periodic minimal surface with the stated fundamental translational periods, since translation along $W$ by less than $4E$ is not a period of $S$, and translation by less than $d$ parallel to the $U$ axis or $V$ axis is not a symmetry of $\mathcal{T}$, and therefore not of $M$. 
We now prove that $M$ has the symmetries listed in (iii). Since $M$ is a minimal surface, rotation by $\pi$ radians about each line in $M$ is a symmetry of $M$. Since each line in $\mathcal{G}_M$ is also a line in $M$, a) holds.
For part b) we consider the lines described in the theorem statement that must lie in a plane $W=(2m+1)E$ for some integer $m$. These lines are parallel to the $U$-$V$ plane, and when projected to the $U$-$V$ plane pass through points of the form $(U,V)=(2k_1+1,2k_2+1)d/2$ for some integers $k_1$ and $k_2$, which are the centers of green tiles of $\hat{\mathcal{T}}$. In the plane $W=(2m+1)E$, part b) includes opening ray axes as well as lines orthogonal the opening ray axes. For a given opening ray axis in $W=(2m+1)E$, a family of lines in the same plane and orthogonal to the opening ray axis is included, one of which intersects the opening ray axis at each flat saddle point through which it passes. 
When projected to the $U$-$V$ plane these lines are of the form $V=\pm U +kd$ for integers $k$. As noted in Remark \ref{colsym} (i), reflection in these lines in the $U$-$V$ plane are color symmetries of 
$\hat{\mathcal{T}}$, and so the green tiles are permuted under reflection.
For any line described in b) that is parallel to the $U$-$V$, we now apply the transformation of rotation by $\pi$ about that line to $M$.
Suppose that $\tilde{S}$ is a translate of $S$ in the definition of $M$. Then the image of $\tilde{S}$ under the transformation projects to the $U$-$V$ plane in a closed green tile of the tiling $\mathcal{T}$. Whether or not the axis passes through $\tilde{S}$, the image of $\tilde{S}$ under the transformation is a rotation of $\tilde{S}$, possibly with a translation. Since by Proposition \ref{saddlemanyS} (iv) this rotation is a symmetry of $S$, the image of $\tilde{S}$ is also a symmetry of $\tilde{S}$, though it may be translated so that it projects to a different green tile in $\mathcal{T}$. We can apply this argument to all copies of $\tilde{S}$ in the definition of $M$, and so the image of $M$ under the given transformation about the chosen axis is a connected sum of copies of $S$ that project to the $U$-$V$ plane
in a permutation of the green tiles of $\mathcal{T}$. We will use this argument repeatedly in the remainder of this proof, with different color symmetries of $\hat{\mathcal{T}}$ observed in Remark \ref{colsym}, and with different symmetries of the saddle tower for $n=4$ in Proposition \ref{saddlemanyS}. The remaining axes of rotational symmetry described in b) are orthogonal to the $U$-$V$ plane, and pass through the points
$(U,V)=(2k_1,2k_2)d/2$ where $k_1,k_2\in\mathbb{Z}$, which is the center of a beige tile. We use the same argument as for the first part of b), but the relevant color symmetry of $\hat{\mathcal{T}}$ is the one noted in Remark \ref{colsym} (iii) of rotation by $\pi$ about the center of a beige tile. We again suppose that $\tilde{S}$ is any translate of $S$ in the definition of $M$. The image of $\tilde{S}$ under rotation by $\pi$ about an axis passing through the center of a beige tile is by Proposition \ref{saddlemanyS} (ii) also a rotation of $\tilde{S}$ by $\pi$, but translated so that its projection to the $U$-$V$ plane is a different green tile. 
As before, we can conclude that the transformation is a symmetry of $M$.
The transformations in (iii) c) are symmetries of $M$ and this can be seen by applying the same argument as for the axes orthogonal to the $U$-$V$ plane described in b).
To prove d), the lines described project to lines of the form $U=kd/2$ and $V=kd/2$ for even integers $k$ in the the $U$-$V$ plane (when $k$ is odd these are asymptotic lines, and were already shown to be axes of symmetry in (iii) a)). By Remark \ref{colsym} (ii), reflection in these projected lines are color symmetries of $\hat{\mathcal{T}}$. A proof similar to the one used for both cases in b) applies, but since the rotation is around an asymptotic line, or a line parallel to an asymptotic line in the same plane, the symmetry of $S$ described in Proposition \ref{saddlemanyS} (viii), shows that the transformation applied to $\tilde{S}$ is a translation of $\tilde{S}$ that it projects to a different green tile in the $U$-$V$ plane (or possibly the same green tile if the axis of rotation is an asymptotic line passing through $\tilde{S}$). 
We now turn to the glide planes in (ii). The planes described are orthogonal to the $U$-$V$ plane passing through asymptotic lines of $M$, or intersecting the $U$-$V$ plane in lines $U=kd$ and $V=kd$ for integers $k$, and both types of lines are color symmetries of $\hat{\mathcal{T}}$ by Remark \ref{colsym} (ii). The proof is completed in a similar way to the proofs of (iii) b) and d). Each translate $\tilde{S}$ of $S$ in the definition of $M$ has image that projects to the $U$-$V$ plane in a different closed green tile in $\mathcal{T}$. 
Reflections of $\tilde{S}$ in these planes are not copies of $\tilde{S}$, even after accounting for translation, but by Corollary \ref{symmglide}, the image of $\tilde{S}$ after translation by $2E$ in the direction of the $W$ axis is equal to $\tilde{S}$, possibly after translation parallel to the $U$-$V$ plane. Thus the planes described are glide planes. 
For (iv), the screw motion that is a symmetry of $S$ for $n=4$ in Proposition \ref{saddlemanyS} (vii) involves a rotation by $\pi/2$ about an axis orthogonal to $U$-$V$ plane and translation by $2E$ along the axis. For any axis described in the theorem statement (iv) that is orthogonal to the $U$-$V$ plane from part (iii), we can apply a similar argument used in the proofs of (iii) b) and d), but using the color symmetry of Remark \ref{colsym} (iii) of rotation by $\pi/2$ about the center of a tile in $\hat{\mathcal{T}}$, and using the screw motion symmetry described in Proposition \ref{saddlemany} (vii) to apply to translates $\tilde{S}$ of $S$.
The symmetry in (v) follows from Proposition \ref{saddlemany} (i). Each each translate $\tilde{S}$ of $S$ in the definition of $M$, is mapped to itself and reflection in each plane is a symmetry by Proposition \ref{saddlemany} (i).
For part vi), inversion in the specified points is a symmetry, since it can be considered as a composition of rotation about the axes orthogonal to the $U$-$V$ plane and reflection in the plane parallel to the $U$-$V$ plane passing through the inversion point. We have already established that rotation around any such axis orthogonal to the $U$-$V$ plane is a symmetry of $M$ in (iii) b) and c) of this theorem, and that reflection in the plane described is also a symmetry in part (v) of this theorem. 
Finally in part (vii), the planes described pass through lines in the $U$-$V$ plane given by $V=\pm U +kd$ for integers $k$, and reflection in these lines are color symmetries of 
$\hat{\mathcal{T}}$ by Remark \ref{colsym} (i).  We complete the proof by applying an argument similar to the one used in part (iii) b) and d), applying Proposition \ref{saddlemany} (iii) to translates $\tilde{S}$ of $S$.
\end{proof}

\begin{remark}
    \label{Pbam}
    There are 230 space groups and it remains an open problem to identify and parametrize a TPMS with each of these space groups. An ordering from 1 to 230 has been established by the International Union of Crystallography that is universally used, but multiple systems exist to describe the symmetries. The orbifold notation extended to three dimensions is appealing, but the notation only describes certain classes of the space groups, and does not distinguish all 230. The Hermann Mauguin system is one that provides a unique symbol for each group. We take our tile to be the square prism for which the vertices 
    with respect to coordinates $\{U,V,W\}$ are $(0,0,-E),(d,0,-E),(d,d,-E),(0,d,-E),(0,0,3E),(d,0,3E),(d,d,3E)$ and $(0,d,3E)$. Despite the square but not rectangular base, the Bravais lattice is classified as orthorhombic rather than tetragonal, since $(U,V)=(d/2,d/2)$ is a 2-fold symmetry axis and there is no 4-fold symmetry axis. Due to the presence of three mutually orthogonal mirror planes, the broader Hermann Mauguin classification is $\frac2m\frac2m\frac2m$, which corresponds to groups numbered 47 through 74 of the 230 (orbifold notation for these groups is *222). The Hermann Mauguin classification goes further by classifying glide planes. The lower cell edges that project to the $U$-$V$ plane in the $U$ and $V$ axes are denoted a and b. Consider a plane orthogonal to the $U$-$V$ plane through the $U$ axis or $V$ axis. By Theorem \ref{Sym4} (ii) this is a glide plane symmetry of $M$. There are no such planes parallel to the base, or $U$-$V$ plane - there are only mirror planes with this orientation. This presence of two glide planes for each primitive cell identifies the space group as Pbam, which is space group 55 in the standard list of 230 space groups. 
\end{remark}

\noindent \textbf{Acknowledgements:} Funding provided by SCoRe, Colorado College 2016

\typeout{}
\bibliography{RosetteMSRefs}


\end{document}